\documentclass[11pt,oneside,reqno]{amsart}
\usepackage{mathpazo} 
\normalfont
\usepackage[T1]{fontenc}

\usepackage[utf8]{inputenc}
\usepackage{amsmath}
\usepackage{amsfonts}
\usepackage{amssymb}
\usepackage{amsthm}
\usepackage{tikz}
\usepackage{tikz-cd}
\usepackage[all]{xy}
\usepackage[margin=1.2in]{geometry}
\usepackage{amscd}
\usepackage[shortlabels]{enumitem}

\newcommand{\supp}[1]{\mathrm{supp} #1 }

\input xy
\xyoption{all}
\theoremstyle{definition}
\newtheorem{mydef}{\textbf{Definition}}[section]
\newtheorem{myeg}[mydef]{\textbf{Example}}

\newtheorem{rmk}[mydef]{\textbf{Remark}}

\newtheorem{terminology}[mydef]{\textbf{Terminology}}

\theoremstyle{plain}
\newtheorem{mythm}[mydef]{\textbf{Theorem}}

\newtheorem*{nothma}{\textbf{Theorem A}}
\newtheorem*{nothmb}{\textbf{Theorem B}}
\newtheorem*{nothmc}{\textbf{Theorem C}}
\newtheorem*{nothmd}{\textbf{Theorem D}}
\newtheorem*{nothme}{\textbf{Theorem E}}
\newtheorem*{nothmf}{\textbf{Theorem F}}

\newtheorem{lem}[mydef]{\textbf{Lemma}}
\newtheorem{pro}[mydef]{\textbf{Proposition}}

\newtheorem{cor}[mydef]{\textbf{Corollary}}

\newcommand{\M}{\mathcal{M}}

\begin{document}

\title{Multicycles in matroids, oriented matroids, and valuated matroids}

\author{Jaiung Jun}
\address{Department of Mathematics, State University of New York at New Paltz, NY, USA}
\email{junj@newpaltz.edu}

\author{Jeffrey Tolliver}
\address{}
\email{jeff.tolli@gmail.com}
\makeatletter
\@namedef{subjclassname@2020}{%
	\textup{2020} Mathematics Subject Classification}
\makeatother

\subjclass[2020]{05E99, 05B35}
\keywords{multicycle, matroid, oriented matroid, valuated matroid, matroids over idylls, fusion idyll.}
\thanks{}

\begin{abstract}
In this paper, we provide a new unified module-theoretic cryptomorphism for matroids, oriented matroids, and valuated matroids by introducing a notion of \emph{multicycles}. This further hints at a potentially new cryptomorphism for matroids with coefficients (in the sense of Baker and Bowler). As an application, we prove that our framework offers a natural generalization of morphisms between matroids with coefficients (in the sense of Jarra, Lorscheid, and Vital) in a module-theoretic way. 
\end{abstract}

\maketitle

\tableofcontents

\section{Introduction}

A matroid is a combinatorial structure which can be seen simultaneously as a combinatorial abstraction of vector spaces and a generalization of graphs. Matroid theory further found an important role in combinatorial optimization since work of Edmonds. 

One way to obtain a matroid is as follows. Let $A$ be an $m\times n$ matrix $A$ of rank $r$ with entries in a field. Let $E=\{1,\dots,n\}$ and $c_i$ be the columns of $A$ for $i \in E$. We declare that a subset $B\subseteq E$ is a \emph{basis} if
\[
\det(c_{i_1},\dots,c_{i_r})_{i_j \in B}\neq 0.
\]
This data defines a matroid structure on $E$ (in terms of bases). As a vector space can be defined in several different ways, a matroid structure on a finite set $E$ also can be defined in several different (equivalent) ways in terms of circuits, rank function, bases, independent sets, flats, closure operator, etc.

When $A$ has entries in $\mathbb{R}$, one can further record the sign of each nonzero maximal minor (i.e., $\text{sgn}\circ \det)$, which gives rise to an oriented matroid. Like wise, when $A$ has entries in a valued field $K$, the valuation $\nu$ of each nonzero maximal minor gives rise to a valuated matroid (i.e., $\nu\circ \det)$.

Several cryptomorphic descriptions of matroids are naturally extended to oriented matroids and valuated matroids, such as via Grassmann-Pl\"ucker functions (bases), circuits, cocircuits, vectors and covectors. But, at the same time, several of the classical ways of defining a matroid do not yet have known analogues for oriented matroids and valuated matroids. For instance, we recently introduced a closure operator cryptomorphism for valuated matroids in \cite{jun2026closure}, which will be one of the main tools in this paper.  

In their elegant work \cite{baker2019matroids}, Baker and Bowler further generalized these various generalizations of matroids, thereby initiating the study of matroids with coefficients, built on the work of Dress and Wenzel \cite{dress1991grassmann}. One intuition for Baker-Bowler's theory is to view matroids geometrically as points on Grassmannians, potentially defined over some exotic algebraic structures (idylls). We refer the reader to Section \ref{subsection: matroids over idylls} for some details.

The contribution of this paper involves describing matroids in terms of what we call \emph{multicycles}, which are multisets that in some ways behave similarly to vectors (i.e. unions of circuits).  There are two motivations for considering such multisets.  One motivation arises from maps of matroids.  A few papers consider maps between matroids that send circuits to unions of circuits. For instance, \cite{jarra2024quiver}, \cite{heo2023complexity}. 

Unfortunately, unlike the notion of a strong map of matroids, this condition excludes many natural examples (e.g. maps induced by linear transformations or by graph homomorphisms).  On the other hand, the description of strong maps in terms of circuits has a more complex statement than one would like (c.f. Corollary \ref{cor: strong maps and circuits}).

The difficulty can be seen in an even simpler setting -- It is not true that the image of a linearly dependent set of a vector space under a linear map is linearly dependent, for instance, consider the image $\{2\}$ of $\{(2, 0), (1, 1), (0, 2)\}\subseteq\mathbb{R}^2$ under $+:\mathbb{R}^2\rightarrow \mathbb{R}$.  This can of course be fixed by considering the multiset image, which counts elements with multiplicities according to the size of their fibers.  Similarly, by considering multicycles instead of unions of circuits, we are able to describe strong maps in a clean way.

\begin{nothma}[Proposition \ref{proposition: strong maps via multicycles}]
Let $M_1, M_2$ be matroids with underlying sets $E_1, E_2$. A function $f: E_1\rightarrow E_2$ is a strong map if and only if the multiset image of any multicycle of $M_1$ is a multicycle of $M_2$. Furthermore, this holds if and only if the multiset image of any circuit is a multicycle.  
\end{nothma}

From the algebraic perspective on multicycles, which we will describe shortly, Theorem A can alternatively be seen as stating that strong maps are the matroidal analogue of homomorphisms (Theorem F). 

A second motivation is related to certain classes of algebraic structures (idylls and hyperfields).  While we will not explicitly need hyperfields to state or prove our results\footnote{All results will be stated and proved in terms of idylls.}, it will be useful for motivation to briefly review them.  Hyperstructures such as hyperfields were introduced by Krasner \cite{krasner1956approximation} in order to consider more general quotient objects than classical algebra allows.  These are defined by replacing the addition operator of a classical algebraic structure with a multi-valued (i.e. set-valued) operator; the multiplication operator (where relevant) is still single-valued.

The simplest example is the \emph{Krasner hyperfield} $\mathbb{K}=\{0,1\}$ in which $1 + 1 =\{0, 1\}$.  The Krasner hyperfield arises as a quotient $K / K^\times$ where $K\neq \mathbb{F}_2$ is a field.  We can think of it as encoding the arithmetic of zero and nonzero numbers in the same way that $\mathbb{F}_2$ encodes the arithmetic of even and odd numbers; the equation $1 + 1 =\{0, 1\}$ indicates that a sum of nonzero elements may be either zero or nonzero. In Baker-Bowler theory of matroids with coefficients, ordinary matroids correspond to matroids over of the Krasner hyperfield.

A simple way to construct a module over the Krasner hyperfield is to consider a vector space $V$ over a field $K\neq \mathbb{F}_2$.  Then the quotient $V / K^\times$ carries a multi-valued addition operation where for $x_1, \ldots, x_n$, the sum $\bar{x}_1 + \ldots + \bar{x}_n$ is defined to be the set of classes of vectors of the form $\lambda_1 x_1 + \ldots + \lambda_n x_n$ with $\lambda_1, \ldots, \lambda_n\in K^\times$.  Of course $V / K^\times$ can also be viewed as the projective space of $V$ with an extra $0$ element appended.  Connes and Consani have generalized this construction to abstract projective spaces \cite{con3}, based on the works of Prenowitz \cite{prenowitz1943projective} and Lyndon \cite{lyndon1961relation}. 

Motivated by the fact that projective spaces are a special case of matroids, it is natural to wonder whether matroids carry a suitably general form of additive structure.  To this end, Nakamura and Reyes \cite{nakamura2023categories} have defined a non-associative multi-valued binary addition operator on a simple pointed matroid:
\begin{equation}
    x + y = \begin{cases}
\mathrm{cl}(\{x,y\}) \backslash \{x,y,0\}, & x \neq y \\
\{x,0\}, & x = y \neq 0.
\end{cases}
\end{equation}
However, unlike the case of projective spaces, this addition operator does not fully specify the matroid as it only involves closures of two element subsets (equivalently, it does not detect circuits of size $> 3$).

Recently there has been a lot of interest in more general classes of algebraic structures (e.g. idylls or bands \cite{baker2025new}) in which rather than imposing an addition operator at all, one specifies the additive structure by specifying which sums we consider to "vanish".  Clearly, in abelian groups this fully specifies the addition operator since $y = x_1 + \ldots + x_n$ if and only if there is some $z$ for which $y + z = 0$ and $x_1 + \ldots + x_n + z = 0$.  However, this perspective allows one to consider much more general types of objects.  For instance, hyperstructures may be specified in this way by recording which sums contain $0$ as an element.  This perspective also easily allows one to consider partially defined operation such as the addition operator on $[-1, 1]\subseteq \mathbb{R}$ in which $x + y$ may or may not be defined, and in which $x + y + z$ may or may not be defined regardless of whether $x + y$ is. 

Motivated by the constructions of Connes-Consani and Nakamura-Reyes, it is natural to ask whether matroids carry an algebraic structure of the aforementioned type.  That is, we seek to specify for which multisets we consider the sum to vanish.  Multicycles generalize the Nakamura-Reyes construction in the sense that in a simple pointed matroid, $\{x, y, z\}$ is a multicycle if and only if $z\in x + y$ under the Nakamura-Reyes addition operator\footnote{Since $0\in z + z$, we consider $z$ to be its own negative and so the statement $z\in x + y$ is a natural interpretation of what it means for the sum of $\{x, y, z\}$ to vanish.} (Example \ref{example: nakamura-reyes}).  Furthermore, if we consider the linear matroid associated to a subset $E\subseteq V$ of a vector space over an infinite field $K$, then a multisubset $\{x_1, \ldots, x_n\}$ of $E$ is a multicycle if and only if there exist $\lambda_1, \ldots, \lambda_n\in K^\times$ such that $\lambda_1 x_1 + \ldots + \lambda_n x_n = 0$.

The above suggests that we may use multicycles to think of matroid theory as a sort of algebraic theory.  From this perspective, it is natural to ask for the axioms of this theory, i.e., to find a cryptomorphic description of matroids in terms of multicycles.  To this end we have the following result. For the notations concerning multisets, see Section \ref{subsection: multi}.

\begin{nothmb}[Theorem \ref{theorem: multicycle main thm}]Let $M$ be a matroid on $E$.  Then the following hold.
\begin{enumerate}
\item 
If $T_1, T_2$ are multicycles which both contain $x$, then $T_1 \backslash \{x\} \sqcup T_2 \backslash \{x\}$ is also a multicycle.\footnote{From an algebraic perspective, it may seem more natural to impose a condition of the following form: if $T_1, T_2$ are multicycles with $x\in T_1$ and $-x\in T_2$ then $T_1 \backslash \{x\} \sqcup T_2 \backslash \{-x\}$ is a multicycle.  This can be thought of as an analogue of the cancellation rule stating that if $y_1 + \ldots + y_n + x = 0$ and $z_1 + \ldots + z_m - x = 0$ then $y_1 + \ldots + y_n + z_1 + \ldots + z_m = 0$.  In the theorem, the minus sign is omitted because we think of each element of a matroid as being its own additive inverse since $\{x, x\}$ is always a multicycle.}
\item 
$\emptyset$ is a multicycle.
\item 
For any multisubset $T\sqsubseteq E$, $(T \sqcup \{x\}) \sqcup \{x\}$ is a multicycle if and only if either $T$ or $T \sqcup \{x\}$ is. 
\item Suppose $T_1, T_2$ are multicycles and $S\sqsubseteq\hat{M}$ is a multisubset with $S\leq T_1$ and $S\leq T_2$.  Then $(T_1\sqcup T_2) \backslash S$ is a multicycle.
\end{enumerate}
Conversely, let $E$ be a set and fix a collection of multisubsets satisfying the above axioms.  Then these multisubsets are the multicycles for a unique matroid $M$ with underlying set $E$.
\end{nothmb}

We also prove similar theorems to Theorem B for oriented matroids (see Proposition \ref{proposition: oriented multicycle characterization}) and for valuated matroids (see Theorem \ref{theorem: valuated multicycles}). In fact, by appealing to the theory of matroids over idylls, we generalize Theorem B to include oriented matroids (matroids over the sign hyperfield $\mathbb{S}$) and valuated matroids (matroids over the tropical hyperfield $\mathbb{T}$) as follows. 

For an idyll $K$ and a matroid $M$ over $K$ on a finite set $E$, we let $\hat{M}$ be the quotient of $K\times E$ which collapses $\{0\} \times E$ to a point $0$.

\begin{nothmc}[Proposition \ref{proposition: characterization of matroids over KST}]
Let $K = \mathbb{K}$ (resp. $K = \mathbb{S}$ or $K = \mathbb{T}$).  Let $M$ be a matroid over $K$.  Let $\mathcal{T}$ be the set of $\hat{M}$-multicycles.\footnote{By $\hat{M}$-multicycles, we mean the multicycles defined for matroids, oriented matroids, and valuated matroids, respectively.}  Then $\mathcal{T}$ satisfies the following.
\begin{enumerate}
    \item 
$\emptyset\in \mathcal{T}$.
    \item 
Let $T\in \mathcal{T}$ and $a\in K$.  Then $aT\in \mathcal{T}$.
    \item 
Let $a_1, \ldots, a_n \in K$, $x\in \hat{M}$ and $T\sqsubseteq\hat{M}$.  Then $T\sqcup\{a_1x, \ldots, a_nx\}\in \mathcal{T}$ if and only if there is some $b\in a_1 + \ldots + a_n$ such that $T\sqcup \{bx\}\in\mathcal{T}$.
    \item 
Let $T_1, T_2\in \mathcal{T}$ and $x\in \mathrm{supp}(T_1) \cap -\mathrm{supp}(T_2)$. Then $(T_1\backslash\{x\}) \sqcup (T_2 \backslash \{-x\})\in \mathcal{T}$.
    \item 
For any $T_1, T_2 \in \mathcal{T}$ and any multiset $S$ such that $S\leq T_1$ and $S\leq T_2$, we have $T_1 \sqcup T_2 \backslash S \in \mathcal{T}$.
\end{enumerate}
Conversely any collection of finite multisubsets of $\hat{M}$ satisfying the above is the set of $\hat{M}$-multicycles for a unique matroid $M$ over $K$.    
\end{nothmc}

In attempting to generalize Theorem C to matroids over  fusion idylls (Definition \ref{definition: fusion idyll}), we noticed that there is a nice module-theoretic description for matroids over idylls. For each fusion idyll $K$, we define notions of $K$-premodule and $K$-module (Definition \ref{definition: module over idyll}). Then, we prove the following.

\begin{nothmd}[Theorem \ref{theorem: Multicycles give modules over idylls}]
Let $K$ be one of $\mathbb{K}$, $\mathbb{S}$, or $\mathbb{T}$.  Let $M$ be a matroid over $K$, and $\mathcal{T}$ be the set of $\hat{M}$-multicycles.  Then
\begin{enumerate}
    \item $(\hat{M}, \mathcal{T})$ is a $K$-premodule.
    \item Let $a_1, \ldots, a_n\in K$, $x\in \hat{M}$ and $T\sqsubseteq \hat{M}$.  $T \sqcup \{a_1x, \ldots, a_nx\}\in \mathcal{T}$ if and only if there exists $b\in K$ such that  $a_1 + \ldots + a_n + (-b)\in N_K$ and $T\sqcup\{bx\}\in \mathcal{T}$.
    \item For any $T_1, T_2 \in \mathcal{T}$ and any multiset $S$ such that $S\leq T_1$ and $S\leq T_2$, we have $T_1 \sqcup T_2 \backslash S \in \mathcal{T}$.
\end{enumerate}
Conversely any collection of finite multisubsets of $\hat{M}$ satisfying the above is the set of $\hat{M}$-multicycles for a unique matroid over $K$.  Furthermore, $M$ is simple if and only if $(\hat{M}, \mathcal{T})$ is a $K$-module.    
\end{nothmd}

For ordinary matroids, a vector is just a union of circuits. For matroids over idylls, a notion of vectors also exists as a suitable generalization of a union of circuits. The following theorem characterizes multicycles in terms of vectors. By a vector set, we mean the support of vector with coefficients (Definition \ref{definition: vector set}), i.e., for a vector $\psi:V \to E$, the support of $\psi$ is $\{(\psi(x),x) \mid \psi(x) \neq 0\}$.

\begin{nothme}[Theorem \ref{theorem: strict covector characterization of multicycles}]
 Let $K$ be one of $\mathbb{K}, \mathbb{S}, \mathbb{T}$.  Let $M$ be a matroid over $K$.  Then the set of $\hat{M}$-multicycles is the minimal family $\mathcal{T}$ of finite multisubsets of $\hat{M}$ such that $\mathcal{T}$ contains all vector sets and such that $(M, \mathcal{T})$ is a $K$-premodule.  If $M$ is simple, the same property holds with $K$-premodule replaced by $K$-module.   
\end{nothme}

It is worth noting that Theorem E naturally gives a definition of multicycles that works over an arbitrary fusion idyll. To give some intuition for the minimal families, consider a simple matroid $M$ over a field $K$ on a finite set $E$, i.e., $M$ consists of a subset $E$ of some vector space $V$.  We have an inclusion $\hat{M}\subseteq V$ whose image consists of scalar multiples of $E$.  By restricting the $K$-module structure on $V$, we get one on $\hat{M}$, and this is precisely the one obtained via multicycles.  More concretely, $\{a_1x_1, \ldots, a_nx_n\}\sqsubseteq \hat{M}$ is a multicycle if and only if $\sum a_i x_i = 0$. See, Proposition \ref{proposition: simple linear} for details.

As a direct application, we prove the following which hints at a potential way to find a proper notion of morphisms for matroids over (perfect) fusion idylls. Example \ref{example: strong maps} suggests that this may be a suitable way to define morphisms between matroids over idylls.

\begin{nothmf}[Theorem \ref{theorem: comparison with Jarra-Lorscheid-Vital}]
Let $M_1, M_2$ be matroids over a (perfect) fusion idyll $K$ with underlying sets $E_1, E_2$.  There is a one to one correspondence between morphisms $M_1\rightarrow M_2$ (in the Jarra-Lorscheid-Vital sense) and homomorphisms $\hat{M_1}\rightarrow\hat{M_2}$ which are injective away from zero.    
\end{nothmf}

\bigskip

\textbf{Acknowledgment} J.~Jun was partially supported by NSF LEAPS-MPS (DMS-2532394) and AMS-Simons Research Enhancement Grant for Primarily Undergraduate Institution (PUI) Faculty during the writing of this paper. The authors thank Chris Eppolito for helpful discussions during the preparation of this paper.

\bigskip

\textbf{AI Statement} AI was used to correct typos and grammatical errors as well as to find some references. All mathematics in this paper was done by humans.

\section{Preliminaries}\label{section: preliminaries}

\subsection{Multisets}\label{subsection: multi}

Recall that a multiset is a set which may contain repeated elements. For instance, as multisets, $\{1,1,2\}$ and $\{1,2\}$ are different. One can formalize this notion as a map $T: M\rightarrow \mathbb{N}$. For each $x \in T$, we call $T(x)$ the multiplicity of $x$. Likewise, a multisubset $T$ of a set $E$ is similar to a subset, but may contain repeated elements. We will use the following terminology. 

\begin{terminology}\label{term: multiset}
Let $T$ be a multiset. 
\begin{enumerate}
    \item 
The underlying set of a multiset $T$ is the set of elements in $T$ without repetition; it will be denoted $\text{supp}(T)$, called the support or the underlying set of $T$. 
\item 
For $k \in \mathbb{N}$, we write $T_{\leq k}$ for the multiset obtained by deleting duplicate elements after the $k^{th}$; in the function perspective this is $x\mapsto \min(k, T(x))$. 
\item 
For any $t\in T$, we write $T \backslash \{t\}$ for the multiset with one copy of $t$ removed (so we may still have $t\in T \backslash \{t\}$ if $t$ had multiplicity greater than $1$).
\item 
For two multisets $P, T$, we let $P \sqcup T$ denote the multiset union; when viewing a multiset as a function, this corresponds to summation.
\item 
For multisets $S, T$ we define $S\sqsubseteq T$ to mean that every element of $S$ appears at least once in $T$, i.e., $\supp(S) \subseteq \supp(T)$. We write $S\leq T$ to mean no element appears more times in $S$ than in $T$. 
\end{enumerate}
\end{terminology}

All matroids are assumed to be finite. For a matroid $M$ on $E$ and for a multisubset $T$ of $E$, we let $\text{cl}(T):=\text{cl}(\supp(T))$, the closure of $\supp(T)$.  Similarly $\mathrm{rk}(T)$ is the rank of the support of $T$.

\subsection{Closure operators of valuated matroids}\label{subsection: prelim val}

In Section \ref{section: valuated matroids}, we will need a notion of closure operators for valuated matroids introduced in \cite{jun2026closure} which we recall below. In \cite{jun2026closure}, the results are written in terms of the tropical semifield $\mathbb{R}_{\max}$, but except the statement concerning $\mathbb{R}_{\max}$-modules, the same results hold with the tropical hyperfield $\mathbb{T}$ (viewed as an idyll), which has the same multiplication and the tropical addition is encoded through the null set. See, Example \ref{example: idylls} for the definition of $\mathbb{T}$ which has the underlying set $\mathbb{R}\cup\{-\infty\}$. In Section \ref{section: valuated matroids}, we will discuss module-valued covectors in the semiring setting, where we will view $\mathbb{R}\cup \{-\infty\}$ as the tropical semifield, denoted by $\mathbb{R}_{\max}$.

Let $M$ be a valuated matroid on a finite set $E$ and $\hat{M}$ be the quotient of $\mathbb{T}\times E$ which collapses $\{-\infty\}\times E$ to a point, denoted by $\textbf{0}$. For the notational convenience, we will denote $-\infty \in \mathbb{T}$ by $\textbf{0}$ as well. 

We denote $(a,x) \in \hat{M}$ by $ax$. $\hat{M}$ comes with a partial order induced from $\mathbb{T}$ as follows:
\[
ax \leq by \iff \text{ either both sides are $\textbf{0}$ or $x=y$ and $a \leq b$.}
\]

\begin{mydef} \cite[Definition 3.2]{jun2026closure}\label{definition: circuit sets}
Let $M$ be a valuated matroid on a finite set $E$. A finite subset $C\subseteq \hat{M}$ is called a \emph{circuit set} if there is some circuit $c: E\rightarrow \mathbb{T}$ of $M$ such that $C = \{c(x)x \mid c(x)\neq \textbf{0}\}$, where $c(x)x:=(c(x),x)$.
\end{mydef}

\begin{mydef}\cite[Definition 3.5]{jun2026closure}\label{definition: flat of val mat}
Let $M$ be a valuated matroid on a finite set $E$. A \emph{flat} of $M$ is a nonempty subset $F\subseteq\hat{M}$ satisfying the following two conditions:
\begin{enumerate}
    \item 
$F$ is downward closed, i.e.,  $vx\in F$ and $u\leq v$ implies $ux\in F$. 
\item 
For any circuit set $C$ and any $x\in C$, if $C\backslash \{x\}\subseteq F$ then $x\in F$. 
\end{enumerate}
\end{mydef}

\begin{mydef}\cite[Definition 3.7]{jun2026closure}
Let $M$ be a valuated matroid on a finite set $E$.
\begin{enumerate}
    \item 
For $A\subseteq\hat{M}$, we define its \emph{closure} $\mathrm{cl}(A)$ as the intersection of all flats containing $A$.
    \item 
A flat is \emph{finitely generated} if it is the closure of a finite set. 
\end{enumerate}
\end{mydef}

The following proposition shows that for linear valuated matroids, flats plays a role of subspaces of $\mathcal{O}_K$-submodules. 

\begin{pro}\cite[Proposition 3.8]{jun2026closure}\label{proposition: flats of linear valuated matroids}
Let $V$ be a vector space over a valued field with surjective valuation $v$ and $M$ the a linear valuated matroid induced by a finite set $E\subseteq V$.  Given an $\mathcal{O}_K$-submodule $N\subseteq V$, let 
\begin{equation}
    F_N = \{ v(c) x \mid x\in E, c\in K, cx\in N\}.
\end{equation} 
Then, the following hold. 
\begin{enumerate}
    \item 
$F\subseteq \hat{M}$ is a flat if and only if $F = F_N$ for some $N$.
    \item 
If $F\subseteq \hat{M}$ is a flat, there is exactly one finitely generated $\mathcal{O}_K$-submodule $N\subseteq V$ such that $N$ is generated by elements which have the form $ax$ for $a\in \mathbb{T}$ and $x\in E$ and such that $F = F_N$.  In particular, flats of $M$ are in one-to-one correspondence with $\mathcal{O}_K$-submodules of $V$ which are generated by elements of this form.
\end{enumerate}
\end{pro}

In \cite{jun2026closure}, Jun and Tolliver proved the closure definition of valuated matroids as follows. 

\begin{mythm}\cite[Proposition 3.18]{jun2026closure}\label{theorem: valuated closure axioms}
Let $E$ be a finite set.  There is a one-to-one correspondence between valuated matroids on $E$ and algebraic closure operators on $\hat{M}$ satisfying the following:
\begin{enumerate}
    \item 
$\textbf{0}\in\mathrm{cl}(\emptyset)$.
    \item 
    For any $S\subseteq \hat{M}$ and $a\in \mathbb{T}^\times$, $\mathrm{cl}(aS) = a \mathrm{cl}(S)$. 
    \item 
For any $S\subseteq \hat{M}$, $\mathrm{cl}(S)$ is downward closed.
    \item 
Let $S\subseteq\hat{M}$ and let $x,y\in E$ and $a\in \mathbb{T}$.  Suppose there is some $b\in \mathbb{T}$ such that $ax\in \mathrm{cl}(S\cup\{by\})$.  Then there is some $c\leq b$ such that $ax\in \mathrm{cl}(S\cup\{cy\})$ and $cy\in \mathrm{cl}(S \cup\{ax\})$.
    \item 
Let $S\subseteq\hat{M}$ and let $x\in E$ and $a, b\in \mathbb{T}$.  Suppose $ax\in \mathrm{cl}(S \cup \{bx\})$ and that $b < a$.  Then $ax\in \mathrm{cl}(S)$.
\end{enumerate}
\end{mythm}

\subsection{Matroids over idylls} \label{subsection: matroids over idylls}

In this subsection, we recall the definition of matroids over idylls. We refer the reader to \cite{jarra2024quiver} for details. All groups will be multiplicative abelian groups. By a pointed group, we mean a group $G$ together with an absorbing element $0$ such that $0\cdot g = 0$ for all $g \in G$.

\begin{mydef}
An \emph{idyll} is a pair $(F,N_F)$, where $F$ is a pointed group and $N_F$ is a proper ideal of $\mathbb{N}[F]$ (group semiring)  such that for each $a \in F^\times:=F\backslash \{0\}$, $\exists!~b \in F^\times$ such that $a+b \in N_F$.
\end{mydef}

\begin{mydef}[Grassmann-Pl\"ucker function over idylls]
Let $F$ be an idyll and $E$ be a finite set. By a Grassmann-Pl\"ucker function on $E$ over $F$ of rank $r$, we mean a nonzero, alternating function $\mu:E^r \to F$ such that for any $\textbf{x}=(x_0,\dots,x_r) \in E^{r+1}$ and $\textbf{y}=(y_2,\dots,y_r) \in E^{r-1}$, we have
		\begin{equation}\label{eq: GP}
		\sum_{k=0}^r (-1)^k \mu(\textbf{x}_{\hat{k}})\cdot \mu(x_k,\textbf{y}) \in N_F\quad  \text{(GP-relation),}
		\end{equation}  
where $\textbf{x}_{\hat{k}}=\{x_0,\dots,x_{k-1},x_{k+1},\dots,x_r)$.
\end{mydef}

The following is one way to define matroids over idylls. 

\begin{mydef}[Matroids over idylls]
Let $F$ be an idyll and $E$ be a finite set. A matroid $M$ on $E$ over $F$ of rank $r$ is an equivalence class $M=[\mu]$ of Grassmann-Pl\"ucker functions on $E$ over $F$ of rank $r$, where $\mu \sim \mu'$ if $\mu = a\cdot \mu'$ for some $a \in F^\times$.
\end{mydef}

\begin{myeg}\label{example: idylls}
The following are major examples which unify various flavors of matroids. 
	\begin{enumerate}
\item 
Regular partial field $\mathbb{F}_1^\pm=\{-1,0,1\}$, $N_{\mathbb{F}_1^\pm}=\{m\cdot 1 +n \cdot (-1) \mid m=n\}$. $\mathbb{F}_1^\pm$-matroids are regular matroids. A matroid is regular if and only if it is the underlying matroid of a $\mathbb{F}_1^{\pm }$-matroid. 
\item
Krasner hyperfield $\mathbb{K}=\{0,1\}$, $N_\mathbb{K}=\{0\}\cup\{\sum a_i \mid \textrm{at least two $a_i \neq 0$}\}$. $\mathbb{K}$-matroids are (ordinary) matroids. 
\item 
Sign hyperfield $\mathbb{S}=\{-1,0,1\}$, $N_\mathbb{S}=\{0\}\cup\{\sum a_i \mid \textrm{the sum contains $-1$ and $1$}\}$. $\mathbb{S}$-matroids are oriented matroids. 
\item 
Tropical hyperfield $\mathbb{T}=\mathbb{R} \cup \{-\infty\}$, where $\mathbb{R}$ is viewed as an additive group, and $N_\mathbb{T}=\{-\infty\} \cup \{\sum a_i \mid \textrm{max of $\{a_i\}$ is attained at least twice}\}$.
$\mathbb{T}$-matroids are valuated matroids. 
		\end{enumerate}
\end{myeg}

\section{Multicycles in matroids}

In this section, we introduce a new cryptomorphism for matroids which we call \emph{multicycles}. All matroids are assumed to be finite unless otherwise stated. 

\begin{mydef}
Let $M$ be a matroid on $E$.  An \emph{$M$-multicycle} (or simply multicycle) is a multisubset $T$ of $E$ satisfying the following condition: for each flat $F$ of $M$, if $\supp(T\backslash\{x\}) \subseteq F$ for some $x \in T$, then $\supp(T) \subseteq F$.
\end{mydef}

\begin{rmk}
The main motivation to introduce multicycles comes from trying to embed matroids into mosaics \cite{nakamura2023categories} or fusion $\mathbb{F}_1^\pm$-modules as in Definition \ref{definition: module over idyll} - a sum like $x + x$ involving the same element twice is related to multicycles that contain $2$ copies of $x$; unlike a description in terms of circuits we do not need special cases for when the summands are equal. It also turns out to make describing strong maps nicer:  even if $T$ has no repeated elements, the multiset image $f(T)$ under a strong map $f$ might contain repeated elements (if $f$ is not injective).  It is shown in Proposition \ref{proposition: strong maps via multicycles} that $f$ is a strong map if and only if it sends multicycles to multicycles; if we defined multicycles to be sets this would be false except when $f$ is injective. 
\end{rmk}

\begin{myeg}
\begin{enumerate}
\item 
Let $M$ be a matroid on $E$. Then, any multisubset $T$ of $E$ satisfying the following condition is a multicycle:
\[
\supp(T\backslash \{x\}) = \supp(T), \quad \forall x \in T.
\]

    \item 
Let $M$ be the uniform matroid of rank 2 on $\{a,b,c,d\}$. Then, $\{a,b,c\}$ is a multicycle. Also $\{a,a,b,c\}$ is a multicycle. 
\item 
Let $N$ be a matroid on $\{a,b,c\}$ with bases $\mathcal{B}=\{\{a\},\{b\},\{c\}\}$, i.e., $N=U_{1,3}$. Then, $\{a,a\}$ is a multicycle of $N$, but $\{a\}$ is not a multicycle of $N$. 
\end{enumerate}
\end{myeg}

The following  lemma rephrases multicycles in terms of the closure operator and relates this to a certain type of equivalence relations (bend relations) inside a geometric lattice.

\begin{lem}\label{lemma: closure lemma}
Let $M$ be a matroid on $E$.  Let $T=\{x_1, \ldots, x_n\}$ be a multisubset of $E$.  The following are equivalent.
\begin{enumerate}
    \item
    $T$ is a multicycle.
    \item 
    For all $x \in T$, 
    \begin{equation}
        x\in \mathrm{cl}(\supp(T\backslash\{x\})).
    \end{equation}
    \item 
    Let $\ell_i = \mathrm{cl}(x_i)$.  Then for all $k$, the following holds inside the lattice of flats:
    \begin{equation}
        \bigvee_{i\neq k} \ell_i = \bigvee_i \ell_i
    \end{equation}
\end{enumerate}
\end{lem}
\begin{proof}
(1) and (2) are clearly equivalent by definition. The equivalence with (3) comes from the fact that for $A,B \subseteq E$, one has $\mathrm{cl}(A) \vee \mathrm{cl}(B) = \mathrm{cl}(A \cup B)$.
\end{proof}

\begin{myeg}
Let $M$ be a matroid on $E$. Suppose that $M$ is a linear matroid over an infinite field.  Let $x_1, \ldots, x_n\in E$ be possibly non-distinct elements.  We claim $\{x_1, \ldots, x_n\}$ is a multicycle if and only if there are nonzero scalars $\lambda_1, \ldots, \lambda_n$ with $\sum \lambda_i x_i = 0$.  For the only if direction, the latter equation implies for any $k$ that
\begin{equation}
x_k = -\sum_{i\neq k} \frac{\lambda_i}{\lambda_k}x_i \in \mathrm{cl}(\{x_i\mid i\neq k\}).
\end{equation}
For the other direction, suppose $\{x_1, \ldots, x_n\}$ is a multicycle and consider a linear relation $\sum_i \theta_i x_i = 0$ which has the maximum number of nonzero coefficients.  We are done unless $\theta_k = 0$ for some $k$.  By assumption $x_k \in \mathrm{cl}(\{x_i\mid i\neq k\})$.  This yields a linear relation of the form $\sum_i \beta_i x_i = 0$ where $\beta_k = 1$.  Choose some nonzero scalar $u$ such that $u\neq -\theta_i^{-1}\beta_i$ for any $i$ with $\theta_i\neq 0$.  Then $\sum (\beta_i + u\theta_i) x_i = 0$ is a linear relation with more nonzero coefficients. 
\end{myeg}

The same technique can be used for algebraic matroids.  As in the linear case, the notion of multicycle is morally a stronger form of the notion of dependent multiset, where we require that the dependence involves every variable in a nonsuperficial way.

\begin{myeg}
Let $K$ be field, $E$ be a finite subset of an extension of $K$ and $M$ be the algebraic matroid on $E$.  Let $T = \{a_1, \ldots, a_n\}\sqsubseteq E$.  We claim  that $T$ is a multicycle if and only if there is a polynomial $p\in K[x_1, \ldots, x_n]$ such that $p(a_1, \ldots, a_n) = 0$ and for all $i$, $p(a_1, \ldots, a_{i - 1}, x, a_{i + 1}, \ldots, a_n)$ is not the zero polynomial.  Note that the last condition is equivalent to the statement that there exist $b_1, \ldots, b_n$ over an extension of $K$ (in fact any infinite extension) for which $p(a_1, \ldots, a_{i - 1}, b_i, a_{i + 1}, \ldots, a_n)\neq 0$ for all $i$.

To prove the claim, first note that $T$ is a multicycle if and only if for all $i$, $a_i\in \mathrm{cl}(E \backslash \{a_i\})$, i.e., $a_i$ is algebraic over $K(a_1, \ldots, a_{i-1}, a_{i+1}, \ldots, a_n)$.  This in turn is equivalent to the existence of $p_i\in K[x_1, \ldots, x_n]$ such that $p_i(a_1, \ldots, a_n) = 0$ and $p_i(a_1, \ldots, a_{i-1}, x, a_{i + 1}, \ldots, a_n) \neq 0$.  One direction of the claim is now trivial - just take $p_i = p$ for all $i$.  

For the other direction, suppose there exist $p_i$ as above.  Let $k$ be a sufficiently large integer and let
\begin{equation}
    p(x_1, \ldots, x_n) = \sum_{i=1}^n x_i^k p_i(x_1, \ldots, x_n).
\end{equation}
Clearly $p(a_1, \ldots, a_n) = 0$ (in fact each term above vanishes).  Moreover, there is some polynomial $r$ of degree $< k$ such that
\begin{equation}
    p(a_1, \ldots, a_{i - 1}, x, a_{i + 1}, \ldots, a_n) = x^k p_i(a_1, \ldots, a_{i - 1}, x, a_{i + 1}, \ldots, a_n) + r(x).
\end{equation}
In particular, this expression is not the zero polynomial, establishing the claim.
\end{myeg}

As a further example, we give a characterization of multicycles with 3 elements.

\begin{myeg}\label{example: nakamura-reyes}Let $M$ be a simple pointed matroid with underlying set $E$ and let $0\in E$ denote the unique loop.  In \cite{nakamura2023categories}, Nakamura and Reyes define a (non-associative) multivalued binary operator $+: E\times E\rightarrow 2^E$ (where $2^E$ denotes the power set) by
\begin{equation}
    x + y = \begin{cases}
\mathrm{cl}(\{x,y\}) \backslash \{x,y,0\}, & x \neq y \\
\{x,0\}, & x = y \neq 0.
\end{cases}
\end{equation}
The relation $z\in x + y$ is symmetric under interchanging $x, y, z$; this follows either from the matroidal closure axiom or the reversibility property of mosaics that is discussed in the aforementioned paper.

We claim that $\{x, y, z\}$ is a multicycle if and only if $z\in x+y$.  By symmetry, we consider the cases $x = y = z$, $x = y\neq z$, or all are distinct.  In the first case, we have $x\in x+x$ and $\{x, x, x\}$ is a multicycle.  Next we consider the case where $x = y \neq z$.  $\{x, x, z\}$ is a multicycle if and only if $z\in \mathrm{cl}(\{x, x\}) = \{0, x\}$ (plus the vacuous condition $x\in \mathrm{cl}(\{x, z\})$).  This in turn is equivalent to $z \in x+ x$.

Finally we consider the case where $x, y, z$ are distinct.  First assume one of them is zero; by symmetry we may assume $z = 0$.   $\{x, y, 0\}$ cannot be a multicycle; otherwise we'd have $x\in \mathrm{cl}(\{y, 0\}) = \{y, 0\}$ contradicting distinctness.  Now assume $x, y, z$ are nonzero.  By symmetry, $z\in x+ y$ is equivalent to the conjunction $z\in x + y$, $x \in y + z$, and $y \in x+z$.  This in turn is equivalent to $z\in\mathrm{cl}(\{x, y\})$, $x\in\mathrm{cl}(\{y,z\})$, and $y\in \mathrm{cl}(\{x, z\})$.  These properties together are equivalent to $\{x, y, z\}$ being a multicycle.
\end{myeg}

One can also describe multicycles in terms of circuits.  They turn out to be closely related to unions of circuits. In what follows, we will consider the empty set as a union of circuits since it can be viewed as the union of an empty family of circuits.

\begin{lem}\label{lemma: circuit union lemma}
Let $M$ be a matroid on $E$ and $T$ be a multisubset of $E$.  $T$ is a multicycle if and only if there is some $S\subseteq E$ such that the following three conditions occur:
\begin{enumerate}
    \item 
$S$ can be written as a union of circuits.
    \item 
Every element of $T$ that occurs only once belongs to $S$. 
    \item 
$S\subseteq \supp(T)$.
\end{enumerate}
\end{lem}
\begin{proof}
Suppose that $T$ is a multicycle.  Then for all $x\in T$, $x\in\mathrm{cl}(T \backslash \{x\})$.  Let $U$ be the set of elements that occur in $T$ exactly once. If $U$ is the empty set, we let $S$ be the empty set. If not, by Lemma \ref{lemma: closure lemma}, we see that for all $x\in U$, there is some circuit $C_x$ with $x\in C_x$ and $C_x \backslash\{x\}\subseteq T \backslash \{x\}$ (here we need $x\in U$ to rule out the case $x\in T \backslash \{x\})$.  For each $x\in U$ choose a circuit $C_x$ as above and let $S = \bigcup_{x\in U} C_x$.  Then clearly $U\subseteq S$ and $S$ is contained in the support of $T$.

Conversely suppose there is some subset $S$ which is a union of circuits such that $U\subseteq S$ and $S$ is contained in $\supp(T)$. If $S$ is empty, then $U$ is empty, and hence every element in $T$ occurs at least twice. In this case, clearly $T$ is a multicycle. Now, suppose that $S$ is a nonempty union of circuits. Let $F$ be a flat.  Let $x\in T$ be such that the underlying set of $T \backslash \{x\}$ is contained in $F$.  If $x\not\in U$ then $x\in T \backslash \{x\}$ so $x\in F$ as desired.  On the other hand, if $x\in U$ then $x\in S$ so there is some circuit $C$ with $x\in C\subseteq S$.  Since $S \backslash \{x\}$ is contained in the underlying set of $T \backslash \{x\}$, $S\backslash \{x\}\subseteq F$, and hence $C\backslash \{x\}\subseteq F$.  This implies $x\in F$ because $C$ is a circuit and $F$ is a flat.
\end{proof}

From the proof of Lemma \ref{lemma: circuit union lemma}, we further obtain the following.

\begin{cor}\label{corollary: union circuits}
Let $M$ be a matroid on $E$ and $T\sqsubseteq E$.
$T$ is a multicycle if and only if for each $z\in T$ that occurs once there is a circuit $C$ with $z\in C\subseteq T$.
In particular a subset of $E$ (viewed as a multisubset without repeated elements) is a multicycle if and only if it is a union of circuits.  
\end{cor}

We could have alternatively used the condition of Lemma \ref{lemma: circuit union lemma} as a definition of multicycle.  To illustrate this condition we note that if we had used it as the definition then the strong circuit elimination axiom would have a simple statement in terms of multicycles.

\begin{myeg}

Let $M$ be a matroid on $E$.  Let $C_1, C_2$ be circuits with $e\in C_1\cap C_2$.  The strong circuit elimination axiom states that if $z\in C_1\cup C_2 \backslash (C_1 \cap C_2)$ then there is a circuit $C'\subseteq C_1 \cup C_2 \backslash \{e\}$ with $z\in C'$.  Consider the multiset $T = (C_1 \backslash \{e\}) \sqcup (C_2 \backslash \{e\})$, i.e. instead of working with $C_1 \cup C_2 \backslash \{e\}$, we count elements of $C_1\cap C_2 \backslash\{e\}$ twice.  Then the set of elements appearing once in $T$ is $C_1\cup C_2 \backslash (C_1 \cap C_2)$, while the set of all elements of $T$ is $(C_1\cup C_2) \backslash \{e\}$.  Thus using Lemma \ref{lemma: circuit union lemma} (or Corollary \ref{corollary: union circuits}), we can phrase the strong circuit elimination axiom as the statement that $T = (C_1 \backslash \{e\}) \sqcup (C_2 \backslash \{e\})$ is a multicycle for any circuits $C_1, C_2$ with common element $e\in C_1\cap C_2$.
\end{myeg}

Multicycles can be characterized in terms of independent sets as follows.

\begin{pro}Let $M$ be a matroid on $E$ and $T\sqsubseteq E$.  Then the following are equivalent.
\begin{enumerate}
    \item $T$ is a multicycle.
    \item For all $x\in T$, $\mathrm{rk}(T) = \mathrm{rk}(T \backslash\{x\})$.
    \item For any independent subset $I\subseteq T$ and any $x\in T$, there is an independent subset $J\subseteq T\backslash\{x\}$ with $|I| = |J|$.
    \item For any independent subset $I\subseteq T$ and any $x\in I$ that occurs exactly once in $T$, there is some $y\in \mathrm{supp}(T) \backslash I$ such that $(I \backslash \{x \}) \cup \{y\}$ is independent.
\end{enumerate}
\end{pro}
\begin{proof}
$T$ is a multicycle if and only if for any $x\in T$, $x\in \mathrm{cl}(T\backslash\{x\})$.  This in turn is equivalent to $\mathrm{rk}(T) = \mathrm{rk}(T \backslash \{x\})$.

Suppose (2) holds.  Let $I\subseteq T$ be independent and let $x\in T$.  Note that $|I| \leq \mathrm{rk}(T) = \mathrm{rk}(T \backslash \{x\})$.  So there is an independent subset $J\subseteq T \backslash \{x\}$ with $|J| \geq |I|$.  By deleting elements, we can obtain equality, so (3) holds.

Conversely, suppose (3) holds.  Let $I\subseteq T$ be an independent subset with $|I| = \mathrm{rk}(T)$.  Then there exists $J\subseteq T \backslash \{x\}$ such that $|J| = \mathrm{rk}(T)$, and hence $\mathrm{rk}(T) \leq \mathrm{rk}(T\backslash \{x\})$.  The reverse inequality is trivial so (2) holds.

To see that (3) implies (4), let $I\subseteq T$ be independent and let $x\in I$ be an element that occurs exactly once in $T$.  Then $I \backslash \{x\}\subseteq T \backslash\{x\}$ is independent, and by (3), there is some independent set $J\subseteq T\backslash \{x\}$ with $|J| = |I| = |I \backslash \{x\}| + 1$.  Also $x\not\in J$ since $x$ only occurs once in $T$.  By the exchange axiom there is some $y\in J \backslash (I\backslash\{x\}) = J\backslash I$ such that $I\backslash\{x\}\cup\{y\}$ is independent, establishing (4).

Conversely, suppose (4) holds. Let $I\subseteq T$ be independent and let $x\in T$.  If $x$ occurs multiple times in $T$ or if $x\not\in I$ then $I\subseteq T \backslash\{x\}$, and we obtain (3) by taking $J = I$.  So suppose $x\in I$ and $x$ occurs exactly once in $T$.  Then by (4) there exists $y\in \mathrm{supp}(T)\backslash I \subseteq T \backslash \{x\}$ such that we obtain (3) by letting $J = I \backslash\{x\} \cup \{y\}$.
\end{proof}

There is another characterization of multicycles in terms of a variant of the notion of restriction of matroids.

\begin{mydef}
Given a multisubset $T\sqsubseteq E$ and an element $x\in E$, we let $T_x$ be a set with cardinality equal to the number of times $x\in T$.  We let $E_T = \bigcup T_x$ be the set obtained by replacing each element $x$ with $|T_x|$ distinct elements.  For a matroid $M$ on $E$ and a multisubset $T\sqsubseteq E$, the restricted matroid $M|_T$ is the matroid on $E_T$ given by declaring a set $I$ to be independent if $\{x \mid I \cap T_x \neq\emptyset\}$ is independent in $M$ and for all $x\in E$, $|I \cap T_x| \leq 1$. 
\end{mydef}  

One may easily check that $M|_T$ is indeed a matroid on $E_T$. This construction essentially amounts to replacing each element $x\in E$ with a number of parallel copies equal to the number of times $x$ occurs in $T$.  If $T$ has no repeated elements, this is the usual restricted matroid given by deleting elements not in $T$.

\begin{myeg}
Let $M=U_{2,4}$ on $E=\{a,b,c,d\}$ and $T=\{a,a,b,c\} \sqsubseteq E$. Then we, have $E_T=\{a,a',b,c\}$. Then, $M|_T$ is the graphic matroid associated to the following graph (Figure~\ref{fig:matroid-graph}.). One can easily see that the simplification of $M|_T$ is $U_{2,3}$. 
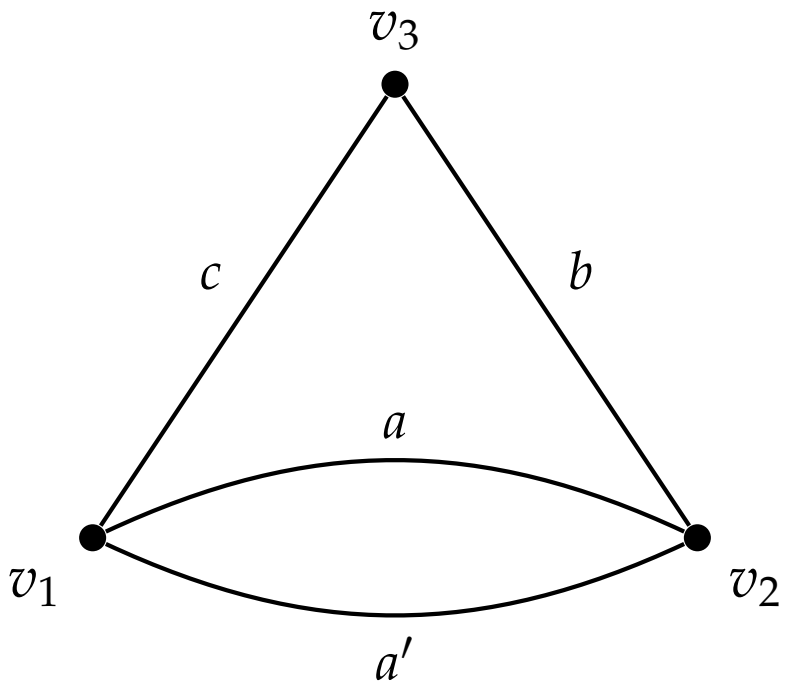
\begin{figure}[htbp]
  \centering
  \begin{tikzpicture}[
      vertex/.style={circle, fill=black, inner sep=1.8pt},
      lbl/.style={midway, font=\small}
    ]
    \node[vertex, label=below left:$v_1$]  (v1) at (0,0) {};
    \node[vertex, label=below right:$v_2$] (v2) at (4,0) {};
    \node[vertex, label=above:$v_3$]       (v3) at (2,3) {};

    \draw[thick] (v1) to[bend left=25]  node[lbl, above] {$a$}  (v2);
    \draw[thick] (v1) to[bend right=25] node[lbl, below] {$a'$} (v2);

    \draw[thick] (v2) -- node[lbl, above right] {$b$} (v3);
    \draw[thick] (v1) -- node[lbl, above left]  {$c$} (v3);
  \end{tikzpicture}
  \caption{A graph whose matroid is $M|_T$}
  \label{fig:matroid-graph}
\end{figure}
\end{myeg}

\begin{pro}
Let $M$ be a matroid on $E$ and let $T\sqsubseteq E$.  $T$ is a multicycle if and only if $M|_T$ has no coloops (or equivalently $E_T$ is a union of circuits).
\end{pro}
\begin{proof}
First, to see that a matroid is coloopless if and only if it is a union of circuits, we first note that a circuit (and hence a union of circuits) cannot contain a coloop since it cannot intersect a cocircuit in one element.  Conversely, for any element of a coloopless matroid, there is a basis lacking this element, and so there is an associated fundamental circuit which contains this element.

Let $\pi: E_T\to E$ be the map sending $T_x$ to $x$. Now suppose $T$ is a multicycle.  Let $z\in T_x$ for some $x\in E$.  Then in particular, $x\in T$.  Suppose first that $|T_x| = 1$. By Corollary \ref{corollary: union circuits}, there is a circuit $C$ such that $x\in C\subseteq T$.  Construct $C'\subseteq E_T$ by choosing one element of each $T_y$ for $y\in C$ (when $y = x$, the element we choose is $z$).  Then $C'$ is not independent, but for any $y\in C'$, $C'\backslash\{y\}$ is independent (as $\pi(C'\backslash\{y\}) = C\backslash\{\pi(y)\}$ is independent and contains no repeated elements).  Hence $C'$ is a circuit and $z\in C'\subseteq E_T$.  Next suppose $|T_x| > 1$, and let $w\in T_x$ be such that $w\neq z$.  If $x$ is a loop, then $\{z\}$ is dependent, hence a circuit.  Then we have $z\in \{z\}\subseteq E_T$.  If $x$ is not a loop then $\{w\}$ and $\{z\}$ are independent, but $\{w, z\}$ is dependent.  Hence $\{w, z\}$ is a circuit and we have $z\in \{w, z\}\subseteq E_T$.  In all cases, there is some circuit $C'$ with $z\in C'\subseteq E_T$, so $E_T$ is a union of circuits.

Conversely suppose $M|_T$ is a union of circuits.  Let $x$ occur once in $T$, and let $z\in T_x$ be the only element.  There is a circuit $C'$ of $M|_T$ with $z\in C'$.  $|C' \cap T_y| \leq 1$ for all $y\neq x$ since $C' \backslash \{z\}$ is independent and hence contains at most one element of $T_y$.  If $\pi(C')$ were independent, then $C'$ would be independent.  Hence $\pi(C')$ is dependent.  For any $y\in \pi(C')$, $C' \backslash (C' \cap T_y)$ is independent, and hence $\pi(C') \backslash y = \pi(C' \backslash (C' \cap T_y))$ is independent.  Hence $\pi(C')$ is a circuit, which clearly contains $x$ and is contained in $T$.  Thus $T$ is a multicycle by Corollary \ref{corollary: union circuits}.
\end{proof}

A matroid is completely characterized by its multicycles.  This can be done by describing any of flats, circuits, independent sets, or closure operations in terms of multicycles. To this end, we need the following definition.

\begin{mydef}\label{definition: minimal multicycle}
Let $M$ be a matroid on $E$. A multicycle $P$ of $E$ is \emph{minimal} if it is not possible to decrease the multiplicity of any element without it becoming empty or no longer being a multicycle.
\end{mydef}

\begin{pro}\label{proposition: multicycle and flats}
Let $M$ be a matroid on $E$.
\begin{enumerate}
    \item 
A multisubset $P$ of $E$ is a minimal nonempty multicycle if and only if it is either a circuit (with each element occurring once) or has the form $\{x, x\}$ for some nonloop $x$.
    \item 
Let $I\subseteq E$.  Then $I$ is independent if and only if there is no nonempty multicycle $T$ without repeated elements such that $T\subseteq I$.
    \item 
Let $F\subseteq E$.  Then $F$ is a flat if and only if for every multicycle $T$ and every $x\in T$ such that $F$ contains $\supp(T \backslash \{x\})$, one has $x\in F$.
    \item 
Let $S\subseteq E$.  Then $\mathrm{cl}(S)$ is the set of all $x$ such that there is some multicycle $T$ containing $x$ with  $\supp(T \backslash \{x\})\subseteq S$.  
    \item 
Let $S$ be a nonempty subset of $E$. Then $E\backslash S$ is a flat if and only if $S$ satisfies the property that $S$ does not contain exactly one element of any multicycle $T \sqsubseteq E$ (with multiplicity). In particular, $S$ is a cocircuit if and only if $S$ is minimal among all nonempty subsets satisfying the property. 
\end{enumerate}
\end{pro}
\begin{proof}
(1) It is easy to see from Corollary \ref{corollary: union circuits} that circuits and multisets of the form $\{x, x\}$ are minimal nonempty multicycles.  So, suppose $P$ is a minimal nonempty multicycle.  If $P$ contains a loop $x$, then minimality is violated unless $P = \{x\}$ (in which case $P$ is a circuit) since $\{x\}$ is a multicycle.  If $P$ contains a nonloop $x$ multiple times, then by minimality $P = \{x, x\}$ since the right side is a multicycle.  In the remaining case, $P$ is a nonempty multicycle which is a set. In this case, by Lemma \ref{lemma: circuit union lemma}, it is a nonempty union of circuits, and by minimality it must be a circuit.

(2) Suppose there is a multicycle $T$ without repeated elements with $T\subseteq I$.  Without loss of generality we may assume $T$ is minimal, so by (1), $T$ is a circuit.  Then $I$ is not independent.  Conversely, suppose $I$ is not independent.  Then take $T$ to be a circuit contained in $I$.

(3) One direction is just the definition of a multicycle. Suppose that $F\subseteq E$ satisfies the given condition. Since circuits are multicycles, this property in particular holds when $T$ is a circuit. But, this implies that $F$ is a flat.

(4) Since $\text{cl}(S)$ is a flat and any circuit is a multicycle, this directly follows from (3).

(5) First assume that $E\backslash S$ is a flat. By definition, for every multicycle $T$ and every $x \in T$ such that $E\backslash S$ contains $\supp(T \backslash \{x\})$, we have $x \in E\backslash S$. Suppose that $T$ is a multicycle and $x \in \supp(T) \cap S$. If $x$ occurs at least twice in $T$, then there is nothing to prove. So, let's assume that $x$ only occurs once in $T$. In this case, we have $x \not \in \supp(T \backslash \{x\})$. One may observe that $\supp(T \backslash \{x\}) \not \subseteq E\backslash S$; otherwise since $E\backslash S$ is flat, by (3) we have $x \in E\backslash S$, contradicting that $x \in S$. It follows that there exists an element in $\supp(T \backslash \{x\})$ which belongs to $S$, in particular, $S$ contains at least 2 distinct elements of $T$.

Conversely, suppose that $S$ satisfies the given condition. Let $T$ be a multicycle and $x \in T$ such that $\supp(T \backslash \{x\}) \subseteq E\backslash S$. By (3) it suffices to show $x \in E\backslash S$. Suppose that $x \not \in E\backslash S$. Then $x$ occurs exactly once in $T$ and at the same time $x \in S$. Therefore, there exists another element $y$ such that $x,y\in S \cap \supp(T)$. But, then we have
\[
y \in \supp(T \backslash \{x\}) \subseteq E\backslash S, 
\]
implying that $y \not \in S$, giving us a contraction. Therefore, $x \in E\backslash S$, and hence by (3), $E\backslash S$ is a flat. 

The second assertion readily follows since $S$ is a cocircuit if and only if $E\backslash S$ is a hyperplane of $M$, which occurs if and only if $E \backslash S$ is maximal among proper flats. 
\end{proof}

\begin{rmk}
In fact, one may easily describe the closure operator of matroid in terms of multicycles as follows: $\mathrm{cl}(S)$ is the set of $x$ such that $S \sqcup S \sqcup\{x\}$ is a multicycle.
\end{rmk}

\begin{pro}\label{proposition: properties of multicycles}
Let $M$ be a matroid on $E$. Then the following hold.
\begin{enumerate}
    \item 
If $T_1, T_2$ are multicycles and $S$ is a multisubset of $E$ with $S\leq T_1$ and $S\leq T_2$ then $(T_1 \sqcup T_2) \backslash S$ is a multicycle.
\item 
If $T_1, T_2$ are multicycles which both contain $x$, then $(T_1 \backslash \{x\}) \sqcup (T_2 \backslash \{x\})$ is also a multicycle.
\item 
$T$ is a multicycle if and only if $T_{\leq 2}$ is a multicycle.  In other words, repeating an element more than twice is no different from repeating it twice.
\item 
For any $x\in E$, $\{x, x\}$ is a multicycle.
\end{enumerate}
\end{pro}
\begin{proof}
(1): Let $F$ be a flat and suppose there is some $x\in (T_1\sqcup T_2) \backslash S$ such that the support of $(T_1\sqcup T_2) \backslash (S \sqcup \{x\})$ belong to $F$.  We may assume that $x\in T_1$. Then, we have
\[
(T_1 \backslash \{x\}) \leq (T_1 \backslash \{x\}) \sqcup (T_2 \backslash S)=(T_1\sqcup T_2) \backslash (S \sqcup \{x\}).
\]
In particular, $\supp(T_1\backslash \{x\}) \subseteq F$. Since $T_1$ is a multicycle, it follows that $x \in F$.

(2): Let $T_1, T_2$ be multicycles both containing $x$.  Let $y \in T_1$ and suppose $y\neq x$.  Then, we have
\begin{equation}
    x \in \mathrm{cl}(T_2 \backslash \{x\}) \subseteq \mathrm{cl}((T_1 \backslash \{x,y\}) \sqcup (T_2 \backslash \{x\})).
\end{equation}
It follows that
\begin{equation}\label{eq: closure}
\mathrm{cl}((T_1 \backslash \{x\} \sqcup T_2 \backslash \{x\}) \backslash \{y\}) = \mathrm{cl}(T_1 \backslash \{y\} \sqcup T_2).    
\end{equation}
The set \eqref{eq: closure} contains $\mathrm{cl}(T_1 \backslash \{y\})$ which contains $y$.  The same argument holds if $y\in T_2$ and $y\neq x$ by symmetry.  Thus for $y\in T_1 \backslash \{x\} \sqcup T_2 \backslash \{x\} $, unless $y = x$ one has
\begin{equation}
    y \in \mathrm{cl}((T_1 \backslash \{x\}  \sqcup T_2 \backslash \{x\} ) \backslash \{y\} ).
\end{equation}
Hence, it suffices to check the case when $y = x$ and $x\in T_1 \backslash \{x\} \sqcup T_2 \backslash \{x\}$, i.e.
\[
x\in (T_1 \backslash \{x\} ) \sqcup (T_2 \backslash \{x\} ).
\]
In this case one multicycle, say $T_1$, contains $x$ at least twice.  Then
\begin{equation}
    x \in \mathrm{cl}(T_2 \backslash \{x\}) \subseteq \mathrm{cl}((T_1 \backslash \{x,x\}) \sqcup (T_2 \backslash \{x\})) = \mathrm{cl}((T_1 \backslash \{x\} \sqcup T_2 \backslash \{x\}) \backslash \{x\}),
\end{equation}
showing that $T_1 \backslash \{x\} \sqcup T_2 \backslash \{x\}$ is a multicycle.

(3): This follows from our characterization of multicycles in terms of unions of circuits - this only used the set of all elements of the multicycle and the set of all elements that occur once.  

(4): This is clear.
\end{proof}

\begin{pro}\label{proposition: another property}
Let $M$ be a matroid on $E$.  Let $x, y_1, \ldots, y_n\in E$ (not necessarily distinct).  Then $\{x, x, y_1, \ldots, y_n\}$ is a multicycle if and only if at least one of $\{x, y_1, \ldots, y_n\}$ and $\{y_1, \ldots, y_n\}$ is a multicycle.
\end{pro}
\begin{proof}
Suppose first that $\{x, y_1, \ldots, y_n\}$ is a multicycle. By Proposition \ref{proposition: properties of multicycles}, $\{x, x\}$ is also a multicycle, and also 
\begin{equation}
    \{x, x, y_1, \ldots, y_n\} = (\{x, y_1, \ldots, y_n\} \sqcup \{x, x\}) \backslash \{x\}
\end{equation}
is a multicycle. On the other hand if $\{y_1, \ldots, y_n\}$ is a multicycle, then so is
\begin{equation}
\{x, x, y_1, \ldots, y_n\} = \{ y_1, \ldots, y_n\} \sqcup \{x, x\}.
\end{equation}
Now, suppose $\{x, x, y_1, \ldots, y_n\}$ is a multicycle.  For each $k$, we have
\begin{equation}
    y_k \in \mathrm{cl}(x, x, y_1, \ldots, y_{k-1}, y_{k+1}, \ldots, y_n) = \mathrm{cl}( x, y_1, \ldots, y_{k-1}, y_{k+1}, \ldots, y_n).
\end{equation}
Suppose $\{y_1, \ldots, y_n\}$ is not a multicycle.  It suffices to show we also have
\begin{equation}
x \in \mathrm{cl}(y_1, \ldots, y_n)
\end{equation}
because then $\{x, y_1, \ldots, y_n\}$ is a multicycle.  

Since $\{y_1, \ldots, y_n\}$ is not a multicycle, some element (without loss of generality $y_n$) is not contained in the closure of the others.  So we have $y_n \in \mathrm{cl}(x, y_1, \ldots, y_{n-1}) \backslash\mathrm{cl}(y_1, \ldots, y_{n-1})$. From the exchange property of the closure of $M$, we have
\[
x\in\mathrm{cl}(y_1, \ldots, y_n), 
\]
showing that $\{x,y_1,\dots,y_n\}$ is a multicycle.
\end{proof}

We now prove a cryptomorphism in terms of multicycles.

\begin{mythm}\label{theorem: multicycle main thm}
Let $M$ be a matroid on $E$.  Then the following hold.
\begin{enumerate}
    \item 
If $T_1, T_2$ are multicycles which both contain $x$, then $T_1 \backslash \{x\} \sqcup T_2 \backslash \{x\}$ is also a multicycle.
\item 
$\emptyset$ is a multicycle.
\item 
For any multisubset $T\sqsubseteq E$, $(T \sqcup \{x\}) \sqcup \{x\}$ is a multicycle if and only if either $T$ or $T \sqcup \{x\}$ is. 
\item Suppose $T_1, T_2$ are multicycles and $S\sqsubseteq E$ is a multisubset with $S\leq T_1$ and $S\leq T_2$.  Then $(T_1\sqcup T_2) \backslash S$ is a multicycle.
\end{enumerate}
Conversely, let $E$ be a set and fix a collection of multisubsets satisfying the above axioms.  Then these multisubsets are the multicycles  for a unique matroid $M$ with underlying set $E$.
\end{mythm}
\begin{proof}
First, we note that the given conditions implies that $T$ is a multicycle if and only if $T_{\leq 2}$ is a multicycle.  In other words, repeating an element more than twice is no different from repeating it twice. In fact, if $T\sqcup\{x,x,x\}$ is a multicycle then either $T\sqcup\{x,x\}$ or $T\sqcup\{x\}$ is a multicycle by condition (3).  In the later case, by condition (1) together with the observation that $\{x,x\}$ is a multicycle by (2) and (3), we see that $T\sqcup\{x,x\}$ is a multicycle.

We already proved in Proposition \ref{proposition: properties of multicycles} that (1), (2), and (4) hold. Finally, (3) follows from Proposition \ref{proposition: another property}.

Conversely, let $E$ be a set, and fix a collection $\mathcal{T}$ of multisubsets satisfying the above axioms.  For each $S\subseteq E$, define the following set:
\[
\mathrm{cl}(S)=\{x \in E \mid \exists~T \in \mathcal{T} \textrm{ such that } x \in T \textrm{ and } T \backslash\{x\}\sqsubseteq S\}.
\]
We claim that $\textrm{cl}$ is the closure of a matroid. In fact, it is trivial that $S\subseteq S'$ implies $\mathrm{cl}(S)\subseteq\mathrm{cl}(S')$, and $S\subseteq\mathrm{cl}(S)$ follows because $\{x, x\}\in \mathcal{T}$ for any $x$ by the axiom (3).  

To show $\mathrm{cl}(\mathrm{cl}(S))\subseteq\mathrm{cl}(S)$, let $x\in \mathrm{cl}(\mathrm{cl}(S))$.  Among all $T\in\mathcal{T}$ such that $x\in T$ and $T\backslash\{x\}\subseteq\mathrm{cl}(S)$, choose the one with a minimal number (with multiplicity) of elements not contained in $S$.  If all elements of $T\backslash\{x\}$ are in $S$, then $x\in \mathrm{cl}(S)$ as desired.  Otherwise choose $y\in T\backslash\{x\}$ with $y\not\in S$.  Since $y\in \mathrm{cl}(S)$, there exists $U\in\mathcal{T}$ with $y\in U$ and $U\backslash\{y\}\sqsubseteq S$.  Let $T' = (T \backslash\{y\}) \sqcup (U\backslash\{y\})$.  Then $x\in T'$ and $T'\backslash\{x\} \sqsubseteq \mathrm{supp}(T\backslash \{x\}) \cup \mathrm{supp}(U) \subseteq \mathrm{cl}(S)$.  Additionally $T'$ has one fewer element not in $S$ than $T$ does ($y$ occurs one fewer time because $y\not\in U\backslash\{y\}\subseteq S$) and (4) implies $T'\in \mathcal{T}$.  This contradicts minimality so $\mathrm{cl}$ is a closure operator.

To see $\mathrm{cl}$ is the closure operator for a matroid, we check the exchange axiom.  Let $y\in \mathrm{cl}(S\cup\{x\})\backslash\mathrm{cl}(S)$.  Then there is $T\in\mathcal{T}$ such that $y\in T$ and $T\backslash\{y\}\sqsubseteq S \cup \{x\}$.  By axiom (4), we may assume without loss of generality that $x$ occurs at most once in $T$.  Furthermore, we must have $x\in T$ since $y\not\in \mathrm{cl}(S)$.  Thus $x$ occurs exactly once in $T$.  Now $T\backslash\{x\}\sqsubseteq S \cup \{y\}$ so $x\in \mathrm{cl}(S\cup \{y\})$, showing that $\mathrm{cl}$ satisfies the exchange axiom. Hence we obtain a matroid structure on $E$, and we must show that $\mathcal{T}$ is the set of multicycles of the matroid.

If $T\in \mathcal{T}$, then by definition of $\mathrm{cl}$ we have $x\in \mathrm{cl}(T\backslash\{x\})$ for all $x\in T$.  Hence $T$ is a multicycle.  

It remains to show that if $T$ is a multicycle then $T\in\mathcal{T}$.  Let $T$ be a counterexample with minimal support, and among all such counterexamples suppose we chose the one with smallest size (counted with multiplicity).  We claim $T$ has no repeated elements.  Suppose $x$ occurs twice in $T$.  Since multicycles satisfy the axiom (3), either $T \backslash \{x\}$ or $T \backslash \{x, x\}$ is a multicycle and by minimality of $T$ belongs to $\mathcal{T}$.  If $T \backslash \{x, x\}\in\mathcal{T}$ then
\[
T = (T \backslash\{x, x\})\sqcup\{x,x\}\in \mathcal{T}
\]
by the axiom (4) since $\{x,x\}\in\mathcal{T}$ by the axiom (3).  If $T \backslash\{x\}\in \mathcal{T}$ then since $\{x, x,x\}\in\mathcal{T}$, so too is $T = (T \backslash \{x\}\backslash \{x\}) \sqcup (\{x, x,x\}\backslash\{x\})$.  Hence in either case $T\in \mathcal{T}$, so that $T$ is not a counterexample.

Hence, $T$ has no repeated elements and is nonempty (by the axiom (4) and the fact $T\not\in \mathcal{T}$).  Suppose $x\in T$.  Since $T$ is a multicycle, $x\in \mathrm{cl}(T\backslash\{x\})$ so there is some $U\in \mathcal{T}$ such that $x\in U$ and $U\backslash\{x\}\sqsubseteq \mathrm{supp}(T\backslash\{x\})$ (so $x$ occurs exactly once in $U$).  By repeatedly applying axiom (3) to remove one or two copies of each repeated element, we may assume $U$ has no repeated element (we still have $x\in U$ since $x$ was not a repeated element). So $U$ and $T$ are sets with $U\subseteq T$.  We cannot have $U = T$ since $U\in \mathcal{T}$. Let $y\in T \backslash U$.

By the direction we have already proven, $U$ is a multicycle.  Since multicycles satisfy the axiom (1), $T' = (T \backslash \{x\}) \sqcup (U \backslash\{x\})$ is a multicycle.  Clearly $y\in T'$ occurs exactly once.  Now let $T'' = (T \backslash \{y\}) \sqcup (T' \backslash\{y\})$.  Observe that $x$ occurs exactly once in $T''$ and that $T''$ is a multicycle (by the axiom (1) again).  Since $y\not\in \mathrm{supp}(T'')\subseteq T$, minimality implies $T''\in \mathcal{T}$.  By repeated application of the axiom (3), we obtain a set $S_x\subseteq T$ (with no repeated elements) such that $x\in S_x\in \mathcal{T}$.  By repeated use of the axiom (4), we obtain that $T = \bigcup_{x\in T} S_x$ belongs to $\mathcal{T}$ as desired.

Uniqueness follows by an appeal to (any part of) Proposition \ref{proposition: multicycle and flats}.
\end{proof}

Let $M_1$ and $M_2$ be matroids on $E_1$ and $E_2$, respectively. It is a known result that if a function $f:E_1 \to E_2$ has the property that the image of any circuit is a union of circuits, then $f$ is a strong map.  However the converse is false.  For instance if $M$ is an arbitrary matroid, then a constant map $M \rightarrow U_{2,2}$ is a strong map, but the image of any circuit is a singleton, which is not the union of circuits.

We now describe strong maps of matroids in terms of multicycles.  This turns out to be much simpler than a description in terms of circuits.

\begin{pro}\label{proposition: strong maps via multicycles}
Let $M_1$ and $M_2$ be matroids on $E_1$ and $E_2$, respectively. A function $f:E_1 \to E_2$ is a strong map if and only if for every multicycle $T\sqsubseteq E_1$, $f(T)$ is a multicycle.\footnote{Here, $f(T)$ is the image as a multiset, i.e., it keeps multiplicities.}
\end{pro}
\begin{proof}
Suppose that $f(T)$ is a multicycle for every multicycle $T$.  Let $F\subseteq E_2$ be a flat of $M_2$.  We prove that $f^{-1}(F)$ is a flat of $M_1$ by using Proposition \ref{proposition: multicycle and flats}. Let $x\in E_1$ and $T$ be a multicycle such that $x\in T$ and $T \backslash \{x\} \sqsubseteq f^{-1}(F)$.  Then $f(T \backslash \{x\})\sqsubseteq F$.  Since $F$ is a flat and $f(T)$ is a multicycle, $f(x)\in F$ so $x\in f^{-1}(F)$.  This shows $f^{-1}(F)$ is a flat.

Conversely suppose $f$ is a strong map.  Let $T\sqsubseteq E_1$ be a multicycle. Let $F\subseteq E_2$ be a flat of $M_2$.  Suppose all but one element of $f(T)$ belongs to $F$, i.e. there is some $x \in T$ such that $f(T \backslash \{x\})\sqsubseteq F$.  Then $T \backslash \{x\}\sqsubseteq f^{-1}(F)$.  Since $f^{-1}(F)$ is a flat, $x \in f^{-1}(F)$ so $f(x)\in F$.  This shows $f(T)$ is a multicycle. 
\end{proof}

This yields a description of strong maps in terms of circuits as well.

\begin{cor}\label{cor: strong maps and circuits}
Let $M_1$ and $M_2$ be matroids on $E_1$ and $E_2$, respectively. A map $f: E_1 \rightarrow E_2$ is a strong map if and only if for every circuit $C\subseteq E_1$ and every $z\in E_2$ for which $f^{-1}(z) \cap C$ is a singleton, there is a circuit $C'\subseteq E_2$ with $z\in C' \subseteq f(C)$.
\end{cor}
\begin{proof}
Letting $f(C)$ denote the multiset image, rather than set-theoretic image, we see that $f^{-1}(z) \cap C$ is a singleton if and only if $z$ occurs exactly once in $f(C)$.  Thus by Corollary \ref{corollary: union circuits}, the conclusion of this corollary is exactly the statement that $f(C)$ is a multicycle for any circuit $C$. One direction follows immediately from the above proposition since circuits are multicycles.  So suppose the multiset image of every circuit is a multicycle.

Let $T\sqsubseteq E_1$ be a multicycle.  We wish to show $f(T)$ is a multicycle.  Suppose $z\in f(T)$ occurs once.  Let $y\in T$ be the unique element with $f(y) = z$.  Then $y$ occurs once in $T$, so there is a circuit $C$ with $y\in C\subseteq T$.  Now $z\in f(C)$ occurs once, so there is a circuit $C'\subseteq E_2$ such that $z\in C' \subseteq f(C) \subseteq f(T)$.  Since such a circuit exists for any $z$ that occurs once in $f(T)$, $f(T)$ is a multicycle by Corollary \ref{corollary: union circuits}.
\end{proof}

\begin{pro}
Let $M$ be a matroid with underlying set $E$.  Let $S\subseteq E$ and $T\sqsubseteq E \backslash S$. The following hold. 
\begin{enumerate}
    \item 
$T$ is a multicycle of the deletion $M \backslash S$ if and only if $T$ is a multicycle of $M$.
    \item 
  $T$ is a multicycle of the contraction $M / S$ if and only if there is a multicycle of $M$ with the form $T \sqcup U$ with $U\sqsubseteq S$.    
\end{enumerate}
\end{pro}
\begin{proof}
(1) Suppose $T\sqsubseteq E\backslash S$ is a multicycle of $M$.  Then, by Corollary \ref{corollary: union circuits}, for each $z\in T$ which occurs exactly once, there is a circuit $C_z$ such that $z\in C_z\subseteq T \sqsubseteq E\backslash S$.  Hence $C_z$ is a circuit of $M \backslash S$, and another application of Corollary \ref{corollary: union circuits} shows $T$ is a multicycle of $M \backslash S$.  The converse is similar.

(2) Let $T\sqsubseteq E\backslash S$ and suppose there is some $U\sqsubseteq S$ such that $T\sqcup U$ is a multicycle of $M$.  Then $T \sqcup S \sqcup S$ is also a multicycle of $M$ by Theorem \ref{theorem: multicycle main thm}(3), and hence without loss of generality $U = S \sqcup S$. 

For any $x\in T$, the fact that $T \sqcup U$ is a multicycle and $x\in T\sqcup U$ yields
\begin{equation}
    \mathrm{rk}_M(T \cup S) = \mathrm{rk}_M(T\sqcup U) = \mathrm{rk}_M(T\sqcup U \backslash \{x\}) = \mathrm{rk}_M((T\backslash\{x\})\cup S).
\end{equation}
Consequently,
\begin{equation}
    \mathrm{rk}_{M/S}(T) = \mathrm{rk}_M(T\cup S) - \mathrm{rk}_M(S) = \mathrm{rk}_M(T\backslash\{x\}\cup S) - \mathrm{rk}_M(S) = \mathrm{rk}_{M/S}(T \backslash \{x\}).
\end{equation}
Hence $T$ is a multicycle of $M/S$.  The converse follows from the same sequence of steps in reverse order.
\end{proof}

One motivation for multicycles was to construct a module-like object associated to a matroid in which the multicycles are the subsets summing to zero.  From this perspective, it is more natural to work on a set that has a zero element.

\begin{mydef}\label{definition: matroid krasner}
 Let $M$ be a matroid with underlying set $E$.  We let $\hat{M} = E \cup \{0\}$.  An \emph{$\hat{M}$-multicycle} is a multisubset $T\sqsubseteq \hat{M}$ such that the multiset $T_{\neq 0}\sqsubseteq E$ of nonzero elements of $T$ is a multicycle of $M$ ($M$-multicycle).
\end{mydef}

Focusing on $\hat{M}$-multicycles instead of $M$-multicycles amounts to adjoining a loop.

\begin{lem}
Let $M$ be a matroid with underlying set $E$.  Let $M'$ be the corresponding matroid on $\hat{M} = E\cup\{0\}$ obtained by adding a loop $0$.  Let $T\sqsubseteq \hat{M}$.  Then $T$ is an $\hat{M}$-multicycle if and only if $T$ is an $M'$-multicycle.
\end{lem}
\begin{proof}
Let $T_{\neq 0}$ be the multiset of nonzero elements of $T$.  Suppose $T$ is an $\hat{M}$-multicycle, i.e., $T_{\neq 0}$ is an $M$-multicycle.  Then for all $z\in T$ that occur exactly once, either $z = 0$, or there is a circuit $C_z$ of $M$ such that $z\in C_z\subseteq T_{\neq 0}\sqsubseteq T$.  If $z = 0$, we also have a circuit $C_z = \{0\}$ such that $z\in C_z \subseteq T$, so this in fact happens for all $z\in T$ that occur exactly once.  Hence $T$ is an $M'$-multicycle.

Similarly, if $T$ is an $M'$-multicycle, then for all $z\in T_{\neq 0}$ that occur exactly once, $z$ occurs exactly once in $T$ and hence there is a circuit $C_z$ of $M'$ such that $z\in C_z \sqsubseteq T$.  Since $z\neq 0$, we have $C_z\neq \{0\}$ so $0\not\in C_z$.  Hence $C_z$ is in fact a circuit of $M$ and $z\in C_z \sqsubseteq T_{\neq 0}$.  Thus $T$ is an $\hat{M}$-multicycle.
\end{proof}

\begin{pro}\label{proposition: 325}
Let $M$ be a matroid on $E$ and $\hat{M} = E\cup \{0\}$.  Then the collection $\mathcal{T}$ of $\hat{M}$-multicycles satisfies the following.
\begin{enumerate}
\item $T\in \mathcal{T}$ if and only if $T\sqcup\{0\}\in \mathcal{T}$.
    \item If $T_1, T_2\in \mathcal{T}$ both contain $x$, then $T_1 \backslash \{x\} \sqcup T_2 \backslash \{x\}\in \mathcal{T}$.
\item 
$T\in \mathcal{T}$ if and only if $T_{\leq 2}\in\mathcal{T}$.  In other words, repeating an element more than twice is no different from repeating it twice.
\item 
$\emptyset\in\mathcal{T}$.
\item 
For any multisubset $T\sqsubseteq \hat{M}$, $(T \sqcup \{x\}) \sqcup \{x\}\in\mathcal{T}$ if and only if either $T\in\mathcal{T}$ or $T \sqcup \{x\}\in\mathcal{T}$. 
\item 
Suppose $T_1, T_2\in\mathcal{T}$ and suppose $S\sqsubseteq\hat{M}$ is a multisubset with $S\leq T_1$ and $S\leq T_2$.  Then $(T_1\sqcup T_2) \backslash S\in\mathcal{T}$.
\end{enumerate}
Conversely, any collection $\mathcal{T}$ satisfying the above is the set of $\hat{M}$-multicycles for a unique matroid $M$ on $E$.
\end{pro}
\begin{proof}
This can be proven by noting that $\mathcal{T}$ is the set of multicycles for a matroid on $E\cup\{0\}$ in which $0$ is a loop. 
\end{proof}

For readers familiar with hyperfields, we note that some of the conditions of the above proposition are related to properties of the Krasner hyperfield $\mathbb{K}$.  Note that the condition of the following proposition is similar in spirit to the condition in the characterization of projective spaces in \cite[Proposition 3.1]{con3}.

With the same notation as in Proposition \ref{proposition: 325}, for $x\in \hat{M}$, define $0x = 0\in \hat{M}$ and $1x = x$.

\begin{pro}\label{pro: krasner}
The collection $\mathcal{T}$ of $\hat{M}$-multicycles satisfies the following.
\begin{enumerate}
    \item 
If $T_1,T_2 \in \mathcal{T}$ both contain $x$, then $T_1\backslash \{x\} \sqcup T_2\backslash \{x\} \in \mathcal{T}$. 
    \item 
$\emptyset \in \mathcal{T}$
    \item 
Suppose $T_1, T_2\in\mathcal{T}$ and suppose $S\sqsubseteq\hat{M}$ is a multisubset with $S\leq T_1$ and $S\leq T_2$.  Then $(T_1\sqcup T_2) \backslash S\in\mathcal{T}$.
    \item 
Let $a_1, \ldots, a_n\in \mathbb{K}$ and $x\in \hat{M}$.  Then $T \sqcup\{a_1x, \ldots, a_nx\}\in \mathcal{T}$ if and only if there is some $b\in a_1 + \ldots + a_n$ such that $T \sqcup\{bx\}\in \mathcal{T}$.
\end{enumerate}
Conversely, any collection $\mathcal{T}$ satisfying the above is the set of $\hat{M}$-multicycles for a unique matroid $M$ on $E$.
\end{pro}
\begin{proof}
It is enough to show that the conditions (1), (3), and (5) in Proposition \ref{proposition: 325} can be replaced by the above condition (4). 

Suppose the condition (4) holds.  Since $0$ belongs to the empty sum, we obtain (1) in Proposition \ref{proposition: 325}  by taking $n = 0$.  Let $n \geq 2$.  Since the sum of $n$ copies of $1$ is $\{0, 1\}$, we get that $T\sqcup\{x, \ldots, x\} \in \mathcal{T}$ if and only if $T\sqcup\{x\}\in \mathcal{T}$ or $T\in \mathcal{T}$.  Since this does not depend on the precise value of $n$, we get (3) in Proposition \ref{proposition: 325}, and by taking $n = 2$, we get (5) in Proposition \ref{proposition: 325}.

Conversely, suppose the conditions of Proposition \ref{proposition: 325} hold.  Let $b \in a_1 + \ldots + a_n$.  Since omitting terms that equal zero does not affect either this sum or whether $T \sqcup\{a_1x, \ldots, a_nx\}\in\mathcal{T}$ (using Proposition \ref{proposition: 325}(1)), we may assume without loss of generality that $a_i = 1$ for all $i$.  Condition (3) in Proposition \ref{proposition: 325} together with the fact that $1 + \ldots + 1 = 1 + 1$ when the number of terms is at least $2$ reduces the $n \geq 2$ case to the $n = 2$ case.  Thus we may suppose without loss of generality that $n \leq 2$.  The $n = 0$ case follows from condition (1) in Proposition \ref{proposition: 325}, the $n = 1$ case is trivial, and the $n = 2$ case is condition (5) in Proposition \ref{proposition: 325}.
\end{proof}

\section{Multicycles in oriented matroids}

We first recall the definition of oriented matroids in terms of signed circuits. For a signed set $X$, we let $\underline{X}$ be the support of $X$, i.e., $\underline{X}=X^+ \cup X^-$. By an oriented matroid $M$ on $E$ with signed circuits $\mathcal{C}$, we mean a collection $\mathcal{C}$ of signed sets, each of which is supported by a subset of $E$, satisfying the following conditions:
\begin{enumerate}
    \item 
$\emptyset \not \in \mathcal{C}$.
\item 
For all $C \in \mathcal{C}$, we have $-C \in \mathcal{C}$.
\item 
For all $C_1,C_2 \in \mathcal{C}$, if $\underline{C_1}\subseteq\underline{C_2}$, then $C_1=C_2$ or $C_1=-C_2$.
\item 
For all $C_1,C_2 \in \mathcal{C}$ with $C_1 \neq -C_2$ and $e \in C_1^+ \cap C_2^-$, there exists $C_3 \in \mathcal{C}$ such that 
\begin{itemize}
    \item[(a)] 
$C_3^+ \subseteq (C_1^+\cup C_2^+) \backslash \{e\}$, and
\item[(b)] 
$C_3^- \subseteq (C_1^- \cup C_2^-) \backslash \{e\}$. 
\end{itemize}
\end{enumerate}

In this section, for an oriented matroid $M$ on $E$, we will simply denote the underlying set of $M$ by $M$ rather than $E$ whenever there is no potential confusion. 

\begin{mydef}\label{def: main oriented def}
Let $M$ be an oriented matroid.  
\begin{enumerate}
    \item 
We let $\bar{M} = M \cup -M$ be the disjoint union of two copies of the underlying set of $M$. We identify $M$ with the first copy lying in $\bar{M}$ and let $x\mapsto -x$ denote the involution which swaps the two copies. 
\item 
A subset $C\subseteq \bar{M}$ is called a \emph{circuit} if either $C=\{x, -x\}$ for some $x \in M$ or there is some signed circuit $(C^+, C^-)$ of $M$ such that 
\begin{equation}\label{eq: circuit condition}
C = \{x\mid x\in C^+\} \cup \{-x \mid x\in C^-\}.   
\end{equation}
\item 
 The \emph{closure} $\mathrm{cl}(S)$ of a subset $S\subseteq \bar{M}$ is defined as follows:
 \[
\mathrm{cl}(S)=\{x \in \bar{M} \mid \exists~\textrm{circuit } C \textrm{ with $-x \in C \subseteq S \cup \{-x\}$}\}. 
 \]
 \item 
 A subset $F\subseteq\bar{M}$ is called a \emph{flat} if $\mathrm{cl}(F) = F$.
 \item 
A multiset $T\sqsubseteq \bar{M}$ is called an \emph{$\bar{M}$-multicycle (or simply a multicycle)} if for all $x\in T$, any flat that contains all elements of $T\backslash \{x\}$ also contains $-x$. 
\end{enumerate}
\end{mydef}

Note that the notion of circuit above is different from that of an oriented matroid. An easy proof by cases (with the main case being signed circuit elimination) shows that if $C, C'$ are circuits (in the sense of Definition \ref{def: main oriented def}) with $x\in C$ and $-x\in C'$ then $(C\backslash \{x\}) \cup (C'\backslash \{-x\})$ contains a circuit. The presence of negation makes this different from the usual circuit elimination.  Similarly we do not claim that the notion of flat above corresponds to the flats of some matroid.

We next note that the circuits of an oriented matroid can be described in terms of flats.  In particular, the flats determine the signed circuits (which are essentially the circuits other than $\{x, -x\}$). In what follows, by a circuit we always mean a circuit in the sense of Definition \ref{def: main oriented def} unless otherwise stated.

\begin{lem}
Let $M$ be an oriented matroid and let $C\subseteq \bar{M}$.  Then $C$ is a circuit if and only if $C$ is minimal among nonempty subsets with the property that for any $x\in C$ we have $-x\in \mathrm{cl}(C \backslash\{x\})$.
\end{lem}
\begin{proof}
Let $S$ be a set such that for any $x\in S$,  $-x\in\mathrm{cl}(S\backslash\{x\})$.  We claim $S$ contains a circuit.  Let $x\in S$.  Since $-x\in \mathrm{cl}(S\backslash\{x\})$, there is a circuit $C$ with $x\in C\subseteq S \backslash \{x\} \cup \{x\} = S$.  Thus $S$ contains a circuit as desired.

Also observe that by definition of $\mathrm{cl}$, circuits have the property that for any $x\in C$ we have $-x\in \mathrm{cl}(C \backslash\{x\})$.  They are minimal with this property since any such set contains a circuit.  Any set $C$ which is minimal among those with this property contains a circuit, which would contradict minimality unless $C$ is a circuit.
\end{proof}

The closure operator of an oriented matroid appears in \cite{buchi1988large}, where Buchi and Fenton defined oriented matroids in terms of the closure axioms, and defined circuits in terms of the closure operator as in the above lemma.  Thus the lemma shows that our closure operator agrees with theirs.  In particular, oriented matroids can be characterized via their closure operators.

\begin{pro}[\cite{buchi1988large}]
Let $E$ be a set and $\bar{M} = E \sqcup -E$.  There is a one-to-one correspondence between oriented matroid structures on $E$ and algebraic closure operators on $\bar{M}$ satisfying the following conditions.
\begin{enumerate}
    \item 
$\mathrm{cl}(S) = -\mathrm{cl}(-S)$ for all $S\subseteq\bar{M}$.
    \item 
If $x\in \mathrm{cl}(S \cup \{-x\})$ for some $S\subseteq\bar{M}$ and $x\in \bar{M}$ then $x\in\mathrm{cl}(S)$.
    \item 
Let $x, y\in \bar{M}$ and $S\subseteq\bar{M}$ be such that $y\in \mathrm{cl}(S\cup \{-x\})\backslash\mathrm{cl}(S)$.  Then $x\in\mathrm{cl}(S\cup\{-y\} \backslash\{x\})$.
\end{enumerate}
\end{pro}

As in the case of classical matroids, we have descriptions of multicycles in terms of the closure operator or in terms of circuits.
\begin{pro}\label{proposition: characterizations of oriented multicycles}Let $M$ be an oriented matroid.  Let $T\sqsubseteq \bar{M}$ be a multisubset.  The following are equivalent.
\begin{enumerate}
    \item $T$ is a multicycle.
    \item For every $x\in T$, $-x\in\mathrm{cl}(T \backslash \{x\})$.
    \item For every $x\in T$, there is a circuit $C$ with $x\in C\subseteq T$.
\end{enumerate}
\end{pro}
\begin{proof}
Let $T$ be a multicycle and let $x\in T$. $\mathrm{cl}(T \backslash \{x\})$ is a flat containing all elements of $T$ except $x$, so $-x\in\mathrm{cl}(T \backslash \{x\})$.

Next, let $T$ be such that for all $x\in T$, $-x\in\mathrm{cl}(T \backslash \{x\})$.  Let $x\in T$.  Then there is a circuit $C$ with
\begin{equation}
    x \in C \subseteq T \backslash \{x\} \sqcup \{x\} = T.
\end{equation}

Finally, suppose that for all $x\in T$, there is a circuit with $x\in C\subseteq T$. Then we have $-x\in \mathrm{cl}(T \backslash \{x\})\subseteq F$ for any flat $F$ containing $T\backslash \{x\}$.  So $T$ is a multicycle.
\end{proof}

\begin{rmk}
In sharp contrast to the case of ordinary matroids, for oriented matroids, the following result shows that working with multisets is actually unnecessary.  To gain some intuition for why this distinction occurs, we may think in terms of hyperfields.  Matroids are a variant of modules over the Krasner hyperfield (the precise construction will be given in Section \ref{sectuon: module section}), while oriented matroids result from a similar construction over the hyperfield of signs.  In the hyperfield of signs, $1 + 1 = 1$, so one only needs to consider the set of terms in a sum, not the multiset of terms.  In the Krasner hyperfield on the other hand, $1 + 1 = \{0, 1\}$, but $1 + 1 + 1 = 1 + 1$, which is related to the fact that repeating an element of a multicycle more than twice is the same as repeating it twice.     
\end{rmk}

\begin{cor}\label{corollary: underlying set of oriented multicycle}
Let $M$ be an oriented matroid.  Let $T\sqsubseteq \bar{M}$.  Then $T$ is a multicycle if and only if its underlying set $\supp(T) \subseteq \bar{M}$ is a multicycle.  This holds if and only if the underlying set is a union of circuits.  Furthermore, $T$ is a minimal nonempty multicycle if and only if $T$ is a circuit.
\end{cor}
\begin{proof}
If $T$ is a multicycle, then for all $x\in T$ there exists a circuit $C_x$ with $x\in C_x\subseteq T$.  So the underlying set of $T$ is $\bigcup_{x\in T} C_x$.  On the other hand if the underlying set of $T$ is a union of circuits, then for each $x\in T$, one of these circuits (call it $C_x$) contains $x$.  Then $x\in C_x\subseteq T$, so $T$ is a multicycle.  Also note that $T$ is a multicycle if and only if its underlying set is a multicycle, because this criterion depends only on the underlying set.  The final claim holds because circuits are minimal among nonempty unions of circuits.
\end{proof}

To illustrate the above criterion, we describe the multicycles of a linear oriented matroid.

\begin{pro}
Let $V$ be a vector space over $\mathbb{R}$ (or any totally ordered field).  Let $E\subseteq V$, and let $M$ be the associated linear oriented matroid.  Assume $E \cap  -E = \emptyset$ as subsets of $V$\footnote{This assumption is for the sake of simplifying notation.  Without the assumption, we still have a map $\bar{M}\rightarrow V$.}, so that we may identify $\bar{M}$ with a subset of $V$.  Let $T = \{y_1, \ldots, y_n\}\sqsubseteq \bar{M}$.  Then $T$ is a multicycle if and only if there exist $\lambda_i > 0$ for $i\leq n$ such that $\sum_i \lambda_i y_i = 0$.
\end{pro}
\begin{proof}
Let $\mathrm{supp}(T) = \{x_1, \ldots, x_n\}$ and let $k_i$ be the multiplicity of $x_i$ inside $T$.  We say $T$ is a \emph{purported multicycle} if and only if there exist $\lambda_{ij} > 0$ such that 
    \[
  \sum_{i\leq n}\sum_{j\leq k_i}\lambda_{ij} x_i = 0.  
    \]
Our goal is to show that $T$ is a multicycle if and only if $T$ is a purported multicycle.

We first check that $T$ is a purported multicycle if and only if $\mathrm{supp}(T)$ is a purported multicycle.  If $T$ is a purported multicycle, there exist $\lambda_{ij} > 0$ such that $\sum_{i\leq n}\sum_{j\leq k_i}\lambda_{ij} x_i = 0$.  Then taking $\mu_i = \sum_j \lambda_{ij} > 0$ we have $\sum_i \mu_i x_i = 0$, so $\mathrm{supp}(T)$ is a purported multicycle.  Conversely if $\mathrm{supp}(T)$ is a purported multicycle, i.e. there exist $\mu_i > 0$ such that $\sum \mu_i x_i = 0$ then we define $\lambda_{ij} = \mu_i / k_i$.  Then $\sum_{i\leq n} \sum_{j\leq k_i} \lambda_{ij}x_i = \sum_i \mu_i x_i = 0$, so $T$ is a purported multicycle.

Since we also know $T$ is a multicycle if and only if $\mathrm{supp}(T)$ is (Corollary \ref{corollary: underlying set of oriented multicycle}), it suffices to prove the proposition with $\mathrm{supp}(T)$ in place of $T$.  Thus we assume henceforth that $T = \{x_1, \ldots, x_n\}$ is a set.

To show that if $T$ is a purported multicycle then $T$ is a union of circuits (hence a multicycle), we proceed by induction.  The $T=\emptyset$ case is trivial.  There are $\lambda_i > 0$ such that $\sum_i \lambda_i x_i = 0$.  There are two cases: either $x_i = -x_j$ for some $i, j$ or the $x_i$ all lie over distinct elements of $E$.  In the first case, we assume without loss of generality $x_n = -x_{n - 1}$ and $\lambda_n \leq\lambda_{n - 1}$.  Then $0 = \lambda_1 x_1 + \ldots + \lambda_{n -2}x_{n-2} + (\lambda_{n - 1} - \lambda_{n})x_{n - 1}$.  Then either $\{x_1, \ldots, x_{n -1}\}$ or $\{x_1, \ldots, x_{n -2}\}$ is a purported multicycle (depending on whether $\lambda_{n - 1} - \lambda_{n}$ is positive or zero); call this set $U$.  By the inductive hypothesis, $U$ is a union of circuits, and hence so is $T = U \cup \{x_{n-1}, x_n\} = U \cup \{-x_n, x_n\}$.

Hence, we consider the case where the $x_i = \pm z_i$ with $z_1, \ldots, z_n$ being distinct elements of $E$.  By linear dependence, $\{z_1, \ldots, z_n\}$ must contain a circuit of the underlying ordinary matroid; without loss of generality the circuit is $\{z_1, \ldots, z_m\}$.  For $i \leq m$, there exist nonzero $\theta_i$ such that $\sum_{i\leq m} \theta_i x_i = 0$.  For $i > m$ define $\theta_i = 0$.  Without loss of generality, there is some $i$ such that $\theta_i < 0$ (otherwise negate all $\theta_i$).  Let
    \begin{equation}
        c = \min_{i: \theta_i < 0} -\frac{\lambda_i}{\theta_i}.
    \end{equation}
    Observe that $\sum_{i\leq n} (\lambda_i + c\theta_i) x_i = 0$ and that $\lambda_i + c\theta_i \geq 0$ for all $i$ (with strict inequality for $i > m$).  There is some $i \leq m$ such that $\lambda_i + c\theta_i = 0$; by dropping such terms we obtain a purported multicycle $S \subseteq T$ with $\{x_{m + 1}, \ldots, x_n\}\subseteq S$ and with $|S| < |T|$.  By the inductive hypothesis, $S$ is a union of circuits, and hence so is $T = S \cup \{x_1, \ldots, x_m\}$.

    Conversely , we must show that if $T$ is a union of circuits then $T$ is a purported multicycle.  This is clear for the case of the empty union and for the case of a single circuit.  Thus it suffices to show that if $T_1, T_2$ are purported multicycles then so is $T_1 \cup T_2$, and for this it suffices to show $T_1 \sqcup T_2$ is a purported multicycle.  Let $T_1 = \{x_1, \ldots, x_n\}$ and $T_2 = \{y_1, \ldots, y_m\}$ and let $\lambda_i > 0$ and $\mu_i > 0$ be such that $\sum \lambda_i x_i = 0$ and $\sum \mu_j y_j = 0$.  Then $\sum \lambda_i x_i + \sum \mu_j y_j = 0$.  Hence $\{x_1, \ldots, x_n, y_1, \ldots, y_m\}$ is a purported multicycle as desired.
\end{proof}

To verify the oriented multicycle axioms, we will use the following form of strong circuit elimination.  See \cite[Theorem 3.2.5]{bjorner1999oriented} for the statement of strong circuit elimination.

\begin{lem}\label{lemma: strong elimi}
Let $C_1$ and $C_2$ be circuits of an oriented matroid $M$ and that $x\in C_1 \backslash C_2$ and $-x\in C_2\backslash C_1$.  Then $(C_1\backslash \{x\}) \cup (C_2 \backslash \{-x\})$ is a union of circuits. 
\end{lem}
\begin{proof}
Let $z\in C_1\backslash\{x\}$.  If $-z\not \in C_2$, then strong circuit elimination gives a circuit $C_3\subseteq (C_1\backslash \{x\}) \cup (C_2 \backslash \{-x\})$ which contains $z$.  On the other hand if $-z\in C_2$ then $\{z, -z\}\subseteq (C_1\backslash \{x\}) \cup (C_2 \backslash \{-x\})$ is such a circuit.  The case where $z\in C_2\backslash\{-x\}$ is similar.  Thus for all $z\in (C_1\backslash \{x\}) \cup (C_2 \backslash \{-x\})$, there is some circuit $C_3$ with $z\in C_3\subseteq(C_1\backslash \{x\}) \cup (C_2 \backslash \{-x\})$.
\end{proof}

The following proposition lists some properties of multicycles of oriented matroids.

\begin{pro}\label{proposition: oriented multicycle axioms}
Let $M$ be an oriented matroid.  Let $\mathcal{T}$ be the set of multicycles.  Then the following hold.
\begin{enumerate}
    \item $\emptyset\in\mathcal{T}$.
    \item $T\sqsubseteq \bar{M}$ is an element of $\mathcal{T}$ if and only if its underlying set is a an element of $\mathcal{T}$.
    \item If $T_1, T_2\in \mathcal{T}$ (which without loss of generality are subsets), then $T_1 \cup T_2\in\mathcal{T}$.
    \item If $T\in \mathcal{T}$ then $-T\in \mathcal{T}$.
    \item If $T_1, T_2\in\mathcal{T}$ and let $x\in T_1 \cap -T_2$.  Then $(T_1 \backslash \{x\}) \sqcup (T_2 \backslash \{-x\})\in\mathcal{T}$.
    \item Let $S\sqsubseteq \bar{M}$.  Then $S \sqcup \{x, -x\}\in\mathcal{T}$ if and only if at least one of $S, S \sqcup \{x\}, S\sqcup\{-x\}$ is an element of $\mathcal{T}$.
\end{enumerate}
\end{pro}
\begin{proof}
We have already seen the second axiom (Corollary \ref{corollary: underlying set of oriented multicycle}).  The first and third axioms are obvious given the relation between multicycles and unions of circuits.  The fourth is likewise obvious.

For the fifth axiom, let $y \in (T_1 \backslash \{x\}) \sqcup (T_2 \backslash \{-x\})$.  We assume by symmetry that $y\in T_1 \backslash \{x\}$ (otherwise swap $T_1, T_2$ and negate $x$ in what follows). Since $T_2$ is a multicycle, $x\in \mathrm{cl}(T_2\backslash\{-x\})$. Then
\begin{equation}
  -y \in \mathrm{cl}(T_1 \backslash \{y\}) = \mathrm{cl}(T_1\backslash\{x, y\} \cup \{x\}) \subseteq \mathrm{cl}((T_1 \backslash \{x\}) \sqcup (T_2 \backslash \{-x\}) \backslash\{y\}),
\end{equation}
so $(T_1 \backslash \{x\}) \sqcup (T_2 \backslash \{-x\})$ is a multicycle.

In proving the final axiom, we can use the second axiom to assume $S$ is a set.  We wish to show $S \cup \{x, -x\}$ is a union of circuits if and only if one of $S, S\cup\{x\}, S\cup\{-x\}$ is a union of circuits.  For the if direction, we note that $\{x, -x\}$ is a circuit so the union of $\{x, -x\}$ with any union of circuits is a union of circuits.  

Conversely, suppose $S\cup \{x, -x\}$ is a union of circuits.  We write it as $\bigcup_{k=1}^n C_k$.  Among such decompositions we use the one containing the minimal number of circuits which contain either $x$ or $-x$.  

If any $C_i = \{x, -x\}$ then without loss of generality $C_n = \{x, -x\}$ and so $\bigcup_{k=1}^{n-1} C_k$ is one of $S, S\cup \{x\}, S\cup\{-x\},$ and $S\cup\{x, -x\}$.  If $\bigcup_{k=1}^{n-1} C_k = S\cup\{x, -x\}$, then we get a contradiction to minimality.  Otherwise one of $S, S\cup\{x\}, S\cup\{-x\}$ is a union of circuits.  

In the remaining case $C_k \neq \{x, -x\}$ for all $k$.  Then some circuit (say $C_{n - 1}$) contains $x$ but not $-x$ and some circuit (say $C_n$) contains $-x$ but not $x$.  By applying the above strong circuit elimination (Lemma \ref{lemma: strong elimi}), we can write $C_{n-1}\cup C_n \backslash \{x, -x\}$ as a union of circuits $\bigcup_{k=1}^m D_m$. Then $C_{n - 1} \cup C_n = \{x, -x\} \cup \bigcup_{k=1}^m D_m$.  We obtain a contradiction to minimality using the decomposition
\begin{equation}
S \cup \{x, -x\} = \{x, -x\} \cup \bigcup_{k=1}^m D_m \cup \bigcup_{k=1}^{n-2} C_k.
\end{equation}
\end{proof}

The following theorem axiomatizes the multicycles of an oriented matroid.

\begin{pro}\label{proposition: oriented multicycle characterization}
Let $M$ be a set and $\bar{M} = M \cup -M$ be the union of two disjoint copies of $M$.  Let $\mathcal{T}$ be a collection of multisubsets of $\bar{M}$.  Then $M$ carries an oriented matroid structure in which $\mathcal{T}$ is the set of multicycles if and only if $\mathcal{T}$ satisfies the conditions of Proposition \ref{proposition: oriented multicycle axioms}.  Moreover, this oriented matroid structure is unique.
\end{pro}
\begin{proof}
One direction is Proposition \ref{proposition: oriented multicycle axioms}.  Conversely, let $\mathcal{T}$ satisfy the axioms of Proposition \ref{proposition: oriented multicycle axioms}.  Call $C\subseteq \bar{M}$ a circuit if it is minimal with multiplicities among nonempty multicycles.  By axiom (2), circuits are sets.  Axiom (5) implies that if $C_1, C_2$ are circuits with $x\in C_1 \cap -C_2$ then $(C_1 \backslash \{x\}) \cup (C_2 \backslash \{-x\})$ contains a circuit $C_3$; Moreover, $C_3 \neq \{-x, x\}$  (Unless $C_1 = C_2 = \{x, -x\}$) so this elimination property descends to the traditional notion of signed circuits (in which $\{-x, x\}$ is not a circuit in contrast to our definition).  By minimality no circuit is contained in another, and by axiom (4), $-C$ is a circuit whenever $C$ is.  Thus the set of circuits is the set of circuits of an oriented matroid.

Next we claim that $T\in \mathcal{T}$ if and only if $\mathrm{supp}(T)$ is a union of circuits, i.e., $\mathcal{T}$ is the set of multicycles of the oriented matroid.  If $\mathrm{supp}(T)$ is a union of circuits, then $T\in\mathcal{T}$ follows from the fact that circuits lie in $\mathcal{T}$ along with axioms (1), (2) and (3).

Thus we suppose for the sake of contradiction that $T\in \mathcal{T}$ is such that $\mathrm{supp}(T)$ is not a union of circuits.  Let 
\[
P_T = \{x\in M \mid \mathrm{supp}(T) \cap \{-x, x\}\neq \emptyset\}
\]
and use similar notation with other multisets in place of $T$.  Among all counterexamples $T$, we choose the one which is a set and minimizes $|P_T|$.  

If $x, -x\in T$, then we may use axiom (6) to remove one or both, resulting in a set $T'$ with $T' \in \mathcal{T}$ and $T \backslash\{x, -x\}\subseteq T' \subseteq T$.  Note that $|P_{T'}|\leq |P_T|$, because it has the same elements except possibly $x$.  Also $T'$ is not a union of circuits -- otherwise $T = T' \cup\{x, -x\}$ would be as well.  This contradicts minimality.  Thus we may suppose without loss of generality that there is no $x\in T$ with $-x\in T$.

Note that there is $z\in T$ such that there is no circuit $C$ with $z\in C\subseteq T$. In fact, if there is such a circuit for all $z$, then $T$ is a union of circuits, contrary to the assumption.

We will soon prove the claim that there exists a set $U$ which is a union of circuits such that $P_U\subseteq P_T$, $z\in U$, and for all $x\in M$, $|U \cap \{x, -x\}| \leq 1$.  Armed with the claim, we may proceed as follows.  We may choose $U$ to minimize the number of elements that are not in $T$.  If $x\in T$ is such that $-x\in U$, then let $V = (T \backslash\{x\}) \cup (U \backslash\{-x\})$.  Axiom (5) shows $V\in\mathcal{T}$, and clearly $|P_V| \leq |P_T \backslash \{x\}| < |P_T|$, so by minimality of $T$, $V$ is a union of circuits.  It is also clear that $P_V\subseteq P_T$ and $z\in V$.  We may use axiom (6) to modify $V$ so that $|V \cap \{x, -x\}| \leq 1$ for all $x\in M$ without breaking these properties.  This contradicts minimality of $U$ because $V\backslash T \subseteq (U\backslash T) \backslash \{-x\}$.  Thus $T \cap (-U) = \emptyset$.  Together with $P_U\subseteq P_T$, this yields $U\subseteq T$.  Since $z\in U$, and $U$ is a union of circuits, there is a circuit $C$ with $z\in C\subseteq U\subseteq T$, giving us a contradiction.

It remains to prove there is a set $U$ which is a union of circuits such that $P_U\subseteq P_T$, $z\in U$, and for all $x\in M$, $|U \cap \{x, -x\}| \leq 1$.  Since minimal nonempty elements of $\mathcal{T}$ are circuits, there is a circuit $C\subseteq T$.  If $z\in C$, we can take $U = C$, so assume not.  Let $x\in C$.  Let
\begin{equation}
    U' = (-C \backslash \{-x\}) \cup (T \backslash \{x\}).
\end{equation}
Using $-x\not\in T$, we see that $x\not\in P_{U'}$, but clearly $P_{U'}\subseteq P_T$.  Also, $z\in U'$ and $-z\not\in U'$ since $z\in T\backslash C$.  By axiom (5), $U'\in\mathcal{T}$.  If there is any element $y$ with $y, -y\in U'$, we use axiom (6) to remove one or both copies.  In this way, we obtain a subset $U\subseteq U'$ with $U\in \mathcal{T}$ and $z\in U$.  In particular, $|P_{U}| \leq |P_U'| < |P_T|$, so by minimality of $T$, $U$ is a union of circuits.  This establishes the claim.

Finally, we note that the oriented matroid structure is uniquely determined by the set of multicycles because the circuits are the minimal multicycles.
\end{proof}

Several of the conditions may be simplified if stated in terms of the hyperfield of signs $\mathbb{S}$. For this, it is convenient to adjoin $0$ to $\bar{M}$ in order to be able to multiply by arbitrary elements of $\mathbb{S}$.

\begin{mydef}
    We denote $\bar{M} \cup \{0\}$ by $\hat{M}$.  For $x\in \hat{M}$ and $a\in \mathbb{S}$ define $ax$ by $ax = x$ if $a = 1$, $ax = -x$ if $a = -1$ and $ax = 0$ if $a = 0$.  An \emph{$\hat{M}$-multicycle} is a multisubset $T\sqsubseteq \hat{M}$ such that the multiset $T_{\neq 0}\sqsubseteq\bar{M}$ of nonzero elements is an $\bar{M}$-multicycle (i.e. a multicycle in the sense of Definition \ref{def: main oriented def}).
\end{mydef}

\begin{pro}\label{pro: sign}
Let $M$ be an oriented matroid and $\mathcal{T}$ be the set of $\hat{M}$-multicycles.  Then the following hold.
    \begin{enumerate}[(a)]
    \item $\emptyset\in \mathcal{T}$.
    \item Let $a_1, \ldots, a_n\in \mathbb{S}$.  Then $T\sqcup\{a_1x, \ldots, a_nx\}\in \mathcal{T}$ if and only if there is some $b\in a_1 + \ldots + a_n$ such that $T\sqcup\{bx\}\in \mathcal{T}$.
    \item Let $a\in \mathbb{S}$.  If $T\in \mathcal{T}$ then $aT = \{ax\mid x\in T\}\in \mathcal{T}$.
    \item Let $T_1, T_2\in \mathcal{T}$ and let $S$ be a multiset with $S\leq T_1$ and $S\leq T_2$.  Then $T_1 \cup T_2\backslash S\in\mathcal{T}$.
    \item If $T_1, T_2\in\mathcal{T}$ and let $x\in T_1 \cap -T_2$.  Then $(T_1 \backslash \{x\}) \sqcup (T_2 \backslash \{-x\})\in\mathcal{T}$.
    \end{enumerate}
    Conversely any set $\mathcal{T}$ of finite multisubsets of $\hat{M}$ which satisfies the above is the set of multicycles for a unique oriented matroid.
\end{pro}
\begin{proof}
We show the conditions above (which are denoted by letters) are equivalent to the conditions of Proposition \ref{proposition: oriented multicycle axioms} (which are denoted by numbers).  Suppose first that the above conditions hold.  Since the empty sum is $\{0\}$, the $n = 0$ case of (b) shows that $T\sqcup\{0\}\in\mathcal{T}$ if and only if $T\in \mathcal{T}$.  In particular, whether $T\in \mathcal{T}$ depends only on the multisubset $T_{\neq 0}$ of nonzero elements.  We aim to show that the collection $\mathcal{T}_{\neq 0}$ of multisets $T\in \mathcal{T}$ with $0\not\in T$ satisfies the conditions of Proposition \ref{proposition: oriented multicycle axioms}.  (1) follows from (a).  Since $1 + 1 = \{1\}$, it follows from (b) that $T\sqcup\{x\} \in \mathcal{T}$ if and only if $T\sqcup\{x, x\}\in \mathcal{T}$.  From this observation, (2) follows easily.  (3) follows from (d).  (4) follows from (c) and (5) from (e).  (6) follows from (b) using $1 + (- 1) = \{0, 1, -1\}$.

Conversely suppose $\mathcal{T}$ is the set of $\hat{M}$-multicycles of an oriented matroid.  In other words, $\mathcal{T}_{\neq 0}$ satisfies the conditions of Proposition \ref{proposition: oriented multicycle axioms} and for any $T\sqsubseteq\hat{M}$, $T\in \mathcal{T}$ if and only if $T\sqcup\{0\}\in \mathcal{T}$.  Let $a_1, \ldots, a_n\in \mathbb{S}$.  To prove (b), we may suppose without loss of generality that none of the $a_i$ are $0$, since dropping zero terms does not change $a_1 + \ldots + a_n$ and zero terms do not affect whether $T\sqcup\{a_1x, \ldots, a_nx\}\in \mathcal{T}$.  Using $1 + 1 = \{1\}$ and (3), we may also drop duplicates.  Thus we have 4 cases: either $n = 0$, or $n = 1$ and $a_1 = 1$ or $a_1 = -1$ or $n = 2$, $a_1 = 1$, and $a_2 = -1$.  The $n = 0$ case holds because whether $T\in \mathcal{T}$ occurs depends only on $T_{\neq 0}$.  Both $n = 1$ cases are trivial.  And the $n = 2$ case is (6).  (a), (c), and (d) are straightforward consequences of (1), (4), and (3).  For (e), there are two cases; the case $x\neq 0$ follows easily from (5).  If $x = 0$, then $T_1\backslash\{0\}, T_2\backslash\{0\} \in \mathcal{T}$ so $(T_1\backslash\{0\})\sqcup(T_2\backslash\{0\})\in \mathcal{T}$ by (3).
\end{proof}

The following result shows that multicycles are closed under \emph{composition} in a certain sense.  For example, suppose $C_1 = \{x_1, \ldots, x_k, y_1, \ldots, y_m\}$ and $C_2 = \{a_1x_1, \ldots, a_kx_k, z_1, \ldots, z_n\}$ are circuits, with all the $x_i$, $y_i$, $z_i$, $-x_i$, $-y_i$ and $-z_i$ distinct.  Then their composition is defined as $C_1\circ C_2 = \{x_1, \ldots, x_k, y_1, \ldots, y_m, z_1, \ldots, z_n\}$.  For details, see \cite[Section 3.7]{bjorner1999oriented}.

\begin{pro}\label{pro: composition multicycle}
Let $M$ be an oriented matroid and $\mathcal{T}$ be the set of multicycles.  Let $T_1 = \{x_1, \ldots, x_k, y_1, \ldots, y_m\}\in \mathcal{T}$ and $T_2 = \{a_1x_1, \ldots, a_k x_k, z_1, \ldots, z_n\}\in \mathcal{T}$, where $x_i, y_i, z_i\in \bar{M}$ and $a_i\in \{-1, 1\}$.  Then
\begin{equation}
    \{x_1, \ldots, x_k, y_1, \ldots, y_m, z_1, \ldots, z_n \}\in\mathcal{T}
\end{equation}
\end{pro}
\begin{proof}
We will let $U = \{x_1, \ldots, x_k, y_1, \ldots, y_m, z_1, \ldots, z_n \}$ and $S = \mathrm{supp}(U)$.

Call a multicycle $T$ \emph{admissible} if
\begin{equation}
S\subseteq \mathrm{supp}(T)\subseteq S \cup \{a_1x_1, \ldots, a_kx_k\}.
\end{equation}
Admissible multicycles exist (for instance $T_1 \sqcup T_2$).  Let $T$ be an admissible multicycle that contains a minimal number of elements not belonging to $S$.  We claim $\mathrm{supp}(T) = S$.  Suppose otherwise.  By renumbering elements, we may assume $a_k x_k \in T$ and $a_kx_k\not\in S$ (so in particular $a_k = -1$).  By use of axiom (2) of Proposition \ref{proposition: oriented multicycle axioms}, we may assume $a_k x_k = -x_k$ occurs only once in $T$.  Let
\begin{equation}
    T' = T_1 \sqcup ((T_1 \backslash \{x_k\}) \sqcup (T \backslash \{-x_k\}).
\end{equation}
By axiom (5) of Proposition \ref{proposition: oriented multicycle axioms} and the fact that $\mathcal{T}$ is closed under $\sqcup$ (which follows from axioms (2) and (3) of that proposition), $T'$ is a multicycle. Since 
\begin{equation}
    \mathrm{supp}(T')\subseteq\mathrm{supp}(T_1) \cup \mathrm{supp}(T \backslash \{-x_k\}) = \mathrm{supp}(T) \backslash \{-x_k\},
\end{equation}
$T'$ contains fewer elements outside $S$ than $T$ does.  Observe that $\mathrm{supp}(T_1)\subseteq \mathrm{supp}(T')$ and $\{z_1, \ldots, z_n\} \subseteq \mathrm{supp}(T\backslash\{-x_k\}) \subseteq \mathrm{supp}(T')$ so $S\subseteq\mathrm{supp}(T')$.  Admissibility follows from
\begin{equation}
    S \subseteq \mathrm{supp}(T')\subseteq \mathrm{supp}(T) \backslash \{-x_k\} \subseteq S \cup \{a_1x_1, \ldots, a_kx_k\}.
\end{equation}
This contradicts minimality, establishing the claim that $\mathrm{supp}(T) = S = \mathrm{supp}(U)$.  Axiom (2) of Proposition \ref{proposition: oriented multicycle axioms} implies that $U$ is a multicycle, establishing the result.
\end{proof}

Vectors of an oriented matroids are defined in terms of composition of circuits. See \cite[Section 3.7]{bjorner1999oriented}. From Proposition \ref{pro: composition multicycle}, we have the following. 

\begin{cor}\label{corollary: oriented vectors are multicycles}
Let $M$ be an oriented matroid with underlying set $E$.  Let $V$ be a vector (which we view as the set $V^+ \cup \{-x\mid x\in V^-\}\subseteq\bar{M}$).  Then $V$ is a multicycle.
\end{cor}
\begin{proof}
From \cite[Proposition 3.7.2]{bjorner1999oriented}, $V$ is a composition of circuits.  Since circuits are multicycles, the above proposition implies the result.
\end{proof}

The join semilattice of flats of an oriented matroid carries an involution given by negation.  We may think of join semilattices with an involution as modules over $\mathbb{B}_\pm:=\mathbb{B}[s] / (s^2 = 1)$. Note that similar modules in tropical algebra were studied by Rowen in \cite{rowen2022algebras}.

\begin{mydef}
Let $M$ be a $\mathbb{B}_\pm$-module.  Then we associate to any collection $x_1, \ldots, x_n$ of elements of $M$ the \emph{signed bend relations}
\begin{equation}
    s x_i \leq \bigvee_{j\neq i} x_j \;\;\forall i.
\end{equation}
\end{mydef}

\begin{myeg}
Let $M$ be the set of polyhedral cones (equivalently $\mathbb{R}_{\geq 0}$-submodules) in $\mathbb{R}^n$.  Then $M$ is a $\mathbb{B}_\pm$-module, where the negation operator $s: M\rightarrow M$ is defined in the obvious way.

Now let $x_1, \ldots, x_k\in\mathbb{R}^n$ be such that $x_1 + \ldots + x_k = 0$.  Then for each $i$ we have
\begin{equation}
    -x_i\mathbb{R}_{\geq 0} \subseteq \bigvee_{j\neq i} x_j \mathbb{R}_{\geq 0}. 
\end{equation}
These relations are precisely the signed bend relations associated to $x_1, \ldots, x_k$.
\end{myeg}

\begin{mydef}
Let $M$ be an oriented matroid with underlying set $E$.  Let $N$ be a $\mathbb{B}_\pm$-module.  A \emph{$N$-valued covector} is a map $\phi:E \rightarrow N$ such that for every circuit $C$, the signed bend relations associated to $\{\phi(x)\mid x\in C\}$ hold, where we have implicitly extended $\phi$ to $\bar{M}$ by declaring $\phi(-x) = s\phi(x)$.
\end{mydef}

\begin{rmk}
We will show that the traditional definition of covectors corresponds to $\mathbb{B}_\pm$-valued covectors that never take the value $1 + s$.  Let $\phi: E\rightarrow \{0, 1, s\}\subseteq \mathbb{B}_\pm$ be a $\mathbb{B}_\pm$-valued covector.  Then for every circuit $C = \{x_1, \ldots, x_k\}$, for each $i$ we have
\begin{equation}
    s\phi(x_i) \leq \bigvee_{j\neq i} \phi(x_j).
\end{equation}
The above relation is vacuous if the right side is $1 + s$.  If the right side is zero then $\phi(x_i) = 0\in \{0, s\}$. If the right side is $1$ then we must have $\phi(x_i)\in\{0, s\}$.  In particular if $\phi(x_j)\in\{0, 1\}$ for all $j\neq i$ then $\phi(x_i)\in \{0, s\}$.  Contrapositively, if $\phi(x_i) = 1$ then there is some $j$ with $\phi(x_j) = s$.  Similarly, if $\phi(x_i) = s$ then $\phi(x_j) = 1$ for some $j$.

The converse direction is proven by reversing the above steps.  Thus, a $\mathbb{B}_\pm$-valued covector is equivalent to a map $E\rightarrow\{0, 1, -1\}$ such that neither $1$ or $-1$ occur exactly once in the image of any circuit.
\end{rmk}

\begin{pro}
Let $M$ be an oriented matroid with underlying set $E$.  Let $Q_M$ be the semilattice of flats viewed as a $\mathbb{B}_{\pm}$-module (where $s\in \mathbb{B}_{\pm}$ acts by negation).  Then the map $f: E\rightarrow Q_M$ given by $f(x) = \mathrm{cl}(x)$ is the universal covector, i.e. it is a covector and if $g: E \rightarrow N$ is a covector (where $N$ is a $\mathbb{B}_{\pm}$-module) then there is a unique $h: Q_M \rightarrow N$ such that $g=hf$.
\end{pro}
\begin{proof}
That $f$ is a covector follows immediately from the definitions.  Let $g: E \rightarrow N$ be a covector.  We may uniquely extend $g$ to a map (also denoted $g$) from $\bar{M}$ to $N$, and we do the same with $f$.  For any $S\subseteq \bar{M}$ define $h_S = \bigvee_{x\in S} g(x)$.  Define $h$ by $h(\mathrm{cl}(S)) = h_S = \bigvee_{x\in S} g(x)$.  Provided this is well-defined, it is clearly a homomorphism.  Moreover, it is clear that $g = hf$ and that $h$ is the unique such map.  Thus it remains to show $h_S$ depends only on $\mathrm{cl}(S)$.

Let $x\in \mathrm{cl}(S)$.  Then there is a circuit $C$ such that $-x\in C\subseteq S\cup \{-x\}$.  Since $g$ satisfies the corresponding bend relations,
\begin{equation}
    g(x) \leq \bigvee_{y\in C \backslash \{-x\}} g(y) \leq \bigvee_{y\in S} g(y) = h_S.
\end{equation}
Thus we have
\begin{equation}
    \bigvee_{x\in \mathrm{cl}(S)} g(x) \leq h_S = \bigvee_{x\in S} g(x) \leq \bigvee_{x\in \mathrm{cl}(S)} g(x),
\end{equation}
which expresses $h_S$ in terms of $\mathrm{cl}(S)$.
\end{proof}

\begin{rmk}
From the universal property we see that the lattice of flats $Q_M$ must be the quotient of the free $\mathbb{B}_{\pm}$-module on $E$ by the signed bend relations associated to circuits.
\end{rmk}

\section{Multicycles in valuated matroids} \label{section: valuated matroids}

In this section, we introduce multicycles for valuated matroids. We refer the reader to Section \ref{subsection: prelim val} for backgrounds and notations. We will often refer the reader to \cite{jun2026closure}, where we introduce the closure operator cryptomorphism for valuated matroids.

\begin{mydef}
Let $M$ be a valuated matroid on $E$.  An $\hat{M}$-\emph{multicycle} (or simply a multicycle) in $M$ is a finite multisubset $T\sqsubseteq\hat{M}$ such that if a flat $F$ (in the sense of Definition \ref{definition: flat of val mat}) contains all elements of $\supp(T\backslash\{x\})$ for some $x$ then $F$ contains $\supp(T)$.
\end{mydef}

\begin{myeg}Let $K$ be a valued field with surjective valuation.  Let $V$ be a $K$-vector space and $E\subseteq V$.  Let $M$ be the linear valuated matroid.  Let $a_1, \ldots, a_n\in \mathbb{T}$ and $x_1, \ldots, x_n\in E$.  If there exist $c_1, \ldots, c_n\in K$ with $v(c_i) = a_i$ and $\sum c_i x_i = 0$ then $\{a_1x_1, \ldots, a_nx_n\}$ is a multicycle.  To see this, observe that any $\mathcal{O}_K$-submodule of $V$ which contains all but one of the $c_i x_i$ contains $c_i x_i$ for all $i$.  Using Proposition \ref{proposition: flats of linear valuated matroids}, any flat that contains all but one of the $a_i x_i$ contains all of them, so $\{a_1x_1, \ldots, a_nx_n\}$ is indeed a multicycle.

The converse direction is true under the additional hypothesis that the residue field of $K$ is infinite.  Suppose $\{a_1x_1, \ldots, a_nx_n\}$ is a multicycle.  Choose elements $d_i\in K$ for $i\leq n$ such that $v(d_i) = a_i$.  Let $N_k\subseteq V$ be the $\mathcal{O}_K$-submodule generated by $\{d_i x_i\mid i\neq k\}$.  Then using Proposition \ref{proposition: flats of linear valuated matroids}, we see that $d_k x_k \in N_k$.  Hence we obtain equations
\begin{equation}
    \sum_i \lambda_{ki} x_i = 0,
\end{equation}
where $\lambda_{kk} = d_k$ and $v(\lambda_{ki}) \leq v(d_i)$.  Choose units $u_1, \ldots, u_n\in\mathcal{O}_K^\times$.  Let $c_i = \sum_k u_k \lambda_{ki}$.  Note that $v(u_k\lambda_{ki}) \leq v(d_i)$ and equality holds when $k = i$.  Hence in the equations
\begin{equation}
    d_i^{-1} c_i = \sum_k d_i^{-1} u_k \lambda_{ki},
\end{equation}
all terms belong to $\mathcal{O}_K$ and not all terms belong to the maximal ideal. When passing to the residue field, at least one term on the right is nonzero.  Moreover, we can ensure
\[
d_i^{-1}c_i = \sum_k d_i^{-1} u_k \lambda_{ki} \not\equiv 0 (\mathrm{mod}\; \mathfrak{m}_K)
\]
for all $i$ by choosing the $u_k$ appropriately (since the residue field $F$ is infinite, $F^n$ is not a finite union of hyperplanes). Consequently, $v(c_i) = v(d_i) = a_i$.  Also $\sum_i c_ix_i = \sum_{i,k} u_k\lambda_{ki}x_i = 0$.  Hence the $c_i$ are as claimed.
\end{myeg}

As in the case for oriented matroids, we may define module-valued covectors and the universal covector in this setting. We introduced the following in \cite{jun2026closure}. For module-valued covectors, we denote $\mathbb{R}\cup \{-\infty\}$ by $\mathbb{R}_{\max}$ and we view it as the tropical semifield.

\begin{mydef}
Let $M$ be a valuated matroid on a finite set $E$.  Let $N$ be an $\mathbb{R}_{\max}$-module.  An \emph{$N$-valued covector} is a function $f: E\rightarrow N$ such that for any circuit $c$ and any $x\in E$,
\begin{equation}
    \bigvee_{y\in E} c(y) f(y) = \bigvee_{y\in E\backslash\{x\}} c(y) f(y).
\end{equation}
\end{mydef}

\begin{mydef}[\cite{giansiracusa2018grassmann}]
Let $M$ be a valuated matroid on a finite set $E$. Let $Q_M$ be the quotient of the free $\mathbb{R}_{\max}$-module generated by $E$ by relations
\begin{equation}
    \bigvee_{y\in E} c(y) y = \bigvee_{y\in E\backslash\{x\}} c(y) y
\end{equation}
for every circuit $c$ and every $x\in E$. 
\end{mydef}

The natural map 
\begin{equation}\label{equation: univ}
\text{cl}: E\rightarrow Q_M    
\end{equation}
is a $Q_M$-valued covector.  In fact, $Q_M$ is the \emph{universal covector} in the sense that for any $N$-valued covector $f: E\rightarrow N$ (with $N$ an $\mathbb{R}_{\max}$-module), there is a unique module homomorphism $\phi: Q_M\rightarrow N$ such that $f =\phi \circ \mathrm{cl}$. This directly follows from the universal properties of free and quotient modules over $\mathbb{R}_{\max}$. See, \cite[Section 3]{jun2026closure} for more details. 

 Multicycles of valuated matroids can be reformulated in terms of the closure operator or in terms of covectors as follows.

\begin{lem}\label{lemma: closure lem}
Let $M$ be a valuated matroid with underlying set $E$.  Let $T=\{v_1, \ldots, v_n\} \sqsubseteq \hat{M}$. Then the following are equivalent: 
\begin{enumerate}
    \item 
$T$ is a multicycle.
    \item 
For all $j$ we have $v_j \in \mathrm{cl}(\{v_i\mid i\neq j\})$.
    \item
For any $\mathbb{R}_{\max}$-module $N$ and any $N$-valued covector $\phi: E \rightarrow N$, the bend relations for $\bigvee_i a_i \phi(x_i)$ hold, i.e. for any $j$,
    \begin{equation}\label{equation: orthogonality of valuated cocircuits and multicycles}
        \bigvee_{i\neq j}a_i \phi(x_i) = \bigvee_i a_i \phi(x_i),
    \end{equation}
where $a_ix_i=v_i$.
\end{enumerate}
\end{lem}
\begin{proof}The first two conditions are trivially equivalent.  The third condition is equivalent to requiring that \eqref{equation: orthogonality of valuated cocircuits and multicycles} holds for the universal covector, which is the map $\mathrm{cl}: E\rightarrow Q_M$ in \eqref{equation: univ}.  Thus the third condition is equivalent to
\begin{equation}
    \bigvee_{i\neq j}\mathrm{cl}(v_i) = \bigvee_{i\neq j}\mathrm{cl}(a_i x_i) = \bigvee_{i}\mathrm{cl}(a_i x_i) = \bigvee_{i}\mathrm{cl}(v_i).
\end{equation}
This is equivalent to the second condition.
\end{proof}

We have the following elimination law for multicycles.

\begin{lem}[Multicycle elimination]\label{lemma: mult eli}
Let $M$ be a valuated matroid and let $T_1, T_2$ be multicycles.  Suppose $x\in T_1$ and $x\in T_2$.  Then $T = (T_1 \backslash\{x\})\sqcup(T_2\backslash\{x\})$ is a multicycle.
\end{lem}
\begin{proof}
Let $F$ be a flat and $y\in T$ and suppose $T\backslash\{y\}\sqsubseteq F$.  We suppose without loss of generality that $y\in T_1\backslash\{x\}$.  Then 
\begin{equation}
    T_2 \backslash\{x\} \leq (T_1 \backslash\{x, y\})\sqcup (T_2 \backslash \{x\}) = T \backslash \{y\} \sqsubseteq F.
\end{equation}
Since $F$ is a flat and $T_2$ is a multicycle, this implies $x\in F$.  On the other hand, the same calculation gives $T_1 \backslash \{x, y\} \sqsubseteq F$.  Since $x\in F$, $T_1\backslash\{y\}\sqsubseteq F$ so $y\in F$.  Hence $T$ is a multicycle.
\end{proof}

The following lemma shows that flats and covectors can be described in terms of multicycles.  Since a valuated matroid can be described in terms of flats or covectors, this implies a valuated matroid is determined by the set of multicycles.

\begin{lem}\label{lemma: closure multicycle}
Let $M$ be a valuated matroid with underlying set $E$ and let $\mathcal{T}$ be the set of multicycles.
\begin{enumerate}
\item Let $F\subseteq \hat{M}$ be nonempty.  Then $F$ is a flat if and only if for any $T\in\mathcal{T}$ and any $v\in T$ such that $T\backslash\{v\}\sqsubseteq F$, we have $v\in F$.
\item Let $S\sqsubseteq \hat{M}$.  Then
    \begin{equation}\label{equation: valuated closure via multicycles}
        \mathrm{cl}(S) = \{v\in \hat{M} \mid \exists T\in\mathcal{T} \textrm{ such that }v\in T\textrm{ and }T\backslash\{v\}\sqsubseteq S\}.
    \end{equation}
\item Let $\phi: E\rightarrow N$ where $N$ is an $\mathbb{R}_{\max}$-module.  Then $\phi$ is an $N$-valued covector if and only if for every multicycle $T = \{a_1x_1, \ldots, a_nx_n\}$ and every $j$ we have
\begin{equation}\label{equation: orthogonality of valuated cocircuits and multicycles 2}
\bigvee_{i\neq j} a_i\phi(x_i) = \bigvee_{i} a_i\phi(x_i).
\end{equation}
\end{enumerate}
\end{lem}
\begin{proof}
$(1)$ Note that any flat has the stated property by definition of a multicycle.  Suppose instead that $F$ has the stated property.  We first show that $F$ is downward closed.  Suppose $v\in F$ and $w\leq v$.  Since flats are downward closed, any flat which contains $v$ also contains $w$.  Equivalently, any flat which contains all but one element of $\{v, v, w\}$ contains the remaining element, so $\{v, v, w\}$ is a multicycle.  By the assumption on $F$ and the fact that $\{v, v\}\sqsubseteq F$, we obtain $w\in F$.  Finally it follows immediately from the definitions of flat and multicycle together with Lemma \ref{lemma: closure lem} that any circuit set is a multicycle.  So by the assumption on $F$, if $F$ contains all but one element of a circuit set then $F$ contains the remaining element.  Hence $F$ is a flat.

(2) Let $P$ denote the right side of \eqref{equation: valuated closure via multicycles}.  Suppose $F$ is a flat with $S\subseteq F$.  If $v\in P$, then there is $T\in\mathcal{T}$ such that $v\in T$ and $T\backslash\{v\}\sqsubseteq S\subseteq F$ so $v\in F$.  Thus it suffices to show $P$ is a flat.  Choose $T\in\mathcal{T}$ and $v\in T$ such that $T\backslash \{v\}\sqsubseteq P$.  We must show $v\in P$ by (1).

We may assume that $T$ is a counterexample such that the number (with multiplicity) of elements of $T\backslash\{v\}$ which do not belong to $S$ is minimal.  Note that if $T\backslash\{v\}\sqsubseteq S$ then $v\in P$ by definition of $P$, so the result holds in this case.  Now choose $w\in T\backslash\{v\}$ with $w\not\in S$.  Then $w\in P$. Hence, there is some $T'\in\mathcal{T}$ with $T' \backslash\{w\}\sqsubseteq S$.  Let 
\begin{equation}
    T'' = (T \backslash \{w\}) \sqcup (T' \backslash\{w\}).
\end{equation}
By multicycle elimination (Lemma \ref{lemma: mult eli}), $T''$ is a multicycle.  And clearly $T''\backslash\{v\}\sqsubseteq S$, so $v\in P$.

(3) We have seen that covectors have the stated property.  Suppose a map $\phi$ is such that \eqref{equation: orthogonality of valuated cocircuits and multicycles 2} holds for all $j$ and all multicycles $T$.  As we mentioned above, circuit sets are multicycles, and hence \eqref{equation: orthogonality of valuated cocircuits and multicycles 2} holds for all circuit sets.  This implies $\phi$ is a $N$-valued covector.
\end{proof}

We saw that in the case of ordinary matroids $\{x, x, y_1, \ldots, y_n\}$ is a multicycle if and only if either $\{y_1, \ldots, y_n\}$ or $\{x, y_1, \ldots, y_n\}$ is a multicycle.  The following lemma is an analogue for valuated matroids. In what follows we will view $\mathbb{R}\cup\{-\infty\}$ as the tropical hyperfield $\mathbb{T}$. See the discussion at the beginning of Section \ref{section: valuated matroids}.

\begin{lem}\label{lemma: replace}
Let $M$ be a valuated matroid.  Let $w, v_1, \ldots, v_n\in \hat{M}$ and $a_1, \ldots, a_m\in \mathbb{T}$ (with $m\geq 1$).  Then the following are equivalent:
\begin{enumerate}
    \item $\{a_1w, \ldots, a_mw, v_1, \ldots, v_n\}$ is a multicycle.
    \item There is some $b \in \mathbb{T}$ such that the maximum among $b, a_1, \ldots, a_m$ occurs at least twice and $\{bw, v_1, \ldots, v_n\}$ is a multicycle.
\end{enumerate}
\end{lem}
\begin{proof}To simplify notation, assume that $a_1 \geq \ldots \geq a_m$.

We first claim that if $\{w, w, v_1, \ldots, v_n\}$ is a multicycle then there is some $\beta \leq 1$ such that $\{\beta w, v_1, \ldots, v_n\}$ is a multicycle.  In fact, by Lemma \ref{lemma: closure lem}, the condition that $\{w, w, v_1, \ldots, v_n\}$ is a multicycle implies that for all $i$,
\begin{equation}v_i \in \mathrm{cl}(\{w\} \cup \{v_j\mid j\neq i\}).
\end{equation}
By applying the closure exchange axiom (Theorem \ref{theorem: valuated closure axioms} (4)) we obtain some $\beta_i\leq 1$ such that 
\begin{equation}
v_i \in \mathrm{cl}(\{\beta_i w\} \cup \{v_j\mid j\neq i\})
\end{equation}
and
\begin{equation}
    \beta_i w \in \mathrm{cl}(v_1, \ldots, v_n).
\end{equation}
Let $\beta = \max_i \beta_i$.  Then for all $i$ we have
\begin{equation}
v_i \in \mathrm{cl}(\{\beta w\} \cup \{v_j\mid j\neq i\})
\end{equation}
and by Theorem \ref{theorem: valuated closure axioms} (4), we have
\begin{equation}
    \beta w \in \mathrm{cl}(v_1, \ldots, v_n).
\end{equation}
This implies $\{\beta w, v_1, \ldots, v_n\}$ is a multicycle as claimed.

Next, suppose $\{a_1w, \ldots, a_mw, v_1, \ldots, v_n\}$ is a multicycle.  We consider cases according to whether $a_1 = a_2$.  In the case that $a_1 = a_2$, for each $i$ we have, by the definition of multicycle,
\begin{equation}\label{equation: 46}
v_i \in \mathrm{cl}(\{a_j w \mid j\leq m\} \cup \{v_j \mid j\neq i\}) = \mathrm{cl}(\{a_1 w\} \cup \{v_j \mid j\neq i\}).
\end{equation}
Additionally,
\begin{equation}
a_1 w \in \mathrm{cl}(a_1 w, v_1, \ldots, v_n).
\end{equation}
This implies that $\{a_1w, a_1w, v_1, \ldots, v_n\}$ is a multicycle.  By the above claim there is some $\beta \leq 1$ such that with $b=\beta a_1$, $\{bw, v_1, \ldots, v_n\}$ is a multicycle.  Since $b \leq a_1 = a_2 = \max_i a_i$, the bend relations for $b\vee a_1 \vee \ldots \vee a_n$ hold.  So the second condition of the lemma holds in this case.

Now, suppose $a_1 \neq a_2$.  Note that
\begin{equation}
a_1 w \in\mathrm{cl}(a_2w, \ldots, a_m w, v_1, \ldots, v_n) = \mathrm{cl}(a_2 w, v_1, \ldots, v_n).
\end{equation}
By Theorem \ref{theorem: valuated closure axioms} (5), we obtain
\begin{equation}
a_1 w \in \mathrm{cl}(v_1, \ldots, v_m).
\end{equation}
Additionally, for each $i$, \eqref{equation: 46} holds.  Thus $\{a_1w, v_1, \ldots, v_n\}$ is a multicycle.  Moreover, the maximum in $\{a_1\} \sqcup \{a_1, a_2, \ldots, a_n\}$ occurs at least twice. So the second condition of the lemma holds with $b = a_1$.

Conversely, suppose there is some $b$ such that $\{bw, v_1, \ldots, v_m\}$ is a multicycle and such that the maximum among $b, a_1, \ldots, a_m$ occurs at least twice.  To avoid introducing notation for this maximum, it will be useful to observe that the maximum equals $a_1$.  Let $F$ be a flat which contains all but one element of $T = \{bw, a_1w, \ldots, a_m w\}$.  Since $a_1w$ occurs at least twice in this multiset, we have $a_1w\in F$.  Since $F$ is downward closed and every element of $T$ is $\leq a_1 w$, this implies $T\sqsubseteq F$.  Since $F$ was arbitrary, $T$ is a multicycle.  Now we apply multicycle elimination to obtain a multicycle
\begin{equation}
(\{bw, a_1w, \ldots, a_mw\} \backslash \{bw\}) \sqcup (\{bw, v_1, \ldots, v_n\} \backslash \{bw\}) = \{a_1w, \ldots, a_mw, v_1, \ldots, v_n\}.
\end{equation}
\end{proof}

\begin{lem}
Let $M$ be a valuated matroid and $T\sqsubseteq \hat{M}$.  
\begin{enumerate}
\item 
$\emptyset\subseteq \hat{M}$ is a multicycle.
\item 
Let $a\in\mathbb{T}$.  If $T$ is a multicycle then $aT = \{av\mid v\in T\}$ is a multicycle.
\item 
$T$ is a multicycle if and only if $T\sqcup \{\mathbf{0}\}$ is a multicycle.
\end{enumerate}
\end{lem}
\begin{proof}
    (1) is trivial.  (2) is also trivial in light of $\mathrm{cl}(aS) = a\mathrm{cl}(S)$.  
    For (3), assume $\{x_1, \ldots, x_n\}$ is a multicycle.  Then 
    \begin{equation}
        x_i \in \mathrm{cl}(\{x_j \mid j\neq i\}) = \mathrm{cl}(\{\mathbf{0}\}\sqcup\{x_j \mid j\neq i\}).
    \end{equation}
    We also have
    \begin{equation}
        \mathbf{0} \in \mathrm{cl}(\{x_1, \ldots, x_n\}).
    \end{equation}
    Together these equations say $\{\mathbf{0}, x_1, \ldots, x_n\}$ is a multicycle.  Similarly if $\{\mathbf{0}, x_1, \ldots, x_n\}$ is a multicycle then
    \begin{equation}
         x_i \in \mathrm{cl}(\{\mathbf{0}\}\sqcup\{x_j \mid j\neq i\}) = \mathrm{cl}(\{x_j \mid j\neq i\}),
    \end{equation}
    so $\{x_1, \ldots, x_n\}$ is a multicycle.
\end{proof}

The following theorem gives a cryptomorphic axiomatization of valuated matroids.
\begin{mythm}\label{theorem: valuated multicycles}
Let $E$ be a set and $\hat{M}$ be the quotient of $\mathbb{T}\times E$ which collapses $\{-\infty\}\times E$ to $\mathbf{0}$.  Let $\mathcal{T}$ be a collection of finite multisubsets of $\hat{M}$.  Then there is a (necessarily unique) valuated matroid structure on $E$ such that $\mathcal{T}$ is the set of multicycles if and only if the following hold.
\begin{enumerate}
    \item 
    $\emptyset\in \mathcal{T}$.
    \item 
    $T\in \mathcal{T}$ if and only if $T\sqcup\{\mathbf{0}\}\in\mathcal{T}$.
    \item 
    If $T\in\mathcal{T}$ and $a\in\mathbb{T}$ then $aT\in\mathcal{T}$.
    \item 
    If $T_1, T_2\in\mathcal{T}$ and $v\in T_1 \cap T_2$ then $(T_1\backslash v) \sqcup (T_2 \backslash v)\in\mathcal{T}$.
    \item 
    Let $a_1, \ldots, a_m\in \mathbb{T}$ (with $m\geq 1$)\footnote{This condition is also true for $m = 0$; in fact the $m = 0$ case is precisely condition (2).} and $w, v_1, \ldots, v_n\in\hat{M}$.  Then $\{a_1w, \ldots, a_mw, v_1, \ldots, v_n\}\in\mathcal{T}$ if and only if there is some $b\in\mathbb{T}$ such that the maximum among $b, a_1, \ldots, a_m$ occurs at least twice and $\{bw, v_1, \ldots, v_n\}\in\mathcal{T}$.
    \item 
    Let $T_1, T_2\in\mathcal{T}$.  Let $S\sqsubseteq\hat{M}$ be such that $S\leq T_1$ and $S\leq T_2$.  Then $T_1\sqcup T_2 \backslash S\in\mathcal{T}$.
\end{enumerate}
\end{mythm}

In proving the above theorem, we will make use of the following lemmas.

\begin{lem}
Let $E$, $\hat{M}$ and $\mathcal{T}$ be as in Theorem \ref{theorem: valuated multicycles} and assume $\mathcal{T}$ satisfies conditions (1)-(6) from that theorem.  Define a map $\psi: E\rightarrow\mathbb{T}$ to be a \emph{quasivector} if
\begin{equation}
\{\psi(x)x\mid x\in E \textrm{ and }\psi(x)\neq -\infty\}\in \mathcal{T}.
\end{equation}
Then if $\phi, \psi$ are quasivectors, so is $\phi \vee \psi$.
\end{lem}
\begin{proof}
Let $T_\phi = \{\phi(x)x\mid x\in E \textrm{ and }\phi(x)\neq -\infty\}$ and define $T_\psi$ similarly.  Both are sets and belong to $\mathcal{T}$.  Hence so does $T_\phi \cup T_\psi = T_\phi \sqcup T_\psi \backslash (T_\phi \cap T_\psi)$ (axiom (6) of Theorem \ref{theorem: valuated multicycles}).  Thus there is some $T \in \mathcal{T}$ (e.g. $T_\phi\cup T_\psi$) satisfying the following conditions.
\begin{enumerate}
    \item 
$T\subseteq T_\phi \cup T_\psi$.  In particular, $T$ has no repeated elements.
    \item 
$T\in\mathcal{T}$.
    \item 
$(\phi(x) \vee \psi(x))x\in T$ for all $x\in E$ such that $\phi(x)\vee \psi(x)\neq -\infty$. For $T_\phi \cup T_\psi$, this occurs since $(\phi(x)\vee \psi(x))x$ is equal to either $\phi(x)x$ or $\psi(x)x$ and either of which is in $T_\phi\cup T_\psi$. 
\end{enumerate}
Henceforth, we let $T$ be a set which has minimal cardinality among all sets satisfying the above.

Fix $x\in E$.  Suppose $\phi(x) < \psi(x)$ and that $\phi(x)x\in T$ (we also have $\psi(x)x\in T$ by the last axiom above).  There is some $c$ such that the maximum among $\phi(x), \psi(x), c$ occurs twice (so $c = \psi(x)$) and $T\backslash\{\phi(x)x,\psi(x)x\}\sqcup\{cx\}\in \mathcal{T}$.  Thus $T\backslash\{\phi(x)x\}\in\mathcal{T}$. Moreover, we have
\[
(\phi(x)\vee \psi(x))x = \psi(x)x\in T\backslash\{\phi(x)x\} \subseteq T\subseteq T_\phi \cup T_\psi.
\]
Thus $T\backslash\{\phi(x)x\}$ satisfies the above, contradicting minimality.  Thus the only multiple of $x$ belonging to $T$ is $\psi(x)x = (\phi(x) \vee \psi(x))x$.  The same occurs if $\psi(x) < \phi(x)$.  If $\phi(x) = \psi(x)$ then $(\phi(x)\vee \psi(x))x$ is the only multiple of $x$ in $T_\phi\cup T_\psi$ and hence in $T$.

Thus $\{(\phi(x)\vee\psi(x))x \mid \phi(x)\vee\psi(x)\neq -\infty\} = T\in \mathcal{T}$.  This implies $\phi\vee\psi$ is a quasivector.
\end{proof}

\begin{lem}\label{lemma: downcl}
Let $E$, $\hat{M}$ and $\mathcal{T}$ be as in Theorem \ref{theorem: valuated multicycles}.  Let $T\in\mathcal{T}$. Suppose $cx\in T$ for some $c\in\mathbb{T}^\times$ and $x\in E$ (in particular, we assume $T\neq\emptyset$).  Suppose also that $\{cx, dx\}\not\leq T$ for any $d\in\mathbb{T}^\times$.  Then there is some nonempty $T'\in \mathcal{T}$ such that the following hold:
\begin{enumerate}
    \item 
$T'\sqsubseteq \supp(T)_\downarrow:=\{ay \mid  ay \leq by  \textrm{ for some $by \in \supp(T)$}\}$. 
    \item 
$cx\in T'$ and $\{cx, dx\}\not\leq T'$ for any $d\in\mathbb{T}^\times$.
    \item 
For any $a, b\in\mathbb{T}$ and $y\in E$, $\{ay, by\}\not\leq T'$.  In particular, $T'$ contains no repeated elements.
    \item 
$\mathbf{0}\not\in T'$.
\end{enumerate}
\end{lem}
\begin{proof}
We proceed by induction on the size of $T$ (with multiplicity).  If $T$ consists of a single nonzero element, then $T' = T$ works.  So we may suppose $|T| \geq 2$.

If we can construct a nonempty multisubset $T''\in\mathcal{T}$ with $|T''| < |T|$ such that (1) and (2) hold, then by the inductive hypothesis, we may apply the lemma to $T''$ to construct some $T'$ such that the following hold.
\begin{itemize}
    \item 
    $T'\sqsubseteq \supp(T'')_\downarrow \subseteq \supp(T)_\downarrow$.
    \item 
    $cx\in T''$ and $\{cx, dx\}\not\leq T''$ for any $d\neq 0$ so $cx\in T'$ and $\{cx, dx\}\not\leq T'$ for any $d\neq 0$.
    \item 
    For any $a, b\in\mathbb{T}$ and $y\in E$, $\{ay, by\}\not\leq T'$.
    \item 
    $\mathbf{0}\not\in T'$.
\end{itemize}
Thus it suffices to construct such a $T''$.  Note that if $|T''| = |T| - 1$, then $T''$ is nonempty and $|T''| < |T|$.

Suppose $\mathbf{0}\in T$ and let $T'' = T \backslash\{\mathbf{0}\}$.  Then clearly $|T''| = |T| - 1$, $T''\in\mathcal{T}$ and $T''\sqsubseteq \supp(T)_\downarrow$.  Additionally, $cx\in T''$ and $\{cx, dx\}\not\in T''$ for any $d\in\mathbb{T}^\times$.  This concludes the proof in the case $\mathbf{0}\in T$.  Thus for the rest of the proof, we may suppose $\mathbf{0}\not\in T$.

Next suppose $\{ay, by\}\leq T$ for some $a, b\in\mathbb{T}$ and some $y\in E$.  Then there is some $\gamma$ such that the maximum among $a, b, \gamma$ occurs twice and
\begin{equation}
    T'':=T \sqcup \{\gamma y\}\backslash\{ay, by\}\in \mathcal{T}.
\end{equation}  
It is clear that $|T''| = |T| - 1$.  Since $\gamma\leq\max(a,b)$, we also have $T''\sqsubseteq \supp(T)_\downarrow$.  We must show $cx\in T''$ and that there is no $d\neq 0$ such that $\{cx, dx\}\leq T''$.  Suppose on the first that $y = x$.  If $a = c$, then we have $\{cx, bx\}\leq T$, contradicting axiom (2).  If $a\neq c$, then $\{ax, cx\}\leq T$, so again we get a contradiction.  Thus $y\neq x$, so that $\{ay, by, \gamma y\}$ does not contain a nonzero multiple of $x$ and hence $T''$ contains the same nonzero multiples of $x$ as $T$.  Hence $cx\in T''$ and for any $d\neq 0$, $\{cx, dx\}\not\leq T''$.

Suppose none of the above cases hold and let $T' = T$.  We have already dealt with the cases where axioms (3) and (4) fail.  But (1) and (2) are trivial when $T' = T$, so the proof is complete.
\end{proof}

Recall that an algebraic closure operator on a set is a closure operator satisfying some finiteness condition. See, \cite[Definition 2.4]{jun2026closure} for the precise definition. The following lemma shows that a family of multisubsets of an arbitrary set defines an algebraic closure operator similar to the closure operator of a matroid.

\begin{lem}\label{lemma: closure operator from fusion axiom}
Let $\hat{M}$ be an arbitrary set, and let $\mathcal{T}$ be a family of finite multisubsets.  Assume that for any $T, T'\in \mathcal{T}$ and any $x\in \mathrm{supp}(T) \cap \mathrm{supp}(T')$, $(T\backslash \{x\}) \sqcup (T'\backslash\{x\}) \in \mathcal{T}$. Assume also that for any $x\in\hat{M}$, $\{x,x\}\in\mathcal{T}$. For $S\subseteq \hat{M}$ define
\begin{equation}
    \mathrm{cl}(S) = \{v \in \hat{M} \mid \exists T\in\mathcal{T} \textrm{ such that }v\in T\textrm{ and }T\backslash\{v\}\sqsubseteq S\}.    
\end{equation}
Then $\mathrm{cl}$ is an algebraic closure operator on $\hat{M}$.
\end{lem}
\begin{proof}
It is clear that if $A\subseteq B$ then $\mathrm{cl}(A)\subseteq\mathrm{cl}(B)$ and that $S\subseteq\mathrm{cl}(S)$ for any $S$. Fix a filtration $S_i$ of subsets of $\hat{M}$.  If $v\in\mathrm{cl}(\bigcup S_i)$, then there is some $T\in\mathcal{T}$ with $v\in T$ and $T\backslash\{v\}\sqsubseteq\bigcup S_i$.  Since $T$ is finite, $T\backslash\{v\}\sqsubseteq S_i$ for some $i$ and then $v\in\mathrm{cl}(S_i)$, establishing algebraicity.

Let $S\subseteq\hat{M}$ and suppose $v\in\mathrm{cl}(\mathrm{cl}(S))$ and suppose for the sake of contradiction that $v\not\in\mathrm{cl}(S)$.  The definition of closure ensures there is some $T\in\mathcal{T}$ such that $v\in T$ and $T\backslash\{v\}\sqsubseteq\mathrm{cl}(S)$.  Among all $T$ satisfying these properties, choose the one that minimizes the number (with multiplicity) of elements of $T$ that do not belong to $S$.  There is some $w\in T\backslash\{v\}$ with $w\not\in S$ (otherwise $v\in \mathrm{cl}(S))$.  Since $w\in\mathrm{cl}(S)$, there is some $T'\in\mathcal{T}$ with $w\in T'$ and $T'\backslash\{w\}\sqsubseteq S$.  Then, we have
\[
T'':=(T\backslash\{w\}) \sqcup (T'\backslash\{w\})\in\mathcal{T}.
\]
Furthermore $v\in T''$ and $T''\backslash\{v\}\sqsubseteq\mathrm{cl}(S)$ and $T''$ contains one fewer element outside $S$ than $T$ does.  This contradicts minimality, so $\mathrm{cl}$ is an algebraic closure operator as claimed.
\end{proof}

\begin{proof}[Proof of Theorem \ref{theorem: valuated multicycles}]
Given a valuated matroid $M$ with underlying set $E$,  we have already verified that the set of multicycles satisfies all our assumptions on $\mathcal{T}$.  Furthermore, we have seen that the set of multicycles determines the valuated matroid by Lemma \ref{lemma: closure multicycle} together with the closure operator characterization of valuated matroids (Theorem \ref{theorem: valuated closure axioms}).  Thus we have obtained an injection from the set of valuated matroids with underlying set $E$ to the set of sets $\mathcal{T}$ which satisfy the multicycle axioms, and we must show it is surjective.

Suppose $\mathcal{T}$ satisfies the multicycle axioms.  Our goal is to construct a valuated matroid (equivalently a closure operator satisfying the valuated closure axioms) such that the set of multicycles is $\mathcal{T}$.  For $S\subseteq\hat{M}$, let 
\begin{equation}\label{eq: clos}
\mathrm{cl}(S) = \{v \in \hat{M} \mid \exists T\in\mathcal{T} \textrm{ such that }v\in T\textrm{ and }T\backslash\{v\}\sqsubseteq S\}.    
\end{equation}
By Lemma \ref{lemma: closure operator from fusion axiom}, $\mathrm{cl}$ is an algebraic closure operator.  

We claim that $\mathrm{cl}$ is in fact the closure operator of some valuated matroid. In other words, we prove the conditions in Theorem \ref{theorem: valuated closure axioms} below.

(1) $\mathbf{0}\in\mathrm{cl}(\emptyset)$ since $\{\mathbf{0}\}\in\mathcal{T}$.  

(2) For $a\in\mathbb{T}^\times$, $\mathrm{cl}(aS) = a\mathrm{cl}(S)$ follows from the fact that if $T\in\mathcal{T}$ then $aT, a^{-1}T\in\mathcal{T}$.  

(3) Suppose $v\leq w$ for some $w\in\mathrm{cl}(S)$.  Then $v = \beta w$ for some $\beta\leq 1$.  In particular, the maximum in $\{0, \beta, 1, 1\}$ occurs at least twice.  Since $\{\mathbf{0}\}\in\mathcal{T}$ by axioms (2) and (5) given in Theorem \ref{theorem: valuated multicycles}, we obtain $\{\beta w, w, w\}\in\mathcal{T}$.  Since $\{\beta w, w, w\}\backslash\{\beta w\}  \sqsubseteq \mathrm{cl}(S)$, $\beta w\in \mathrm{cl}(\mathrm{cl}(S)) = \mathrm{cl}(S)$ so $\mathrm{cl}(S)$ is downward closed.

(4) Suppose $ax\in \mathrm{cl}(S \cup \{by\})$ for some $x, y\in E$ and $a, b\in\mathbb{T}$.  Then there exists $T\in\mathcal{T}$ such that $ax\in T$ and $T\backslash\{ax\}\sqsubseteq S\cup\{by\}$.  Write $T = A \sqcup B \sqcup\{ax\}$ with $A\sqsubseteq S$ and where $B$ consists of some number of copies of $by$. If $B\neq\emptyset$, then by the axiom (5) given in Theorem \ref{theorem: valuated multicycles} there is some $c$ such that $A \sqcup \{ax, cy\}\in \mathcal{T}$ and such that the maximum among $c, b, \ldots, b$ (where $b$ occurs $|B|$ times) occurs at least twice. We then obtain $c\leq b$.  Furthermore, since $A\sqsubseteq S$, we obtain $ax\in\mathrm{cl}(A\cup \{cy\}) \subseteq \mathrm{cl}(S\cup\{cy\})$ and $cy\in\mathrm{cl}(S \cup \{ax\})$.  On the other hand, if $B$ is empty, we have $ax\in\mathrm{cl}(A) \subseteq \mathrm{cl}(S \cup \{\mathbf{0}\})$ and $\mathbf{0}\in\mathrm{cl}(S\cup\{ax\})$ (since $\{\mathbf{0}\}\in\mathcal{T}$) so $c = \mathbf{0}$ works.

(5) Now suppose $a > b$ and $ax\in\mathrm{cl}(S\cup\{bx\})$.  Then there is some $T\in\mathcal{T}$ such that $ax\in T$ and $T\backslash \{ax\}\sqsubseteq S\cup\{bx\}$. Write $T = \{ax\} \sqcup A \sqcup B$ with $A\sqsubseteq S$ and $B$ consisting of copies of $bx$. The unique $c$ such that the maximum among $c, a, b, \ldots, b$ occurs twice is $c = a$.  Hence $A \sqcup \{ax\}\in\mathcal{T}$.  Since $A\sqsubseteq S$, we obtain $ax\in\mathrm{cl}(S)$ as desired. 

This shows that the closure operator \eqref{eq: clos} defines a valuated matroid $M$. Therefore, we only have to show that $\mathcal{T}$ is the set of multicycles of this valuated matroid.  If $T\in \mathcal{T}$, then it is clear that any $v\in T$ we have $v \in\mathrm{cl}(T\backslash\{v\})$.  Thus $T$ is a multicycle on $M$.  

Before moving to the final step of the proof, it will be helpful to introduce some terminology.  We may write any multisubset of $\hat{M}$ in the form
\begin{equation}\label{eq: decom}
T = \{\mathbf{0}, \ldots, \mathbf{0}\} \sqcup \{ c_{ij} x_i \mid i\leq m \textrm{ and } j\leq k_i\}
\end{equation}
with the $x_i$ distinct. Note that with the distinct elements $x_1, \ldots, x_n$ of $E$ that have at least one nonzero multiple in $T$, let $k_i$ be the number of nonzero multiples of $x_i$ that appear in $T$ counted with multiplicity.  Then we get the decomposition \eqref{eq: decom}. In this case, we refer to the set $\{x_1, \ldots, x_m\}\subseteq E$ as the \emph{projection} of $T$.  In other words, the projection is obtained by deleting all copies (if any) of $\mathbf{0}$ and taking the image under $\mathbb{T}^\times \times E\rightarrow E$. 

It remains to show that if $T$ is a multicycle of $M$ then $T\in\mathcal{T}$. We may assume that $T$ is a counterexample which minimizes the size of the projection of $T$, and has minimal size among all such minimal counterexamples. If $\mathbf{0}\in T$, then $T \backslash\{\mathbf{0}\}$ is a multicycle, and hence by minimality $T\backslash\{\mathbf{0}\}\in \mathcal{T}$.  Then $T = (T\backslash\{\mathbf{0}\})\sqcup\{\mathbf{0}\}\in\mathcal{T}$ as desired.  Thus we may suppose $\mathbf{0}\not\in T$.  We also have $T\neq \emptyset$ since otherwise $T\in\mathcal{T}$. 

Suppose that $T$ contains at least two multiples of some $x\in E$, i.e. $\{ax, bx\}\leq T$.  Then there is some $c$ such the maximum among $a, b, c$ occurs at least twice and $T \backslash\{ax, bx\}\sqcup \{cx\}$ is a multicycle of $M$ by Lemma \ref{lemma: replace}.  By minimality of $T$, we obtain that $T\backslash\{ax, bx\} \sqcup\{cx\}\in \mathcal{T}$. Since $\mathcal{T}$ satisfies the multicycle axioms, we then obtain that $T\in\mathcal{T}$.  Thus we may suppose that $\{ax, bx\}\not\leq T$ for any $a, b\in\mathbb{T}$ and $x\in E$.  

Since $\mathbf{0}\not\in T$ and $\{ax, bx\}\not\leq T$ for any $a,b$ and any $x$, we obtain that
\[
T = \{\psi(x)x\mid \psi(x)\neq 0\}
\]
for some function $\psi: E\rightarrow \mathbb{T}$.  Let $P =\{x\in E\mid \psi(x)\neq 0\}$.  It suffices to show that $\psi$ is a quasivector.  To do this, it suffices to write $\psi$ as a join of quasivectors, so it suffices to find for each $x\in P$ a quasivector $\phi_x: E\rightarrow \mathbb{T}$ such that $\phi_x(x)=\psi(x)$ and $\phi_x\leq \psi$.

Let $x\in P$ so $\psi(x)x\in T$ with $\psi(x)\neq 0$.  Since $T$ is a multicycle of $M$,
\[
\psi(x)x\in \mathrm{cl}(T\backslash\{\psi(x)x\}).
\]
In other words, there is some $T'\in\mathcal{T}$ with $\psi(x)x\in T'$ and $T'\backslash\{\psi(x)x\}\sqsubseteq T\backslash\{\psi(x)x\}$.  In particular, $\psi(x)x$ is the only multiple of $x$ belonging to $T'$.  Then the hypotheses of Lemma \ref{lemma: downcl} apply (with $T'$ in place of $T$), and so we obtain some $T''\in\mathcal{T}$ such that the following hold:
\begin{itemize}
    \item[(a)] 
    $T''\sqsubseteq \supp(T')_\downarrow\subseteq \supp(T)_\downarrow$.
    \item[(b)] 
    $\psi(x)x\in T''$.
    \item[(c)] 
    For any $a, b\in \mathbb{T}$ and $y\in E$, $\{ay, by\}\not\in T''$.
    \item[(d)] 
    $\mathbf{0}\not\in T''$.
\end{itemize}
The last two properties (c) and (d) imply that there is some $\phi_x: E\rightarrow\mathbb{T}$ such that
\[
T'' = \{\phi_x(y)y\mid y\in E\textrm{ and }\phi_x(y)\neq 0\}.
\]
In particular, $\phi_x$ is a quasivector.  The second property (b) implies $\phi_x(x) = \psi(x)$.  For any $y\in E$, we either have $\phi_x(y) = 0\leq \psi(y)$ or $\phi_x(y)y\in T''\sqsubseteq T_\downarrow$.  In the latter case, there is some $b\geq \phi_x(y)$ with $by\in T$; we necessarily have $b = \psi(y)$ so $\phi_x(y)\leq \psi(y)$.  Since $\phi_x\leq \psi$, we have constructed a quasivector with the desired properties, completing the proof.

\end{proof}

\begin{mydef}
Let $M_1, M_2$ be valuated matroids.  We say a function $f: \hat{M_1}\rightarrow \hat{M_2}$ is \emph{homogeneous} if $f(av) = af(v)$ for all $(a, v)\in\mathbb{T}\times M_1$.
\end{mydef}

One may apply a similar argument in the proof of Proposition \ref{proposition: strong maps via multicycles} to conclude the following. 

\begin{pro}
Let $M_1, M_2$ be valuated matroids.  Let $f: \hat{M_1}\rightarrow\hat{M_2}$ be a homogeneous function.  Then $f^{-1}(F)$ is a flat for all flats $F$ if and only if for every multicycle $T\subseteq\hat{M_1}$, the multiset image $f(T)$ is a multicycle.
\end{pro}

Because of the above result, it makes no difference whether we define strong maps in terms of multicycles or flats.  Observe that if $M_1$ and $M_2$ are valuated matroids with underlying sets $E_1$ and $E_2$ than any $f: E_1 \rightarrow E_2$ induces a homogeneous map $\hat{f}:\hat{M}_1\rightarrow\hat{M}_2$ in the obvious way.
\begin{mydef}Let $M_1, M_2$ be valuated matroids with underlying sets $E_1, E_2$.  Let $f: E_1\rightarrow E_2$.  We say $f$ is a \emph{strong map} if the associated map $\hat{f}:\hat{M}_1\rightarrow\hat{M}_2$ has the property that $f(T)$ is a multicycle whenever $T\sqsubseteq \hat{M}_1$ is a multicycle.
\end{mydef}

We finish this section with a few results relating multicycles to circuits and vectors.  As with circuits, instead of viewing a vector as a map $\psi: E \rightarrow \mathbb{T}$, we can view a vector as the \emph{vector set}
\begin{equation}
    \{ \psi(x)x\mid x\in E, \psi(x)\neq -\infty\}
\end{equation}

\begin{lem}\label{lemma: valuated multicycles are built from circuits}
Let $M$ be a valuated matroid and $T\sqsubseteq\hat{M}$ be a finite multisubset.  $T$ is a multicycle if and only if for every $z\in T$ with the property $z\not\in \supp(T\backslash\{z\})_\downarrow$ there is a circuit set $C$ such that $z\in C$ and $C\backslash\{z\}\subseteq \supp(T)_\downarrow$.
\end{lem}
\begin{proof}
Suppose $T$ is a multicycle, $z\in T$ and $z\not\in \supp(T\backslash\{z\})_\downarrow$.  We have $z\in \mathrm{cl}(T\backslash\{z\})$, so by \cite[Lemma 3.10]{jun2026closure}, there exists a circuit set with $z\in C$ and $C\backslash\{z\}\subseteq \supp(T\backslash\{z\})_\downarrow \subseteq \supp(T)_\downarrow$.

    Conversely, suppose that for every $z\in T$ with the property $z\not\in \supp(T\backslash\{z\})_\downarrow$ there is a circuit set $C$ such that $z\in C$ and $C\backslash\{z\}\subseteq \supp(T)_\downarrow$.  Let $z\in T$ be arbitrary.  We must show $z\in\mathrm{cl}(T\backslash \{z\})$.  The case that $z\in (T\backslash\{z\})_\downarrow \subseteq \mathrm{cl}(T\backslash\{z\})$ is trivial, so suppose otherwise.  Then there is a circuit set $C$ such that $z\in C$ and $C\backslash\{z\}\subseteq \supp(T)_\downarrow$.  Since $C$ is a circuit containing $z$, no multiple of $z$ belongs to $C\backslash\{z\}$.  Hence $C\backslash\{z\}\subseteq \supp(T\backslash\{z\})_\downarrow$.  By \cite[Lemma 3.10]{jun2026closure} again, $z\in\mathrm{cl}(T\backslash \{z\})$ as desired.
\end{proof}

\begin{lem}\label{lemma: maximum of elements of multicycle}
    Let $M$ be a valuated matroid and $T\subseteq \hat{M}$ be a finite subset (i.e. $T$ has no repeated elements).  For $x\in E$, let $\psi(x) = \max\{a\in\mathbb{T}\mid ax\in T\}$.  Then $T$ is a multicycle if and only if $\{ \psi(x)x\mid x\in E, \psi(x)\neq -\infty\}$ is a multicycle.
\end{lem}
\begin{proof}
    For a multiset $T$, let
 \[
 W(T) = \{ \psi(x)x\mid x\in E, \psi(x)\neq -\infty\},
 \]   
where 
\[
\psi(x) = \max(\{a\in\mathbb{T}\mid ax\in T\}.
\]
Note that $|T| \geq |W(T)|$.  We will show by induction on $|T| - |W(T)|$ that $T$ is a multicycle if and only if $W(T)$ is a multicycle.  In the base case $T = W(T)$, so suppose the result holds for smaller values of $|T| - |W(T)|$.

If $\mathbf{0}\in T$ then $T$ is a multicycle if and only if $T\backslash\{\mathbf{0}\}$ is.  By the inductive hypothesis and the fact $W(T) = W(T\backslash\{\mathbf{0}\})$, this is equivalent to $W(T)$ being a multicycle.  Hence we may suppose $\mathbf{0}\not\in T$.

Suppose $a_1, \ldots, a_n\in \mathbb{T}$ with $n\geq 2$ and suppose $T = U\sqcup\{a_1x, \ldots, a_nx\}$.  Because $T$ is a set, $a_1, \ldots, a_n$ are all distinct, and hence the only $b$ such that the maximum among $a_1, \ldots, a_n, b$ occurs twice is $b = \max_i a_i$.  Hence $T = U\sqcup\{a_1x, \ldots, a_nx\}$ is a multicycle if and only if $U \sqcup \{(\max_i a_i)x\}$ is.  Since $W(T) = W(U \sqcup \{(\max_i a_i)x\})$, this is equivalent by the inductive hypothesis to $W(T)$ being a multicycle.
\end{proof}

The previous lemma reduces the study of multicycles without repeated elements to those of a specific form, namely those that satisfy the properties listed in the following proposition.  It turns out these are essentially the vectors of the matroid.

\begin{pro}\label{proposition: vector sets and multicycles}
Let $M$ be a valuated matroid.  Let $T\sqsubseteq\hat{M}$.  $T$ is a vector set if and only if the following hold
\begin{enumerate}
    \item 
$T$ is a multicycle.
    \item
$\mathbf{0}\not\in T$.
    \item
For any $x\in E$ and $a,b\in \mathbb{T}$, $\{ax, bx\}\not\leq T$.  In particular, the $a=b$ case says $T$ is a set.
\end{enumerate}
\end{pro}
\begin{proof}
Suppose $T = T_\psi$ is a vector set corresponding to $\psi: E\rightarrow \mathbb{T}$.  (2) and (3) are obvious, so we must prove $T$ is a multicycle.  There are valuated circuits $\phi_1, \ldots, \phi_k$ such that $\psi = \phi_1 \vee \ldots \vee \phi_k$ (see, \cite[page 201]{murota2001circuit}).  
Let $C_1, \ldots, C_k$ be the corresponding circuit sets.  For any $z = \psi(x)x\in T_\psi$, there is some $i$ with $z = \phi_i(x) x \in C_i$, and moreover $\phi_i\leq \psi$ so $C_i\subseteq \supp(T)_\downarrow$.  Thus $T$ is a multicycle by Lemma \ref{lemma: valuated multicycles are built from circuits}.

Conversely, suppose the stated properties hold.  For each $z\in T$, properties (2) and (3) ensure that $z\not\in \supp(T\backslash\{z\})_\downarrow$.  Hence by property (1) and Lemma \ref{lemma: valuated multicycles are built from circuits}, there is some circuit set $C_z$ such that $z\in C_z$ and $C_z\backslash \{z\} \subseteq \supp(T)_\downarrow$.  Let $\phi_z: E\rightarrow\mathbb{T}$ be the corresponding valuated circuit.  Define $\psi: E\rightarrow\mathbb{T}$ as $\psi = \bigvee_{z\in T} \phi_z$ and 
\[
T_\psi = \{\psi(x)x\mid x\in E, \psi(x)\neq -\infty\}.
\]
It suffices to show $T = T_\psi$. 

First, we claim $T\subseteq \supp(T_{\psi})_{\downarrow}$ and $T_\psi \subseteq \supp(T)_\downarrow$. In fact, suppose $cx\in T_{\psi}$ with $(c,x)\in \mathbb{T}\times E$.  Then $\psi(x) = c$, so for all $z\in T$ we have $\phi_z(x) \leq c$ and there is some $z$ such that equality is attained.  Since $\phi_z(x) \leq c$ for all $cx\in T_{\psi}$, we obtain $C_z\subseteq \supp(T_{\psi})_{\downarrow}$ for all $z\in T$.  In particular, $z\in \supp(T_{\psi})_{\downarrow}$ for $z\in T$, i.e. $T\subseteq \supp(T_{\psi})_{\downarrow}$.  On the other hand, for each $cx\in T_\psi$, there is some $z$ with $\phi_z(x) = c$ and hence $cx\in C_z \subseteq \supp(T)_\downarrow$.  Thus $T_\psi \subseteq \supp(T)_\downarrow$.  

Suppose $ax\in T\subseteq \supp(T_{\psi})_{\downarrow}$.  There is $b \geq a$ such that $bx\in T_\psi \subseteq \supp(T)_\downarrow$ so there is $c\geq b$ such that $cx \in T$.  By property (3), $a = b = c$ and hence $ax\in T_\psi$.  $T_\psi\subseteq T$ follows similarly since $T_\psi$ also satisfies property (3).

\end{proof}

\section{Multicycles and Modules over fusion idylls} \label{sectuon: module section}

In this section, we attempt to unify our results on matroids, oriented matroids, and valuated matroids in a module-theoretic way by using \emph{fusion idylls}. We will simply denote an idyll $(K,N_K)$ by $K$ understanding that $N_K$ means the null ideal of $K$.

\begin{mydef}\label{definition: fusion idyll}
An idyll $K$ is said to be a \emph{fusion idyll} if it satisfies the following \emph{fusion axiom}: for any $c,a_1,\dots,a_n,b_1,\dots, b_m$, 
\begin{equation}\label{eq: fusion rule}
\text{if } (\sum_i a_i) +(-c) \in N_K \text{ and } c +(\sum_j b_j) \in N_K, \text{ then } \sum_i a_i +\sum_j b_j \in N_K. 
\end{equation}
\end{mydef}

For any fusion idyll $K$, we will see how to associate a $K$-module to any simple matroid over $K$.

\begin{mydef}\label{definition: hatM}Let $M$ be a matroid over a fusion ideal $K$, and let $E$ be the underlying set $M$.  We will use $\hat{M}$ to denote the smash product $(K \times E) / (\{0\} \times E)$. 
\end{mydef}

In the cases of ordinary matroids, oriented matroids and valuated matroids, we can describe the $\hat{M}$-multicycles as follows.

\begin{pro}\label{proposition: characterization of matroids over KST}Let $K = \mathbb{K}$ (resp. $K = \mathbb{S}$ or $K = \mathbb{T}$).  Let $M$ be a matroid over $K$.  Let $\mathcal{T}$ be the set of $\hat{M}$-multicycles.  Then $\mathcal{T}$ satisfies the following.
\begin{enumerate}
    \item 
    $\emptyset\in \mathcal{T}$.
    \item 
    Let $T\in \mathcal{T}$ and $a\in K$.  Then $aT\in \mathcal{T}$.
    \item 
    Let $a_1, \ldots, a_n \in K$, $x\in \hat{M}$ and $T\sqsubseteq\hat{M}$.  Then $T\sqcup\{a_1x, \ldots, a_nx\}\in \mathcal{T}$ if and only if there is some $b \in K$ such that  $a_1 + \ldots + a_n +(-b) \in N_K$ 
    such that $T\sqcup \{bx\}\in\mathcal{T}$.
    \item 
    Let $T_1, T_2\in \mathcal{T}$ and $x\in \mathrm{supp}(T_1) \cap -\mathrm{supp}(T_2)$.  Then $(T_1\backslash\{x\}) \sqcup (T_2 \backslash \{-x\})\in \mathcal{T}$.
    \item 
    For any $T_1, T_2 \in \mathcal{T}$ and any multiset $S$ such that $S\leq T_1$ and $S\leq T_2$, we have $T_1 \sqcup T_2 \backslash S \in \mathcal{T}$.
\end{enumerate}
Conversely any collection of finite multisubsets of $\hat{M}$ satisfying the above is the set of $\hat{M}$-multicycles for a unique matroid $M$ over $K$.
\end{pro}
\begin{proof}
For $K=\mathbb{K}$ (matroid case), this is Proposition \ref{pro: krasner}. For $K=\mathbb{S}$ (oriented matroid case), this is Proposition \ref{pro: sign}. For $K=\mathbb{T}$ (valuated matroid case), this is Theorem \ref{theorem: valuated multicycles}. 
    
\end{proof}

While our construction of modules associated to matroids can be applied to non-simple matroids, it will give rise to a different structure we call a premodule, which we now define.

\begin{mydef}\label{definition: module over idyll}
Let $K$ be a fusion idyll with null ideal $N_K$.  A $K$-premodule is a pair $(\mathcal{M}, \mathcal{T})$ where $\mathcal{M}$ is a set with a multiplicative monoid action 
of $K$ and $\mathcal{T}$ is a set of finite multisubsets of $\mathcal{M}$ such that the following hold.
\begin{enumerate}
\item 
$\emptyset\in \mathcal{T}$.
\item 
$T\in \mathcal{T}$ if and only if $T \sqcup \{0\}\in \mathcal{T}$.
\item 
If $a_1 + \ldots + a_n\in N_K$ then $\{a_1x, \ldots, a_nx\}\in \mathcal{T}$ for any $x \in \mathcal{M}$.
\item 
If $T\in \mathcal{T}$ and $a\in K$ then $aT\in \mathcal{T}$.
\item 
Let $T_1, T_2\in \mathcal{T}$ and $x\in T_1\cap -T_2$.  Then $(T_1 \backslash\{x\}) \sqcup (T_2 \backslash \{-x\})\in \mathcal{T}$, where $-x$ denotes the product $(-1)x$.
\end{enumerate}
A $K$-module is a premodule $(\mathcal{M}, \mathcal{T})$ such that for $x\in \mathcal{M}$ there is a \emph{unique} $y$ such that $\{x, y\}\in \mathcal{T}$.\footnote{Such a $y$ exists in any premodule, since $(-1)x$ works.  But in modules we insist on \emph{uniqueness}.} 
\end{mydef}

The following proposition characterizes premodules
.
\begin{pro}
Let $(\M, \mathcal{T})$ be a premodule.  For $x, y\in \M$, we write $x\sim y$ to mean $\{x, -y\}\in\mathcal{T}$.  Then the following hold.
\begin{enumerate}
\item 
$x\sim y$ if and only if for any $\{y, w_1, \ldots, w_n\}\in \mathcal{T}$ we have $\{x, w_1, \ldots, w_n\}\in \mathcal{T}$.
\item 
$\sim$ is an equivalence relation.
\item 
There is a $K$-module structure on $\M /{\sim}$ given by the family of multisets of the form $\{\bar{x}_1, \ldots, \bar{x}_n\}$ for some $\{x_1, \ldots, x_n\}\in \mathcal{T}$.
\item 
There is a one-to-one correspondence between $K$-premodule structures on a set $\M$ and pairs consisting of an equivalence relation $\sim$ and a $K$-module structure on $\M/{\sim}$.
\end{enumerate}
\end{pro}
\begin{proof}
(1) Suppose for any $\{y, w_1, \ldots, w_n\}\in \mathcal{T}$ we have $\{x, w_1, \ldots, w_n\}\in\mathcal{T}$.  Applying this to $\{y, -y\} \in \mathcal{T}$ (by Definition \ref{definition: module over idyll}~(3)) gives $x\sim y$.  Conversely, if $x\sim y$ then $\{x, -y\}\in \mathcal{T}$.  Then, (1) follows from Definition \ref{definition: module over idyll}~(5).

(2) Reflexivity of $\sim$ follows from Definition \ref{definition: module over idyll}~(3) and $1 + (-1)\in N_K$.  Symmetry follows from Definition \ref{definition: module over idyll}~(4) with $a = -1$.  For transitivity, suppose $x\sim y\sim z$.  Then $\{y, -z\}\in \mathcal{T}$ so by part (1) we see $\{x, -z\}\in \mathcal{T}$.  Hence (2) holds.

(3) Let $\mathcal{T}'$ be the family of multisubsets of $\M/{\sim}$ of the form $\{\bar{x}_1, \ldots, \bar{x}_n\}$ for some $\{x_1, \ldots, x_n\}\in \mathcal{T}$.  Axioms (1)-(4) for $(\M/{\sim}, \mathcal{T'})$ are obvious.  For axiom (5), let $\bar{T_1}, \bar{T_2}\in \mathcal{T}'$ and $\bar{x}\in \bar{T_1}\cap -\bar{T_2}$.  Pick lifts $x\in \M$ and $T_1, T_2\in \mathcal{T}$.  There exists some $y\in T_1$ with $\bar{y} = \bar{x}$, i.e. $y\sim x$.  By (1), we may replace $T_1$ with $T_1 \backslash\{y\}\sqcup\{x\}$, so we may assume $x\in T_1$.  Similarly, we may assume $-x\in T_2$.  Then $(T_1 \backslash\{x\})\sqcup(T_2\backslash\{-x\})\in \mathcal{T}$ so $(\bar{T_1} \backslash\{\bar{x}\})\sqcup(\bar{T_2}\backslash\{-\bar{x}\})\in \mathcal{T}$.  Hence $(\M/{\sim}, \mathcal{T'})$ is a premodule.  Let $\bar{x}\in \M/{\sim}$.  If $\bar{y}$ is such that $\{\bar{x}, \bar{y}\}\in \mathcal{T'}$ then there exist $x,y\in \M$ lying over $\bar{x}, \bar{y}$ such that $\{x, y\}\in \mathcal{T}$.  Hence $y\sim (-x)$ so $\bar{y} = \overline{-x}$.  This establishes uniqueness of inverses and hence (3) holds.

(4) We have a map from the collection of $K$-premodule structures on a set $\M$ to the collection of pairs consisting of an equivalence relation $\sim$ and a $K$-module structure on $\M/{\sim}$.  For injectivity, let $(\M, \mathcal{T}_1)$ and $(\M, \mathcal{T}_2)$ be two $K$-premodules inducing the same relation $\sim$ and the same $K$-module structure $\mathcal{T}'$ on $\M/{\sim}$.  Suppose $\{x_1, \ldots, x_n\}\in \mathcal{T}_1$.  Then $\{\bar{x}_1, \ldots, \bar{x}_n\}\in \mathcal{T}'$.  Hence there exist $\{y_1, \ldots, y_n\}\in \mathcal{T}_2$ such that $\bar{x_i} = \bar{y_i}$.  By (1), we may replace each $y_i$ with $x_i$ to get $\{x_1, \ldots, x_n\}\in \mathcal{T}_2$.  Hence $\mathcal{T}_1 \subseteq \mathcal{T}_2$ and the reverse inclusion follows by symmetry.

    For surjectivity, fix an equivalence relation $\sim$ and a $K$-module structure $\mathcal{T}'$ on $\M/{\sim}$.  Define $\mathcal{T}$ by declaring that $\{x_1, \ldots, x_n\}\in \mathcal{T}$ if $\{\bar{x}_1, \ldots, \bar{x}_n\}\in \mathcal{T}'$.  All of the premodule axioms are straightforward.  To show $\sim$ is the equivalence relation associated to $(\M, \mathcal{T})$, we must show $\{x, -y\}\in \mathcal{T}$ if and only if $x\sim y$.  But this follows from $\overline{-x}$ being the unique additive inverse to $\bar{x}$.  Finally, it is clear that $(\M/{\sim}, \mathcal{T}')$ is the induced module structure as in (3).  This establishes (4).
\end{proof}

\begin{mythm}\label{theorem: Multicycles give modules over idylls}
Let $K$ be one of $\mathbb{K}$, $\mathbb{S}$, or $\mathbb{T}$.  Let $M$ be a matroid over $K$, and $\mathcal{T}$ be the set of $\hat{M}$-multicycles.  Then
\begin{enumerate}
    \item 
$(\hat{M}, \mathcal{T})$ is a $K$-premodule.
    \item 
Let $a_1, \ldots, a_n\in K$, $x\in \hat{M}$ and $T\sqsubseteq \hat{M}$. Then, $T \sqcup \{a_1x, \ldots, a_nx\}\in \mathcal{T}$ if and only if 
\[
\exists~b\in K \textrm{ such that } (\sum_{i=1}^na_i) + (-b)\in N_K \textrm{ and } T\sqcup\{bx\}\in \mathcal{T}.
\]
\item 
For any $T_1, T_2 \in \mathcal{T}$ and any multiset $S$ such that $S\leq T_1$ and $S\leq T_2$, we have $T_1 \sqcup T_2 \backslash S \in \mathcal{T}$.
\end{enumerate}
Conversely any collection of finite multisubsets of $\hat{M}$ satisfying the above is the set of $\hat{M}$-multicycles for a unique matroid over $K$.  Furthermore, $M$ is simple if and only if $(\hat{M}, \mathcal{T})$ is a $K$-module.
\end{mythm}
\begin{proof}
After unpacking the definition of premodule, we see that the conditions of Proposition \ref{proposition: characterization of matroids over KST} are a subset of conditions (1)-(3).  Thus it suffices to assume $M$ is a matroid over $K$, $\mathcal{T}$ is the set of $\hat{M}$-multicycles and to show that $(\hat{M}, \mathcal{T})$ is a $K$-premodule and is a $K$-module if and only if $M$ is simple.  We know the conditions listed in Proposition \ref{proposition: characterization of matroids over KST} hold

Conditions (1), (4), and (5) of Definition \ref{definition: module over idyll} are part of the conditions of Proposition \ref{proposition: characterization of matroids over KST}, so they hold.  For Definition \ref{definition: module over idyll}~(2), we apply Proposition \ref{proposition: characterization of matroids over KST}~(3) with $n = 0$.  For Definition \ref{definition: module over idyll}~(3), suppose $a_1 + \ldots + a_n\in N_K$.  Then $a_1 + \ldots + a_n + 0\in N_K$, and hence by Proposition \ref{proposition: characterization of matroids over KST}~(3), we have $\{a_1x, \ldots, a_nx\}\in\mathcal{T}$.  Hence $(\hat{M}, \mathcal{T})$ is a $K$-premodule.

Let $x, y\in \hat{M}$.  In each of the cases ($K = \mathbb{K}, \mathbb{S}, \mathbb{T}$), unpacking the definition of multicycle shows $\{x, -y\}\in \mathcal{T}$ is equivalent to $x\in \mathrm{cl}(\{y\})$ and $y\in \mathrm{cl}(\{x\})$ or equivalently $\mathrm{cl}(\{x\}) = \mathrm{cl}(\{y\})$.  Thus $(\hat{M}, \mathcal{T})$ is a $K$-module if and only if $\mathrm{cl}(\{x\}) \neq \mathrm{cl}(\{y\})$ for $x\neq y$.  We have to show in each case that this latter condition is equivalent to simplicity.  The ordinary matroid case is well-known.

For the valuated matroid case, by the description of the closure operator in \cite[Lemmna 3.10]{jun2026closure}, we have that $x\in \mathrm{cl}(\{y\})$ implies $x\leq y$ or there is a circuit set $C_x$ with $x\in C_x\subseteq\{x, y\}$ (and similarly with $x, y$ swapped).  Thus either $x\leq y\leq x$ (contradicting $x\neq y$) or there exist a circuit set $C_x$ or $C_y$ with $x\in C_x\subseteq\{x, y\}$ or $y\in C_y\subseteq\{x, y\}$.  The latter can hold if and only if either $x$ or $y$ is a loop or $\{x, y\}$ is a circuit.  There exist $x,y $ satisfying these conditions if and only if $M$ is not simple.

For the oriented matroid case, $x\in \mathrm{cl}(\{y\})$ implies there is a circuit $C_x$ (as in Definition \ref{def: main oriented def}) with $x\in C_x\subseteq\{x, -y\}$ so either $\{x\}$ is a  circuit (and hence $x$ is a loop) or $\{x, -y\}$ is a circuit.  In the latter case, either $x = y$ or $\{x, -y\}$ is a signed circuit contradicting simplicity.
\end{proof}

Let $M$ be a matroid over an idyll $K$. A vector of $M$ is a function $\psi:E \to K$ which is orthogonal to any cocircuit $\phi:E \to K$ in the sense that 
\[
\sum_{x \in E}\psi(x)\phi(x) \in N_K.
\]
We refer the reader to \cite[Section 1]{jarra2024quiver} for details.

As we considered circuit sets instead of circuits for valuated matroids (Definition \ref{definition: circuit sets}), we will consider vector sets rather than vectors for expositional convenience.

\begin{mydef}\label{definition: vector set}
    Let $M$ be a matroid over a fusion idyll $K$.  A \emph{vector set} is a subset of $\hat{M}$ of the form $\{ \psi(x)x\mid x\in E, \psi(x)\neq 0\}$ where $\psi$ is a vector. 
\end{mydef}

\begin{mythm}\label{theorem: strict covector characterization of multicycles}
Let $K$ be one of $\mathbb{K}, \mathbb{S}$, or $\mathbb{T}$.  Let $M$ be a matroid over $K$.  Then the set of $\hat{M}$-multicycles is the minimal family $\mathcal{T}$ of finite multisubsets of $\hat{M}$ such that $\mathcal{T}$ contains all vector sets and such that $(\hat{M}, \mathcal{T})$ is a $K$-premodule.  If $M$ is simple, the same property holds with $K$-premodule replaced by $K$-module.
\end{mythm}
\begin{proof}
Let $\mathcal{T}$ be the set of $\hat{M}$-multicycles.  We already know that $(\hat{M}, \mathcal{T})$ is a $K$-premodule by Theorem \ref{theorem: Multicycles give modules over idylls}.  Note also that in the case $M$ is simple, Theorem \ref{theorem: Multicycles give modules over idylls} tells us $(\hat{M}, \mathcal{T})$ is in fact a $K$-module, so the last claim follows from the others.  $\mathcal{T}$ contains all vector sets by Corollary \ref{corollary: union circuits} (matroid case), Corollary \ref{corollary: oriented vectors are multicycles} (oriented matroid case), or Proposition \ref{proposition: vector sets and multicycles} (valuated matroid case).

Let $\mathcal{U}$ be a collection of multisubsets of $\hat{M}$ such that $\mathcal{U}$ contains all vector sets and $(\hat{M}, \mathcal{U})$ is a $K$-premodule.  We must show that $\mathcal{T}\subseteq \mathcal{U}$.

\textbf{Case (1) $K=\mathbb{K}$:}  We claim that $\mathcal{U}$ is closed under repetition of existing elements and insertion of duplicate elements, i.e. if $\{x_1, \ldots, x_n\}\in \mathcal{U}$ (where the $x_i$ may not be distinct) then $\{x_1, \ldots, x_n, x_n\}\in \mathcal{U}$ and for any $y\in \hat{M}$, $\{x_1, \ldots, x_n, y, y\}\in \mathcal{U}$.  In fact, since $(\hat{M}, \mathcal{U})$ is a $\mathbb{K}$-module, $\{y, y\}\in \mathcal{U}$ for any $y$.  Furthermore $U\in \mathcal{U}$ if and only if $U \sqcup \{0\} \in \mathcal{U}$.  Using these last two properties, if $U\in \mathcal{U}$ then $U\sqcup \{0\}, \{0, y, y\}\in \mathcal{U}$. Hence, by the fusion axiom (Definition \ref{definition: module over idyll}~(5)), we have  $U \sqcup \{y, y\}\in \mathcal{U}$.  Similarly if $U = \{x_1, \ldots, x_n\}\in \mathcal{U}$ then applying the fusion axiom with $\{x_n, x_n\}$ yields $\{x_1, \ldots, x_n, x_n\}\in \mathcal{U}$.

Let $T\in \mathcal{T}$ and suppose for the moment that $0\not\in T$ (so $T$ is a multicycle of $M$ rather than $\hat{M} = M \cup \{0\}$).  By Lemma \ref{lemma: circuit union lemma} there is a vector set $U$ such that $U\subseteq \mathrm{supp}(T)$ and every element of $T$ that occurs only once belongs to $U$.  Since $\mathcal{U}$ contains all vector sets we see $U\in \mathcal{U}$.  Furthermore we may construct $T$ from $U$ by first adding two copies of any element of $T$ that is not in $U$ (since any such element occurs at least twice) and then increasing the multiplicities of elements.  Since the claim above states $\mathcal{U}$ is closed under such operations, $T\in \mathcal{U}$.  

For the general case, we proceed by induction on the multiplicity of $0$ in $T$.  $T\backslash\{0\}\in \mathcal{T}$ contains fewer copies of $0$ so by the inductive hypothesis $T\backslash\{0\}\in \mathcal{U}$ and hence $T\in \mathcal{U}$.

\textbf{Case (2) $K=\mathbb{S}$:}  Let $T\in \mathcal{T} \backslash \mathcal{U}$ be a counterexample of minimal size (with multiplicities).

If $0\in T$, then $T\backslash \{0\}\in \mathcal{T}$.  By minimality, $T\backslash \{0\}\in \mathcal{U}$ so $T\in \mathcal{U}$, which is a contradiction.

Next suppose $T$ contains a duplicate, i.e., $\mathrm{supp}(T) = \mathrm{supp}(T\backslash\{z\})$ for some $z \in T$.  Then $T\backslash \{z\}$ is a multicycle by Theorem \ref{theorem: Multicycles give modules over idylls}~(2), so belongs to $\mathcal{U}$ by minimality of $T$.  By distributivity and the fact $1 + 1 + (-1)\in N_{\mathbb{S}}$, we have that $\{z, z, -z\}\in \mathcal{U}$.  By the fusion axiom,
\begin{equation}
    T = ((T \backslash\{z\}) \backslash\{z\}) \sqcup (\{z, z, -z\} \backslash\{-z\}) \in \mathcal{U}
\end{equation}
so by contradiction, $T$ contains no duplicates.

Next suppose $\{x, -x\}\sqsubseteq T$ for some $x$.  Then at least one of $T\backslash\{x, -x\}, T\backslash\{x\}, T\backslash\{-x\}$ is a multicycle; call it $T'$.  By minimality of $T$, $T'\in \mathcal{U}$.  Suppose first that $T' = T \backslash\{x\}$.  Then since $\{x, x, -x\}\in \mathcal{U}$, $T = (T' \backslash \{-x\}) \sqcup (\{x, x, -x\} \backslash\{x\}) \in \mathcal{U}$, so this case leads to a contradiction.  The case $T' = T \backslash\{-x\}$ follows by symmetry.  Thus $T' = T \backslash \{x, -x\}$.  By the zero axiom, negation axiom, and fusion axiom we obtain the contradiction that
\begin{equation}
    T = (T' \sqcup \{0\} \backslash \{0\}) \sqcup (\{x, -x, 0\} \backslash \{0\}) \in \mathcal{U}.
\end{equation}
Hence, $T$ is a multicycle without repeated elements, i.e., a union of circuits by Corollary \ref{corollary: underlying set of oriented multicycle}. Moreover, since $T$ contains no subset of the form $\{x, -x\}$, this union is in fact a composition of circuits\footnote{The argument is that since $T$ does not contain anything of the form $\{x, x\}$ or $\{x, -x\}$, it has the form $\{\psi(x)x\mid \psi(x)\neq 0\}$ for some function $\psi:E\rightarrow\mathbb{S}$.  Since $T$ is a union of circuits, we can write $T = C \cup U$, where $U$ is a composition of circuits (by induction).  In terms of functions, let $\phi$ correspond to $C$ and $\eta$ correspond to $U$ (i.e. $C = \{\phi(x)x\mid \phi(x)\neq 0\}$).  A restatement of $T = C\cup U$ is that $\psi(x)\neq 0$ if and only if $\eta(x)\neq 0$ or $\phi(x)\neq 0$ and any of these that are non-zero are equal.  If $\eta(x) = \phi(x) = 0$, then $\psi(x) = 0 = 0\circ 0$.  If $\phi(x)\neq 0$ then $\psi(x) = \phi(x) = \phi(x)\circ\eta(x)$.  If $\phi(x) = 0$ and $\eta(x)\neq 0$ then $\psi(x) = \eta(x) = 0\circ\eta(x)=\phi(x)\circ\eta(x)$.}, i.e., $T = \{\psi(x)x \mid \psi(x)\neq 0\}$ for some vector $\psi: E \rightarrow \mathbb{S}$.  Since $\mathcal{U}$ contains all vector sets, this gives a contradiction as well.

\textbf{Case (3) $K=\mathbb{T}$:}  Let $T\in \mathcal{T}$. We must show $T\in \mathcal{U}$.  We may suppose $T$ is a minimal counterexample. 
We first claim that $T$ has no repeated elements.  Suppose for the sake of contradiction that $\{ax, ax\}\leq T$.  Then there is some $b$ such that the maximum among $a, a, b$ occurs at least twice and $T \backslash\{ax, ax\} \sqcup \{bx\}\in \mathcal{T}$.  By minimality, we have
\[
T \backslash\{ax, ax\} \sqcup \{bx\}\in \mathcal{U}.
\]
Since $a + a + b\in N_{\mathbb{T}}$, we have $\{ax, ax, bx\}\in \mathcal{U}$. In particular, we have
\begin{equation}
    T = ((T \backslash\{ax, ax\} \sqcup \{bx\}) \backslash \{bx\}) \sqcup (\{ax, ax, bx\} \backslash\{bx\}) \in \mathcal{U}.
\end{equation}
This contradicts that $T$ is a counterexample.  Hence $T$ is a set (i.e., $T$ has no repeated elements) as claimed.

Define $\psi:E\rightarrow\mathbb{T}$ by $\psi(x) = \max\{a\in \mathbb{T}\mid ax\in T\}$ and
\[
T_\psi = \{\psi(x)x\mid \psi(x)\neq -\infty\}.
\]
Using that $T$ has no repeated elements and Lemma \ref{lemma: maximum of elements of multicycle}, we see $T_\psi$ is a multicycle.  By Proposition \ref{proposition: vector sets and multicycles}, $T_\psi$ is in fact a vector set so $T_\psi\in\mathcal{U}$.  It is easy to see that $T_\psi \subseteq T$.

Call a multiset $U$ admissible if $U\in \mathcal{U}$ and $T_\psi \leq U\leq T$.  $T_\psi$ is admissible, and no admissible multiset has larger cardinality than $T$.  Hence there is an admissible multiset $U_0$ of maximum cardinality. 

Suppose $z = ax\in T$ is nonzero and that it occurs fewer times in $U_0$ than in $T$. In other words, $U_0 \sqcup \{ax\}\leq T$.  Then $\psi(x)\geq a$.  Hence there is $b = \psi(x) \geq a$ such that $bx\in T_\psi \subseteq U_0$.  Since the maximum occurs twice among $a, b, b$, distributivity gives $\{ax, bx, bx\} \in \mathcal{U}$.  By the fusion property of $\mathcal{U}$, 
\begin{equation}
    U_0 \sqcup \{ax\} = (U_0 \backslash \{bx\}) \sqcup ( \{ax, bx, bx\} \backslash \{bx\}) \in \mathcal{U}.
\end{equation}
By construction, $T_\psi \leq U_0 \leq U_0 \sqcup\{ax\} \leq T$, so $U_0 \sqcup \{ax\}$ is an admissible multiset of larger cardinality which is a contradiction.  Hence any nonzero $z\in T$ occurs equally many times in $U_0$. On the other hand, if $U_0\sqcup\{0\}\leq T$, then $U_0\sqcup\{0\}$ is admissible, and this contradiction shows $0$ occurs equally many times in $T$ and $U_0$.  Hence $T = U_0\in \mathcal{U}$, which establishes the result.    

\end{proof}

The above theorem implies that there is no conflict of terminology in making the following definition.

\begin{mydef}\label{def: general multicycle}
Let $K$ be a fusion idyll and $M$ be a matroid over $K$.  Let $T\sqsubseteq \hat{M}$.  We say $T$ is a \emph{multicycle} (or more precisely an $\hat{M}$-multicycle) if $T\in \mathcal{T}$, where $\mathcal{T}$ is minimal such that $(\hat{M}, \mathcal{T})$ is a $K$-premodule and $\mathcal{T}$ contains all vector sets.
\end{mydef}

Note that $\mathcal{T}$ as in Definition \ref{def: general multicycle} exists and is unique; in fact it is the intersection of all $\mathcal{U}$ such that $(\hat{M}, \mathcal{U})$ is a $K$-premodule and $\mathcal{U}$ contains all vector sets.

As a further example, we characterize multicycles over a field.

\begin{lem}\label{lemma: multicycles over a field}
    Let $K$ be a field.  Let $M$ be a simple matroid over $K$, i.e. a collection $E$ of vectors in a $K$-vector space (which without loss of generality can be taken to be $K^n$).  Then, the following hold.
    \begin{enumerate}
        \item Let $\mathcal{T}$ be the set of multisubsets $\{a_1x_1, \ldots, a_nx_n\}\subseteq \hat{M}$ such that $\sum a_i x_i = 0$.  Then $(\hat{M}, \mathcal{T})$ is a $K$-module.
        \item The vectors of $M$ are the maps $\psi:E\rightarrow K$ such that $\sum_{x\in E} \psi(x) x = 0$.
    \end{enumerate}
\end{lem}
\begin{proof}
(1): This follows by straightforward verification of the conditions of Definition \ref{definition: module over idyll}.  Alternatively, since $M$ is simple, we have an embedding $\hat{M}\subseteq K^n$, and so (1) follows from the following two claims, each of is a straightforward verification.
\begin{itemize}
    \item Let $V$ be a vector space over $K$ and let $\mathcal{T}_V$ be the set of finite multisubsets $\{x_1, \ldots, x_n\}\subseteq V$ for which $\sum x_i = 0$.  Then $(V, \mathcal{T}_ V)$ is a $K$-module.
    \item Let $(Y, \mathcal{T}_Y)$ be a $K$-module and $X\subseteq Y$.  Let $\mathcal{T}_X = \{T\in \mathcal{T}_Y \mid T\sqsubseteq X\}$.  Then $(X, \mathcal{T}_X)$ is a $K$-module.
\end{itemize}
(2): Let $A$ be the $n\times |E|$ matrix whose columns are elements of $E$.  We must relate vectors of $M$ to elements $v\in K^{|E|}$ such that $Av = 0$.  Using $\ker A = (\mathop{im} A^T)^\perp$, this follows from \cite[Proposition 2.19]{anderson2019vectors}(2); note that in the cited proposition $V$ denotes the space $\mathop{im} A^T$.
\end{proof}

\begin{pro}\label{proposition: simple linear}
Let $K$ be a field.  Let $M$ be a simple matroid over $K$, i.e. a collection $E$ of vectors in a $K$-vector space $V$.  Then the $\hat{M}$-multicycles are finite multisubsets of the form $\{a_1x_1, \ldots, a_nx_n\}$ (with $a_i\in K$ and $x_i\in E$) such that $\sum a_i x_i  = 0$.
\end{pro}
\begin{proof}
Let $\mathcal{T}$ be the set of multisubsets $\{a_1x_1, \ldots, a_nx_n\}$ such that $\sum a_i x_i = 0$. By Lemma \ref{lemma: multicycles over a field}, we know $(\hat{M}, \mathcal{T})$ is a $K$-module because it is a submodule of $V$.

Let $\mathcal{U}$ be any family of finite multisubsets such that $(\hat{M}, \mathcal{U})$ is a $K$-premodule 
and such that $\mathcal{U}$ contains all vector sets.  We must show $\mathcal{T}\subseteq \mathcal{U}$ to apply for Theorem \ref{theorem: strict covector characterization of multicycles} to conclude the proof. Let $T\in \mathcal{T}$.  We suppose for now that $0\not \in T$.

Define
\[
\psi: E \rightarrow K, \quad \psi(x) := \sum_{\{a\mid ax\in T\}} a,
\]
where $a$ occurs multiple times in the sum if $ax$ occurs multiple times in $T$.  Now, we have
\begin{equation}
\sum_{x\in E} \psi(x) x = \sum_{x\in E} \left(\sum_{\{a\mid ax\in T\}} a \right)x = \sum_{ax\in T} ax = 0,
\end{equation}
where the sum is taken in $V$.  Hence $\psi$ is a vector.  Let $T_\psi$ be the corresponding vector set, so $T_\psi\in \mathcal{U}$.

Write $T = \{ a_{ij} x_i \mid i \leq n, j\leq m_i\}$ with the $x_i$ all distinct 
and the $a_{ij}$ nonzero.  For $k\leq n + 1$, define
\begin{equation}
    T_k =  \{a_{ij}x_i \mid i < k, j\leq m_i \} \sqcup \{\psi(x_i)x_i \mid k \leq i \leq n \}.
\end{equation}
We will show that $T_k\in \mathcal{U}$ for $k\leq n$.  For $k = 1$, $T_k = T_\psi\in \mathcal{U}$, so suppose it holds for $k$.  Since $\psi(x_k) = \sum_j a_{kj}$, distributivity gives $\{-\psi(x_k)x_k, a_{k1}x_k, \ldots, a_{k m_k}x_k\}\in \mathcal{U}$.  By the fusion axiom, 
\begin{equation}
    T_{k + 1} = (T_k \backslash \{\psi(x_k)x_k\}) \sqcup (\{-\psi(x_k)x_k, a_{k1}x_k, \ldots, a_{k m_k}x_k\} \backslash \{-\psi(x_k)x_k\}) \in \mathcal{U}.
\end{equation}
This establishes the claim in particular $T = T_{n + 1}\in \mathcal{U}$ as desired.

It remains to consider the case $0\in T$.  We proceed by induction on the multiplicity of $0$ inside $T$.  $T\backslash\{0\}\in \mathcal{T}$ so belongs to $\mathcal{U}$ by induction and hence $T\in \mathcal{U}$ as desired.
\end{proof}

An idyll $K$ is said to be \emph{perfect} if for any matroid $M$ over $K$, vectors are orthogonal to covectors. See \cite{jarra2024quiver}. For a matroid over a perfect fusion idyll (such as $\mathbb{K}$, $\mathbb{S}$, and $\mathbb{T}$), vectors can be characterized in terms of multicycles as follows.

\begin{pro}\label{proposition: vector sets in terms of multicycles}Let $K$ be a perfect fusion idyll and $M$ be a matroid over $K$ on a set $E$.  $V\sqsubseteq \hat{M}$ is a vector set if and only if all of the following hold.
\begin{enumerate}
    \item 
$V$ is an $\hat{M}$-multicycle.
    \item 
$V$ has no repeated elements; i.e. $V$ is a set.
    \item 
If $x\in \hat{M}$ and $a, b\in K$ are such that $ax, bx\in V$ then $a = b$.
\end{enumerate}
\end{pro}
\begin{proof}It is clear that if $V$ is a vector set, then the stated conditions hold (even without the perfect assumption).  So, suppose $V$ satisfies the stated conditions.

We claim that if $S\subseteq \hat{M}$ satisfies (2) and (3), then $S$ is a vector set if and only if for every covector $\psi: E\rightarrow K$, 
\begin{equation}\label{equation: orthogonality to covectors}
    \sum_{ax\in S; a\in K, x\in E} a\psi(x) \in N_K.
\end{equation}
That vector sets satisfy this is just the orthogonality of vectors and covectors, which follows directly from the perfect assumption.  So, suppose $S$ satisfies this property.  Condition (3) implies $0\not\in V$ (because $1 \cdot 0 = 0\cdot 0$).  Define
\[
\eta: E\rightarrow K,\quad \eta(x)=\begin{cases}
    a & \textrm{  if $ax \in S$}, \\
    0 & \textrm{  if no multiple of $x$ is in $S$.}
\end{cases}
\]
Then, we have
\[
\sum_{x\in E} \eta(x)\psi(x) \in N_K.
\]
Since the vectors form the orthogonal complement of the set of covectors, $\eta$ is a vector.  This implies $S$ is a vector set, establishing the claim.

By the claim, showing $V$ is a vector set reduces to showing \eqref{equation: orthogonality to covectors}.  Let $\mathcal{U}$ consist of all finite multisubsets of $\hat{M}$ which satisfy \eqref{equation: orthogonality to covectors}.  By the claim, $\mathcal{U}$ contains all vector sets.  If we can show $(\hat{M}, \mathcal{U})$ is a $K$-premodule then $\mathcal{U}$ will contain all multicycles, and in particular will contain $V$.  This will establish the result.

We now verify axioms (1)-(5) of Definition \ref{definition: module over idyll}.  (1) is just $0\in N_K$, while (2) says that $N_K$ is closed under adding or removing zero terms.  For (3), by the distributive law for idylls: if $a_1 + \ldots + a_n\in N_K$ then $a_1\psi(x) + \ldots + a_n\psi(x)\in N_K$.  For (4), again by the distributivity: If $c_1\psi(x_1) + \ldots + c_n\psi(x_n)\in N_K$ then $ac_1\psi(x_1) + \ldots + ac_n\psi(x_n)\in N_K$.  For (5), suppose that
\[
\{a_1x_1, \ldots, a_nx_n, cz\}\in \mathcal{U} \quad \textrm{and} \quad \{b_1y_1, \ldots, b_my_m, -cz\}\in \mathcal{U}.
\]
Then, we have
\[
\sum a_i \psi(x_i) + c\psi(z)\in N_K \quad \textrm{and} \quad\sum b_i \psi(y_i) + (-c\psi(z)) \in N_K.
\]
By the fusion property of $K$, we have 
\[
\sum a_i \psi(x_i) + \sum b_i\psi(y_i) \in N_K.
\]
Hence $\{a_1x_1, \ldots, a_nx_n, b_1y_1, \ldots, b_my_m\}\in \mathcal{U}$ establishing Definition \ref{definition: module over idyll}~(5).
\end{proof}

\begin{mydef}
Let $M_1, M_2$ be matroids over a fusion idyll $K$.  Let $f: \hat{M_1} \rightarrow \hat{M_2}$ be a function.  
\begin{enumerate}
    \item 
$f$ is \emph{homogeneous} if for all $a\in K$ and $x\in \hat{M_1}$, $f(ax) = af(x)$.  We define homogeneous maps between $K$-modules in the same way. 
\item 
$f$ is \emph{injective away from zero} if $f(x) = f(y)\neq 0$ implies $x = y$. 
\item 
If $(N, \mathcal{T}), (N', \mathcal{U})$ are $K$-modules, we say $f: N\rightarrow N'$ is a \emph{homomorphism} if $f$ is homogeneous and $f(T)\in \mathcal{U}$ for all $T\in \mathcal{T}$.
\end{enumerate}
\end{mydef}

\begin{myeg}\label{example: strong maps}
Let $M_1, M_2$ be simple matroids over $\mathbb{K}$ (i.e., ordinary matroids) on sets $E_1, E_2$. Hence, $\hat{M_1} = E_1 \cup \{0\}$ and similarly for $\hat{M_2}$.  Note that a map $f:\hat{M_1}\rightarrow\hat{M_2}$ is homogeneous if and only if $f(0) = 0$. By combining the fact that $\hat{M_1}$-multicycles are precisely multicycles of the pointed matroid obtained by adding a loop to $M_1$ with Proposition \ref{proposition: strong maps via multicycles}, we see that $\mathbb{K}$-module homomorphisms $\hat{M_1}\rightarrow\hat{M_2}$ are precisely strong maps of pointed matroids.  The same holds for non-simple matroids, except that we must use $\mathbb{K}$-premodules.

Note also that a strong map $M_1\rightarrow M_2$ is precisely a module homomorphism $\hat{M_1}\rightarrow\hat{M_2}$ that restricts to a map $E_1\rightarrow E_2$.  This can be used to define strong maps of matroids over idylls.  
\end{myeg}

Homogeneous maps that are injective away from zero are related to the submonomial matrices of \cite{jarra2024quiver}, which are matrices over an idyll in which there is at most one nonzero entry per row or column.

\begin{pro}\label{proposition: matrices and homogeneous maps}Let $M_1, M_2$ be matroids over a fusion idyll $K$ with underlying sets $E_1, E_2$.  There is a one-to-one correspondence between homogeneous maps $\hat{M_1} \rightarrow \hat{M_2}$ and $E_1\times E_2$ matrices over $K$ with at most one nonzero entry in each column.  This restricts to a one-to-one correspondence between homogeneous maps that are injective away from zero and matrices with at most one nonzero entry in each row and column.  
\end{pro}
\begin{proof}
Let $A$ be a matrix with rows and columns indexed by $E_1$ and $E_2$ respectively, and suppose $A$ has at most one nonzero entry in each column.  Define $f:\hat{M_1}\rightarrow\hat{M_2}$ by $f(cx) = cA_{yx}y$ where $y$ denotes the unique element of $E_2$ for which $A_{yx} \neq 0$ or by $f(cx) = 0$ when there is no such $y$.  Clearly $f$ is homogeneous.  Knowledge of $f(x) = A_{yx}y$ (or $f(x) = 0$) tells us which (if any) entry in the $x$ column is nonzero as well as its value.  Hence the map $A\mapsto f$ is injective.  

For surjectivity, let $f: \hat{M_1}\rightarrow\hat{M_2}$ be homogeneous.  For any $x$ such that $f(x) = 0$, we let the $x$ column of $A$ be zero.  Otherwise let $A_{yx} = a$ where $a\in K$ and $y\in E_2$ are such that $f(x) = ay$, and let all other entries be zero.  Applying our earlier construction to $A$ gives the map $g$ given by $g(cx) = cA_{yx}y = cf(x) = f(cx)$ (or $g(cx) = 0 = f(cx)$ in the case $f(x)=0$).  This establishes surjectivity.

Finally, we must show that $f$ is injective away from zero if and only if $A$ has at most one nonzero entry per row.  First suppose $f$ is injective away from zero, but $A_{zx}, A_{zy}\neq 0$.  Then $f(A_{zx}^{-1}x) = A_{zx}^{-1}A_{zx}z = z$, and similarly $f(A_{zy}^{-1}y) = z$. 
By injectivity away from $0$, we have $A_{zy}^{-1}y = A_{zx}^{-1}x$ so $y = x$.  Conversely suppose $f(ax) = f(by) \neq 0$.  Write $cz = f(ax) = f(by)$.  Then $A_{zx} = a^{-1}c$ and $A_{zy} = b^{-1}c$ 
are two nonzero entries in the same row.
\end{proof}

\begin{lem}\label{lemma: morphisms that pushforward vectors to vectors}Let $K$ be a fusion idyll.  Let $M_1, M_2$ be matroids over $K$ with underlying sets $E_1, E_2$.  Let $A$ be a $E_1 \times E_2$ matrix over $K$ with at most one nonzero entry in each column.  Let $f: \hat{M_1} \rightarrow \hat{M_2}$ be the corresponding homogeneous map. Suppose $f$ is injective away from zero. Then the following are equivalent.
\begin{enumerate}
    \item 
Let $\psi: E_1\rightarrow K$ be a vector of $M$. Define
\[
\theta: E_2 \rightarrow K, \quad \theta(y)=\begin{cases}
    A_{yx}\psi(x) & \textrm{where $x$ is such that $A_{yx}\neq 0$}, \\
    0 & \textrm{if no such $x$ exists.}
\end{cases}
\]
Then $\theta$ is a vector of $M_2$.
    \item 
Let $S\subseteq \hat{M_1}$ be a vector set.  Then $f(S)_{\neq 0}$ is a vector set.  Here $f(S)$ denotes the multiset image, and $f(S)_{\neq 0}$ denotes the result of removing all copies of zero.
\end{enumerate}
\end{lem}
\begin{proof}
 Let $\psi: E_1\rightarrow K$ be a vector and $S = \{\psi(x)x\mid x\in E_1, \psi(x)\neq 0\}$.  Suppose first that $A$ satisfies (1).  Then, we have
\begin{equation}\label{eq: 68}
\begin{split}
  f(S)_{\neq 0} & = \{\psi(x)f(x) \mid x\in E_1, \psi(x)\neq 0, f(x)\neq 0\}  \\
    &= \{\psi(x)A_{yx}y \mid x\in E_1, y\in E_2, A_{yx}\neq 0, \psi(x)\neq 0\}.
\end{split}
\end{equation}

By letting $\theta$ be as in the statement of (1), we obtain
\begin{equation}\label{eq: 69}
    f(S)_{\neq 0} = \{\theta(y) y \mid y\in E_2, \theta(y)\neq 0\}
\end{equation}
is a vector set.

Conversely, suppose $f$ satisfies (2).  Then there is a vector $\theta$ such that Equation \eqref{eq: 69} holds, and \eqref{eq: 68} still holds.  By comparing them we see that $\theta$ is as in (1).
\end{proof}

Jarra, Lorscheid and Vital defined a morphism of matroids to be a matrix $A$ with at most one nonzero entry per row and column and which satisfies Condition (1) of Lemma \ref{lemma: morphisms that pushforward vectors to vectors}.

In our terminology, they showed that morphisms of matroids over $\mathbb{K}$ are the same as strong maps of pointed matroids which are injective away from zero (\cite[Theorem 2.13]{jarra2024quiver}).  The following result can be viewed as a generalization of this fact to matroids over perfect fusion idylls.

\begin{mythm}\label{theorem: comparison with Jarra-Lorscheid-Vital}Let $M_1, M_2$ be matroids over a perfect fusion idyll $K$ with underlying sets $E_1, E_2$.  There is a one to one correspondence between morphisms $M_1\rightarrow M_2$ (in the Jarra-Lorscheid-Vital sense) and homomorphisms $\hat{M_1}\rightarrow\hat{M_2}$ which are injective away from zero.
\end{mythm}
\begin{proof}We know by Proposition \ref{proposition: matrices and homogeneous maps} that matrices $A$ with at most one nonzero entry per row and column correspond to homogeneous maps $f$ that are injective away from zero.  We must show that $A$ satisfies Lemma \ref{lemma: morphisms that pushforward vectors to vectors} (1) if and only if $f(T)$ is a multicycle for every multicycle $T\sqsubseteq\hat{M_1}$.  

Assume first that $f(T)$ is a multicycle whenever $T\sqsubseteq\hat{M_1}$ is a multicycle.  Let $S$ be a vector set.  By Lemma \ref{lemma: morphisms that pushforward vectors to vectors}, it suffices to show $f(S)_{\neq 0}$ is a vector set.  We know $f(S)_{\neq 0}$ is a multicycle.  And using injectivity away from zero along with the corresponding property of $S$ we know that $f(S)_{\neq 0}$ is a set and for any $x$, if $ax, bx\in f(S)_{\neq 0}$ then $a = b$.  By Proposition \ref{proposition: vector sets in terms of multicycles}, $f(S)_{\neq} 0$ is a vector set.

Conversely, suppose $A$ satisfies Lemma \ref{lemma: morphisms that pushforward vectors to vectors} (1).  By the aforementioned lemma, for any vector set $S$, $f(S)_{\neq 0}$ is a vector set and hence a multicycle.  Thus $f(S)$ is a multicycle.

Let $\mathcal{T}$ be the collection of multisets $T\sqsubseteq \hat{M_1}$ for which $f(T)$ is a multicycle of $M_2$.  We must show $\mathcal{T}$ contains all multicycles.  Since we know it contains vector sets, it suffices to show $(\hat{M_2}, \mathcal{T})$ is a $K$-premodule.  But each axiom of Definition \ref{definition: module over idyll} is straightforward to check.
\end{proof}

\bibliography{multicycle}\bibliographystyle{alpha}

\begin{thebibliography}{HKM23}

\bibitem[And19]{anderson2019vectors}
Laura Anderson.
\newblock Vectors of matroids over tracts.
\newblock {\em Journal of Combinatorial Theory, Series A}, 161:236--270, 2019.

\bibitem[BB19]{baker2019matroids}
Matthew Baker and Nathan Bowler.
\newblock Matroids over partial hyperstructures.
\newblock {\em Advances in Mathematics}, 343:821--863, 2019.

\bibitem[BF88]{buchi1988large}
J~Richard Buchi and William~E Fenton.
\newblock Large convex sets in oriented matroids.
\newblock {\em Journal of Combinatorial Theory, Series B}, 45(3):293--304,
  1988.

\bibitem[BJL25]{baker2025new}
Matthew Baker, Tong Jin, and Oliver Lorscheid.
\newblock New building blocks for $\mathbb{F}_1$-geometry: Bands and band
  schemes.
\newblock {\em Journal of the London Mathematical Society}, 111(4):e70125,
  2025.

\bibitem[Bj{\"o}99]{bjorner1999oriented}
Anders Bj{\"o}rner.
\newblock {\em Oriented matroids}.
\newblock Number~46. Cambridge University Press, 1999.

\bibitem[CC11]{con3}
Alain Connes and Caterina Consani.
\newblock The hyperring of adele classes.
\newblock {\em Journal of Number Theory}, 131(2):159--194, 2011.

\bibitem[DW91]{dress1991grassmann}
Andreas Dress and Walter Wenzel.
\newblock Grassmann-{P}l{\"u}cker relations and matroids with coefficients.
\newblock {\em Advances in Mathematics}, 86(1):68--110, 1991.

\bibitem[GG18]{giansiracusa2018grassmann}
Jeffrey Giansiracusa and Noah Giansiracusa.
\newblock A {G}rassmann algebra for matroids.
\newblock {\em manuscripta mathematica}, 156(1-2):187--213, 2018.

\bibitem[HKM23]{heo2023complexity}
Cheolwon Heo, Hyobin Kim, and Siggers Mark.
\newblock The complexity of the matroid homomorphism problem.
\newblock {\em The Electronic Journal of Combinatorics}, pages P2--28, 2023.

\bibitem[JLV24]{jarra2024quiver}
Manoel Jarra, Oliver Lorscheid, and Eduardo Vital.
\newblock Quiver matroids--{M}atroid morphisms, quiver {G}rassmannians, their
  {E}uler characteristics and $\mathbb{F}_1$-points.
\newblock {\em arXiv preprint arXiv:2404.09255}, 2024.

\bibitem[JT26]{jun2026closure}
Jaiung Jun and Jeffrey Tolliver.
\newblock Closure operators and geometric modules of valuated matroids.
\newblock {\em arXiv preprint arXiv:2606.18562}, 2026.

\bibitem[Kra56]{krasner1956approximation}
Marc Krasner.
\newblock Approximation des corps values complets de caractristlque $ p\neq 0$
  par ceux de caracte’ristique $0$.
\newblock In {\em Colloque d’Algebre Superleure (Bruxelles}, 1956.

\bibitem[Lyn61]{lyndon1961relation}
Roger~C Lyndon.
\newblock Relation algebras and projective geometries.
\newblock {\em Michigan Mathematical Journal}, 8(1):21--28, 1961.

\bibitem[MT01]{murota2001circuit}
Kazuo Murota and Akihisa Tamura.
\newblock On circuit valuation of matroids.
\newblock {\em Advances in Applied Mathematics}, 26(3):192--225, 2001.

\bibitem[NR25]{nakamura2023categories}
So~Nakamura and Manuel~L Reyes.
\newblock Categories of hypermagmas, hypergroups, and related hyperstructures.
\newblock {\em Journal of Algebra}, 676:408--474, 2025.

\bibitem[Pre43]{prenowitz1943projective}
Walter Prenowitz.
\newblock Projective geometries as multigroups.
\newblock {\em American Journal of Mathematics}, 65(2):235--256, 1943.

\bibitem[Row22]{rowen2022algebras}
Louis~Halle Rowen.
\newblock Algebras with a negation map.
\newblock {\em European Journal of Mathematics}, 8(1):62--138, 2022.

\end{thebibliography}

\end{document}